\documentclass[11pt,reqno]{amsart}
\usepackage[T1]{fontenc}
\usepackage{lmodern}
\usepackage{amsmath,amssymb,amsthm}
\usepackage[expansion=false]{microtype}
\usepackage[letterpaper,margin=1in]{geometry}
\newtheorem{theorem}{Theorem}[section]
\newtheorem{proposition}[theorem]{Proposition}
\newtheorem{corollary}[theorem]{Corollary}
\newtheorem{lemma}[theorem]{Lemma}

\title[The smooth classification of complete intersections]
{The smooth classification\\
of complex complete intersections}

\author{Wenchuan Hu}
\address{School of Mathematics, Sichuan University, Chengdu 610064, P. R. China}
\email{wenchuan@scu.edu.cn, huwenchuan@gmail.com}

\date{\today}

\begin{document}
\raggedbottom

\begin{abstract}
We give a proof of Sullivan's conjecture for smooth complex
projective complete intersections. In each complex dimension at
least three, the total degree, the Pontryagin coefficients and
the Euler characteristic determine the oriented diffeomorphism
type. We compare normal bordism classes using the Adams filtration
on the homotopy groups of a finite Thom spectrum.
\end{abstract}

\maketitle

\section{Introduction}

Let $A=(a_1,\ldots,a_{r_A})$ be a multidegree, with each $a_i$
a positive integer. Let $X=X_n(A)\subset\mathbb{P}^{n+r_A}_{\mathbb{C}}$
be a smooth complete intersection of hypersurfaces of degrees
$a_1,\ldots,a_{r_A}$. We endow $X$ with its complex orientation.
For fixed $n$ and $A$ the smooth members form a connected family,
so their underlying oriented manifolds are diffeomorphic
\cite[Section~2.1]{CN}. The converse fails even if one omits
linear equations and disregards the order of the degrees.
Libgober and Wood \cite[p.~461]{LW} exhibited the diffeomorphic
threefolds
\[
 X_3(16,10,7,7,2,2,2)\qquad\text{and}\qquad
 X_3(14,14,5,4,4,4).
\]
Both have degree $62\,720$, but their codimensions differ.

If a smooth manifold admits complete intersection structures
of complex dimension $n\geq3$ with $k$ distinct multidegrees up to
permutation and the omission of ones, its moduli space of complex
structures has at least $k$ irreducible components
\cite[Corollary~8.3]{LWtwo}. Even the geometric genus can vary
within a diffeomorphism class of threefolds, as shown by Wang,
Yu and Wang \cite[Example~3.1, Table~1]{WYW}.

\subsection{The classification problem}
Write $h=c_1(\mathcal{O}_X(1))$ for the hyperplane class
and $\chi(X)$ for the topological Euler characteristic. For
$n\geq3$ the Lefschetz hyperplane theorem identifies $H^2(X,\mathbb{Z})$
with $\mathbb{Z}h$. Its generator is unique up to sign.
For $m=\lfloor n/2\rfloor$, define the total degree $D(A)$ and
the Pontryagin coefficients $p_j(n,A)$ by
\[
  D(A)=\int_{X_n(A)}h^n=\prod_{i=1}^{r_A}a_i,\qquad
  p_j(TX_n(A))=p_j(n,A)h^{2j}\quad(1\leq j\leq m).
\]
Here $p_j$ denotes the $j$th integral Pontryagin class of the
underlying real tangent bundle. The coefficients are unique since
$h^n$ has positive degree. For fixed $n$, weak Lefschetz and
Poincar\'e duality show that only the middle Betti number can vary with $A$.

We call $D(A)$, the coefficients $p_j(n,A)$ for $1\leq j\leq m$,
and $\chi(X_n(A))$ the \emph{Sullivan invariants} of $X_n(A)$.
We use the same notation for $B=(b_1,\ldots,b_{r_B})$, allowing
$r_B\neq r_A$. Our main result is the classification conjectured
by Sullivan \cite[Conjecture~1.2]{CN}.

\begin{theorem}\label{thm:main8}
Let $n\geq3$. The complete intersections $X_n(A)$ and $X_n(B)$
are orientation-preservingly diffeomorphic if and only if their
Sullivan invariants agree.
\end{theorem}

The classification of simply connected six-manifolds by Wall
and Jupp settles the case of threefolds. In complex dimension four,
Fang and Klaus obtained a classification up to connected sum
with a homotopy sphere. Fang and Wang obtained a classification
up to homeomorphism in complex dimensions five through seven.
We refer to \cite[Section~1.2]{CN} for this history.
Crowley and Nagy proved the smooth classification for fourfolds
\cite[Theorem~1.3]{CN}. Shen \cite[Theorems~1.1 and 1.2]{Sh}
treats dimensions five and six, dimensions seven through nine
in odd total degree, and spin sevenfolds of even total degree.
For nonspin sevenfolds of even total degree the conclusion in
\cite[Theorem~1.2]{Sh} allows a connected sum with a homotopy
$14$-sphere.

\subsection{The normal bordism theorem}
Kreck's modified surgery theory gives a different approach
that applies in every complex dimension $n\geq3$. It reduces
the classification to a comparison of normal bordism classes
\cite[Section~8, Proposition~10]{Kr}. Traving related the
prime factorization of the total degree to the Adams filtration
of these classes. The resulting classification requires a
divisibility condition on the total degree
\cite[Theorem~A and Section~8, Proposition~11]{Kr}.

The stable normal bundles are obtained by pullback from projective
space. Equality of the Pontryagin coefficients identifies their
rational classes on the $2n$-skeleton. To dispense with the
divisibility hypothesis, we compare the two multidegrees one prime at a time.
If the valuations
of their entries agree as multisets after adjoining linear
equations, we compare the normal invariants directly. Otherwise
the first discrepancy in the valuations forces divisibility
of the total degree. This gives a lower bound for the Adams
filtration of a single integral class representing the difference.
In the classification argument the Euler characteristic enters
only in passing from bordism to diffeomorphism.

To make this precise, the normal exact sequence and the Euler
sequence give the following identity in the indeterminate $Z$
\cite[Section~2.2]{CN}
\[
  1+\sum_{j=1}^{m}p_j(n,A)Z^j
  \equiv (1+Z)^{n+r_A+1}
  \prod_{i=1}^{r_A}(1+a_i^2Z)^{-1}
  \pmod{Z^{m+1}}.
\]
Adjoining entries equal to one amounts to a linear embedding
of the ambient projective space and does not change this
expression. We henceforth give the lists a common positive
length $r_0$ in this way. Taking formal logarithms over $\mathbb{Q}$ shows
that equality of the Pontryagin coefficients is equivalent to
equality of the power sums of orders $2,4,\ldots,2m$.

For $\ell\geq0$ write $P_\ell=\mathbb{P}^{\ell}(\mathbb{C})$,
regarded as a topological space, and put
$P_\infty=\bigcup_{\ell\geq0}P_\ell$. We use the standard coordinate
flag with basepoint $P_0$ and set $P_{-1}=\varnothing$.
The hyperplane map $X_n(A)\rightarrow P_\infty$ classifies
$\mathcal{O}_{X_n(A)}(1)$. Write $L=\mathcal{O}_{P_\infty}(1)$
for the universal hyperplane bundle and $L^a=L^{\otimes a}$.
We use the same letters for their restrictions. We also write $h=c_1(L)$ on projective space,
so that the hyperplane class on each complete intersection
is the pullback of $h$.
A subscript $\mathbb{R}$ denotes the underlying real bundle.
We identify an integer with the class of a trivial bundle of
that rank in real $K$-theory. The virtual bundle
\[
  \xi_A=\sum_{i=1}^{r_0}\bigl((L^{a_i})_{\mathbb{R}}-2\bigr)
          -(n+r_0+1)(L_{\mathbb{R}}-2)
\]
has rank zero. Its pullback along the hyperplane map of
$X_n(A)$ is the stable normal bundle normalized to rank zero.

For a space $K$ and a virtual real bundle $v$ on $K$, let $K^v$
denote the Thom spectrum. Write $\mathrm{BO}\langle j\rangle$ for the
$(j-1)$-connected cover of $\mathrm{BO}$. Let $\gamma$ be the pullback of
the universal rank-zero stable bundle to $\mathrm{BO}\langle n+1\rangle$,
and let $\mathrm{MO}\langle n+1\rangle$ be its Thom spectrum. We use
the normal type of \cite[Section~8]{Kr}
\[
  \mathcal{B}=P_\infty\times \mathrm{BO}\langle n+1\rangle
   \xrightarrow{\ \xi_A\oplus\gamma\ } \mathrm{BO} .
\]
We use a fibration replacement and the canonical orientation of
the twist. The oriented classifying map
$\mathcal{B}\rightarrow\mathrm{BSO}$ induces isomorphisms
on homotopy groups above degree $n$ and a monomorphism in
degree $n$. By the Lefschetz hyperplane theorem the hyperplane
map is $n$-connected. Since the second factor has vanishing
homotopy groups through degree $n$, any lift of the stable
normal map with this first coordinate is $n$-connected, hence
a normal $(n-1)$-smoothing \cite[Section~2.3]{CN}.

\begin{theorem}\label{thm:normal}
Let $n\geq3$. Suppose that $D(A)=D(B)$ and that
$p_j(n,A)=p_j(n,B)$ for $1\leq j\leq m$. Then $X_n(A)$ and
$X_n(B)$ admit normal $(n-1)$-smoothings over $\mathcal{B}$
whose first coordinates are the hyperplane maps and whose
bordism classes agree in
\[
  \pi_{2n}\bigl(P_\infty^{\xi_A}\wedge \mathrm{MO}\langle n+1\rangle\bigr).
\]
\end{theorem}

\begin{proof}[Proof of Theorem~\ref{thm:main8} from Theorem~\ref{thm:normal}]
Necessity follows from \cite[Proposition~2.10]{CN}. Conversely,
assume that the Sullivan invariants agree. Theorem~\ref{thm:normal}
provides bordant normal $(n-1)$-smoothings over the same
$\mathcal{B}$. Since $n>2$ and the total degrees, Pontryagin
classes and Euler characteristics agree, Kreck's criterion
\cite[Section~8, Proposition~10]{Kr} gives a diffeomorphism
$g:X_n(A)\rightarrow X_n(B)$. Write $h_A,h_B$ for the two
hyperplane classes. Since $g^*h_B=\pm h_A$ and their top
self-intersections are equal and positive, $g$ preserves
orientation for even $n$. For odd $n$ the underlying smooth
manifold of $X_n(B)$ admits an orientation-reversing
self-diffeomorphism \cite[Proposition~2.1]{Sh}. Composing
with it if necessary gives the required orientation.
\end{proof}

\subsection{A divisibility theorem for multidegrees}
For a prime $p$, let $\nu_p$ be the valuation normalized by
$\nu_p(p)=1$, with $\nu_p(0)=+\infty$. The \emph{valuation profile}
$V_p(A)$ is the multiset of positive $\nu_p(a_i)$. Equivalently,
it is determined by the sequence of counts
\[
   c_j(A)=\#\{i:p^j\mid a_i\},\qquad j\geq1.
\]
When $V_p(A)\neq V_p(B)$, let $d$ be the least positive index
at which the counts differ and write
$\Delta=|c_d(A)-c_d(B)|$. The dependence of $c_j,d,\Delta$
on $p$ will be implicit. Let $\varphi$ denote Euler's totient
function.

\begin{theorem}\label{thm:optimal}
Let $A$ and $B$ be lists of positive integers of the same length.
Suppose that their power sums of orders $2,4,\ldots,2m$ agree,
where $m\geq1$. For every prime $p$ at which the valuation
profiles differ, one has
\[
   p^{\lfloor 2m/\varphi(p^d)\rfloor}\mid c_d(A)-c_d(B).
\]
For every prime $p$ and all $d,m\geq1$, this divisor occurs
as the positive difference at the first unequal index $d$,
even for lists of equal product whose power sums of all orders
from $1$ to $2m$ agree. For two lists of the same length with equal
power sums of orders $1,\ldots,N$, where $N\geq2$, the sharp
divisor of the first nonzero difference $c_d(A)-c_d(B)$ is
$p^{\lfloor N/\varphi(p^d)\rfloor}$. This remains sharp when
the products are required to agree.
\end{theorem}

For the threefolds of Libgober and Wood above, adjoin one
linear equation to the second list. At $p=2$ both lists have
five even entries, but precisely one entry of the first list
and three of the second are divisible by four. Thus $d=2$,
$\Delta=2$ and $m=1$. The first discrepancy realizes the sharp
divisor of Theorem~\ref{thm:optimal}.

\subsection{Local comparison}
Under the hypotheses of Theorem~\ref{thm:normal}, write
$D=D(A)=D(B)$, $\lambda_p=\nu_p(D)$ and
$N_p=\lfloor n/(p-1)\rfloor$. The profile $V_p(A)$ is a
partition of $\lambda_p$, since
$\sum_{j\geq1} c_j(A)=\lambda_p$. Write
$\mathbf{1}_{E}$ for the indicator of a condition $E$.

Fix the finite Thom spectrum $W$ and the integral class
$z\in\pi_{2n}W$ constructed in Proposition~\ref{prop:compare}.
It maps to the difference of the two normal bordism classes.
In $\pi_{2n}W$ the class $z$ has zero Hurewicz image and
mod-$p$ Adams filtration at least $\lambda_p$.
Write $z_{(p)}$ for its localization at $p$.
If $V_p(A)=V_p(B)$, Proposition~\ref{prop:local} identifies
the localized normal invariants. By Theorem~\ref{thm:truncprofile},
it suffices that the two multisets obtained by replacing
each valuation $e$ by $\min(e,2a_{+})$ agree, where
$a_{+}=\min\{i\geq0:p^i>n+1\}$.
At an odd prime the proof first lifts $z_{(p)}$ to a summand
of a filtered Thom spectrum without decreasing its filtration.
The numerical estimates in the following theorem are used
only when the profiles differ.

\begin{theorem}\label{thm:local9}
Under the hypotheses of Theorem~\ref{thm:normal}, the following
assertions hold.
\begin{enumerate}
\item For every odd prime $p$, the class $z_{(p)}$ lifts in Adams
filtration at least $\lambda_p$ to the weight-zero summand of
Theorem~\ref{thm:eigen} with cells of dimensions
$2n-2(p-1)j$, $1\leq j\leq N_p$, and $z_{(p)}=0$.
If $V_p(A)\neq V_p(B)$ and $\lambda_p\leq N_p$, then
\[
   2\lambda_p\geq N_p+5+\lfloor\log_p N_p\rfloor+
                         \mathbf{1}_{\{p=3\}}.
\]
\item At the prime two, $z_{(2)}=0$. If
$V_2(A)\neq V_2(B)$, $n\geq12$, $\lambda_2\leq n+1$ and
$4\leq d\leq a=\lceil\log_2(n+1)\rceil$, then
\[
   \lambda_2\geq \lfloor n/2\rfloor+2+\lceil3a/2\rceil .
\]
\end{enumerate}
\end{theorem}

The stronger hypothesis that all power sums through degree $n$
agree yields a comparison using only the classical Adams
vanishing line.

\begin{theorem}\label{thm:allmom8}
Let $n\geq3$. Suppose that $D(A)=D(B)$ and that the two lists,
after adjoining ones to attain equal length, have equal power
sums of orders $1,\ldots,n$. For each prime $p$, either
$V_p(A)=V_p(B)$ or
$\nu_p(D)\geq\lfloor n/(p-1)\rfloor+2$.
In particular, $X_n(A)$ and $X_n(B)$ are
orientation-preservingly diffeomorphic.
\end{theorem}

\subsection{Outline of the proof}
We first compare the stable sections for equal valuation profiles
in Proposition~\ref{prop:local}. Proposition~\ref{prop:compare}
then constructs $z$ before any localization. If the stable real
bundles differ on the top cell of $P_n$, we add one more top
cell and correct the Hurewicz image there. This lets us test
one integral class at every prime without having to assemble
local choices of normal smoothings.

Section~\ref{sec:arithmetic} has three parts. The proof of
Theorem~\ref{thm:optimal} is arithmetic and uses the polynomials
$Y_b$ defined at the start of Section~\ref{sec:local}. For
Theorem~\ref{thm:allmom8}, the stronger moment hypothesis lets
us finish the topological argument using
Sections~\ref{sec:local} and~\ref{sec:filt} together with
Kreck's criterion from the introduction. Neither argument
requires the profile truncation of Theorem~\ref{thm:truncprofile}.
Finally, Proposition~\ref{prop:oddnum} gives the odd-primary
bound on $\lambda_p$ using just the even moments and the
common degree.

At odd primes, the splitting of Section~\ref{sec:weights} and
the positions of the zero coefficients of the first reduced
power give a filtration by groups of cells. We use the
localization properties of Section~\ref{sec:synthetic}, proved
in Appendix~\ref{sec:localization}, to deduce
Theorem~\ref{thm:oddvan}.
At the prime two, Proposition~\ref{prop:match8} in
Section~\ref{sec:tauorientation} constructs a
Thom orientation with truncated coefficients whose restriction
to a skeleton and pullback under the squaring map both come
from extendible equivalences. Lemma~\ref{lem:mix8} combines the filtration
estimates for two successive pullbacks. The logarithmic term
in Theorem~\ref{thm:local9}(2) compensates for the loss of
filtration in constructing the orientation.
Theorem~\ref{thm:dyadic8} completes the local comparison.
Section~\ref{sec:conclusion} deduces Theorem~\ref{thm:normal}
by applying all these comparisons to the same $z$.

\section{Comparison at a prime with equal valuation profiles}
\label{sec:local}

Throughout this section put $P=P_n$. For a multidegree $A$
write $D=D(A)$, and assume $D(B)=D$ whenever the two normal
invariants are compared. Set $y=L_{\mathbb{R}}-2$. We use $K$ and $\mathrm{KO}$
for complex and real topological $K$-theory and $\psi^u$ for the
Adams operation of index $u$. Subscripts $(p)$ denote localization
at $p$. We use $\mathbb{F}_p$ for the prime field and $\mathbb{Z}_p$
for the $p$-adic integers. Write $S$ for the sphere spectrum,
$\pi_k^S=\pi_kS$ for the stable stems, $\Omega^\infty$ for the
zeroth space functor and $\wedge$ for the smash product.
For spaces or spectra $U,V$, let $[U,V]$ denote homotopy classes
of maps in the indicated category. We write $\operatorname{Map}$
for the mapping space and $\operatorname{Map}_*$ for the based
mapping space. For spectra $\Sigma$ denotes suspension.
For a manifold $M$ write $\nu_M$ for its stable normal bundle
normalized to rank zero. In particular $\nu_P=-(n+1)y$.
Define
\[
 v_A=\sum_i(L^{a_i}-L)_{\mathbb{R}},\qquad
 \xi_A=\nu_P+v_A,\qquad T_A=P^{\xi_A},
\]
and similarly for $B$. We shall also use the integral polynomials
$Y_b$ defined, for $b\in\mathbb{Z}$, by
\[
  Y_b(X+X^{-1}-2)=X^b+X^{-b}-2 .
\]
They exist by the recurrence for $X^b+X^{-b}$ and satisfy
$Y_{-b}=Y_b$. In the real representation ring of the circle
the character identity gives
$Y_b(y)=(L^b)_{\mathbb{R}}-2$ after passage to the associated
bundles. Hence $v_A-v_B=\sum_i(Y_{a_i}(y)-Y_{b_i}(y))$.

For a Euclidean bundle $E$ let $S(E)$ denote its unit sphere
bundle and $S^E$ its fibrewise one-point compactification,
viewed stably. For a virtual difference $F-E$ we use the
invertible fibrewise sphere spectrum $S^F\wedge S^{-E}$,
where $S^{-E}$ is the fibrewise dual of $S^E$.
For a Hermitian line bundle $M$ and a positive integer $b$ let
$t_b(M):S(M)\rightarrow S(M^b)$ send each unit vector to its $b$th
tensor power. Let $Q_D=(QS^0/\mathrm{SO})_D$ be the classifying space
described below. The fibrewise join of the $t_{a_i}(L)$
represents a class $\eta_n(A)\in[P,Q_D]$.

We use the normal map of Crowley and Nagy
\cite[Definitions~5.10--5.11 and Theorem~5.19]{CN}. Its
underlying degree-$D$ map $f_A:X_n(A)\rightarrow P$ is a
cellular approximation to the hyperplane map, and its normal
invariant is $\eta_n(A)$. We fix the bundle map
$\nu_{X_n(A)}\simeq f_A^*\xi_A$ supplied by the transverse
inverse image construction in that proof, with the canonical
identification of \cite[Remark~5.21]{CN}.
In our conventions the source and target of the fibre map
are the sphere bundles of $L^{\oplus r_0}$ and
$\bigoplus_i L^{a_i}$, respectively. Their real bundle
difference is $v_A$, so the target normal twist is
$\nu_P+v_A=\xi_A$. Write $x_A\in\pi_{2n}T_A$ for the
Pontryagin--Thom class with this identification, and make
the same choices for $B$.

\begin{proposition}\label{prop:local}
Suppose $n\geq3$, the total degrees and Pontryagin coefficients agree,
and $V_p(A)=V_p(B)$. Then
\[
 \eta_n(A)_{(p)}=\eta_n(B)_{(p)}
       \quad\text{in }[P,(Q_D)_{(p)}].
\]
There is an oriented stable isomorphism of the target bundles
$\xi_B$ and $\xi_A$ at $p$ under which $x_B$ and $x_A$ agree
in $(\pi_{2n} T_A)_{(p)}$. At an odd prime every such isomorphism
gives this equality. At $2$ the isomorphism can be taken to be
integral.
\end{proposition}

By a stable oriented identification at $p$ we mean a path in
$\operatorname{Map}(P,\mathrm{BSO}_{(p)})$ joining the two classifying maps.
Such a path induces an equivalence of the localized Thom spectra.
We compare stable sections over a fixed bundle and then
apply parametrized Atiyah duality.

\subsection{Fibrewise composition and join}
On finite complexes $Q_r=(QS^0/\mathrm{SO})_r$, for $r>0$,
classifies stable oriented fibrewise degree-$r$ maps between
sphere bundles \cite[Definitions~5.5 and 5.8]{CN}. Forgetting the map gives
the fibration \cite[Section~5.2, (5)]{CN}
\[
 (QS^0)_r\xrightarrow{i_r} Q_r\xrightarrow{\delta_r}\mathrm{BSO}.
\]
We choose frames over the basepoint. Our convention is
$\delta_r[f]=[F]-[E]$ for $f:S(E)\rightarrow S(F)$.
Here $QS^0=\Omega^\infty S$, and $(QS^0)_r$ is its component
of degree $r$. The space $Q_r$ is connected and nilpotent.
Indeed, its fundamental
group is a quotient of the fundamental group of the fibre, hence
abelian. For each higher homotopy group, the action is trivial on
the image from the fibre because the fibre is simple and surjects
on fundamental groups. It is trivial on the quotient because the
base is simply connected. Thus $Q_r$ is nilpotent. Since
$\mathrm{BSO}_{(p)}$ is simply connected, the homotopy fibre after
localization is connected, and \cite[Theorem~6.2.6(iv)--(v)]{MP}
identifies it with the localization of $(QS^0)_r$.

We identify $Q_1$ with $G/O$, the homotopy fibre of the
oriented stable $J$-homomorphism \cite[Remark~5.9]{CN}.
All joins below may be formed in even ranks, so permuting
summands preserves orientation.

Suppose $f:S(E)\rightarrow S(F)$ and $g:S(F)\rightarrow S(G)$ are composable
fibrewise maps. Their join represents the class of $g\circ f$.
In fact rotate the two copies of $F$ through an angle $t$ in
\[
 (\operatorname{id}_{F}*g)\circ R_t\circ(f*\operatorname{id}_{F}).
\]
At $t=0$ this is $f*g$. At $t=\pi/2$, using radial extensions on
the summands, it sends $(x,y)$ to $(-y,g(f(x)))$. The target
isomorphism $(v,w)\mapsto(w,-v)$ preserves orientation and gives
$(g\circ f)*\operatorname{id}_{F}$.

\subsection{Transport of stable sections}
Let $\mathcal{E}_{D,p}$ denote the degree-$D$ component in
each fibre of the infinite loop space of the universal localized
oriented sphere spectrum of virtual rank zero over $\mathrm{BSO}_{(p)}$.
Here the sphere spectrum is induced by the stable
$J$-homomorphism.

\begin{lemma}\label{lem:transport}
There is a homotopy commutative diagram
\[
 \begin{array}{ccc}
 (Q_D)_{(p)}&\xrightarrow{\ \simeq\ }&\mathcal{E}_{D,p}\\
 {\scriptstyle(\delta_D)_{(p)}}\downarrow&&\downarrow\\
 \mathrm{BSO}_{(p)}&\xrightarrow{\ \operatorname{id}\ }&\mathrm{BSO}_{(p)}.
 \end{array}
\]
For a finite complex $K$ and a map $v:K\rightarrow \mathrm{BSO}_{(p)}$,
the space of lifts of $v$ is equivalent to the space of
degree-$D$ stable sections of $S^v$. This equivalence is
natural under pullback and transport along paths of $v$.
\end{lemma}

\begin{proof}
Use the homotopy quotient of $(QS^0)_D$ by stable target
rotations as a model for $Q_D$. More explicitly, form the
homotopy colimit of the spaces
\[
 \mathrm{E}\mathrm{SO}(k)\times_{\mathrm{SO}(k)}
      \operatorname{Map}_D(S^{k-1},S^{k-1}),
\]
where $k\geq2$, the subscript denotes degree and the source is framed.
Stabilization is join with the identity. Radial extension
to one-point compactifications and stabilization give a map
over $\mathrm{BSO}$ to the degree-$D$ part of the fibrewise
infinite loop space of the sphere spectrum classified by $J$.
On fibres this is an equivalence in the colimit. Indeed,
evaluation on a point has base $S^{k-1}$ of increasing
connectivity, and the based stabilization is an isomorphism
in an increasing range by the Freudenthal suspension theorem.
This proves the integral comparison over the base.

On a finite complex, adding a complement to the source realizes
a representative in this model. Two complements become
isomorphic on adding trivial summands, as one sees by adding
the source to each complementary decomposition. A change of
source frame $A_0$ can be absorbed in the target after
stabilization. Block rotation gives
\[
 (f*\operatorname{id})(A_0\oplus1)
 \simeq(f*\operatorname{id})(1\oplus A_0)
 =(1\oplus A_0)(f*\operatorname{id}).
\]
The same argument over a cylinder compares homotopies.
Intrinsically the section is the adjoint of the stabilized
map in $F(S^E,S^F)\simeq S^{F-E}$. This description commutes
with pullback and identifies join with fibrewise smash.
In particular it applies to the actual tensor maps on
$P_\infty$ without a choice of complement there. For $D=1$
the section trivializes the oriented stable sphere fibration,
giving the homotopy fibre description of $G/O$
\cite[Remark~5.9]{CN}.

The stable spherical fibration map from $\mathrm{BSO}$ lifts to the
universal cover $\mathrm{BSL}_1(S_{(p)})$ of $\mathrm{BGL}_1(S_{(p)})$, where
$\mathrm{GL}_1$ denotes the space of units. This cover is simply
connected and $p$-local by its homotopy groups. The lift
therefore factors through $\mathrm{BSO}_{(p)}$. The degree-$D$ part of
the fibrewise infinite loop space of the resulting sphere
spectrum is $\mathcal{E}_{D,p}$. The comparison over the
localization of $\mathrm{BSO}$ induces localization on the fibre
$(QS^0)_D$. The target has simply connected $p$-local base and
simple $p$-local fibre. Its total space is nilpotent by the same
argument as for $Q_D$, and is $p$-local by the homotopy exact
sequence. The comparison therefore factors through $(Q_D)_{(p)}$
and is an equivalence there by the maps on base and fibre.
Taking sections of the pullback along $v$ gives the assertion
on lifts. Applying this construction over $K\times[0,1]$
identifies the two path transports, compatibly with restriction
to either endpoint.
\end{proof}

For two stably isomorphic oriented twists over $P$, the
homotopy classes of paths between their classifying maps,
relative to the endpoints, form a torsor for
\[
 \pi_1\operatorname{Map}(P,\mathrm{BSO}_{(p)})
     \cong\widetilde{\mathrm{KO}}^{-1}(P)_{(p)}=0 .
\]
Indeed, translate to the constant component by the additive
structure on $\mathrm{BSO}_{(p)}$. Evaluation at the basepoint
splits off the simply connected factor $\mathrm{BSO}_{(p)}$.
The based factor contributes $[\Sigma P,\mathrm{BSO}_{(p)}]_*$
since $\Sigma P$ is simply connected. This is the indicated
localized group by finiteness of $P$, and it vanishes by
\cite[Theorem~2]{Fu}. The integral calculation is identical.
Thus transport on homotopy classes is independent of the path.
At two equality of the localized twists implies integral
equality, since $\widetilde{\mathrm{KO}}^0(P)$ has no odd torsion.
In particular, suppose that two lifts over a fixed twist $v$
give the same homotopy class of maps to $(Q_D)_{(p)}$.
A homotopy between them projects to a loop at $v$ in the
mapping space of twists. Transport round this loop takes the
component of the first lift to that of the second, by the
homotopy lifting property in a fibration model. Since the loop
is null, the two lifts lie in the same component over $v$.
This argument concerns components of the space of sections.

Write $\mathbf{1}$ for the trivial fibrewise sphere spectrum
and $\Gamma(P,S^v)$ for the spectrum of sections. Parametrized
Atiyah duality \cite[Theorem~18.6.1]{MS}, followed by the
adjunction for sections, gives
\[
 \pi_0\Gamma(P,S^v)\cong\pi_0 P^{v-TP}
                    \cong\pi_{2n}P^{\nu_P+v}.
\]
We specify its compatibility with the normal map. Embed $P$
in $\mathbb{R}^N$ with normal bundle $C$ and take $E'$ with
$E'\oplus E\cong\mathbb{R}^k$. For a smooth representative
$g:S(E)\rightarrow S(F)$ of a section of twist $v=F-E$,
the duality map is the suspended collapse followed by the
fibrewise one-point compactification $g^+$ of its radial extension
\[
 S^{N+k}\longrightarrow P^{C\oplus E'\oplus E}
      \xrightarrow{\ \operatorname{id}\wedge_P g^+\ }
                          P^{C\oplus E'\oplus F}.
\]
Here the bundles in the display have their actual ranks.
On the disc bundle of $E$ use a transverse extension of $g$
as in \cite[Lemma~5.17]{CN}. Straight-line interpolation with
the radial extension is a homotopy relative to the sphere
bundle, so this substitution leaves the Thom map unchanged.
In this model of \cite[Theorems~5.6 and 5.19]{CN} the
inverse image of the zero section has normal bundle
the pullback of $C\oplus E'\oplus F$. The first two summands
come from the collapse and the last from the transverse
derivative. Subtracting the trivial bundle of rank $N+k-2n$
gives precisely $\nu_P+v$ on the target.

Here the join of tensor maps need only be continuous. To obtain
a smooth representative, write a point of the source unit
sphere as $(r_i u_i)_i$ with $r_i\geq0$ and $u_i$ a unit vector
when $r_i>0$. For $0\leq t\leq1$ normalize the tuple
\[
  \bigl(((1-t)r_i+t r_i^{a_i})\,u_i^{\otimes a_i}\bigr)_i ,
\]
taking zero components to zero. The tuple never vanishes.
This homotopy starts at the join and ends at the smooth
normalization of the boundary restriction of the polynomial
map in \cite[Construction~5.22 and Lemma~5.23]{CN}.
On a closed collar of the boundary of the tubular
neighbourhood the unperturbed section $s^0$ has norm bounded
below by some $\delta>0$. Choose the transverse perturbation
$s$ of \cite[proof of Theorem~5.19]{CN} with
$\|s-s^0\|<\delta$ there. A smooth cutoff interpolates from
$s$ at the inner edge to $s^0$ near the boundary without a
zero. Rescale by a positive smooth function equal to
$1/\|s^0\|$ near the boundary and to one off the collar.
The resulting extension has the prescribed normalized boundary
and agrees with $s$ near its zero set, including its derivative.
The radial extension is needed only as a continuous Thom map.

In particular, the product $\rho_A$ of the stabilized maps
$t_{a_i}(L)$ represents $x_A$, and similarly for $B$. The
normal invariant allows changes of the target identification
by stable oriented automorphisms
\cite[Definition~5.3 and Notation~5.4]{CN}. The preceding
calculation of the path classes removes this ambiguity in the
fixed Thom group.

\subsection{The action of degree-one equivalences}
For $u>0$ prime to $p$ and a power $M$ of $L$, let
$e_u(M)=u^{-1}t_u(M)$ denote the resulting equivalence of
localized sphere spectra. The normalized tensor map is defined on
$P_\infty$ itself. It gives a section of the pullback of
$\mathcal{E}_{1,p}$ along the bundle difference, hence a map
$P_\infty\rightarrow(G/O)_{(p)}$ by the equivalence of spaces
over $\mathrm{BSO}_{(p)}$ in Lemma~\ref{lem:transport}.
This constructs the extension without taking an inverse limit
of homotopy classes on finite skeleta. For an equivalence $\sigma:\mathbf{1}\rightarrow S^v$
its multiplicative inverse under fibrewise smash is the dual
$(\sigma^{-1})^\vee:\mathbf{1}\rightarrow S^{-v}$. Products,
inverses and pullbacks by power maps are formed on $P_\infty$
with their own bundle differences. Only after restricting to
$P$ do we identify twists. These identifications need not extend.

We use the Sullivan splitting
\[
 \mathrm{BSO}_{(p)}\times\operatorname{cok}J_{(p)}
       \xrightarrow{\simeq}(G/O)_{(p)}
\]
of \cite[(5.13) and Theorem~5.18]{MM}. Here
$\operatorname{cok}J_{(p)}$ denotes the complementary factor
and $\iota_p$ the inclusion of the first factor under the
displayed equivalence. We use only the splitting of spaces.
All products of equivalences are formed before taking
coordinates. With our convention $\delta_1[f]=[F]-[E]$,
we take $\delta_1\iota_2\simeq\psi^3-1$ as in
\cite[(5.13)]{MM} and the diagram in
\cite[p.~307, proof of Lemma~5.33]{CN}. This diagram is defined
on the classifying spaces and is independent of the dimension
restriction in that lemma. At every prime $\delta_1\iota_p$ is
a rational equivalence, since the positive stable stems and
the positive homotopy groups of $\operatorname{cok}J$ are
rationally zero.

In the following action statement, a section is fixed if its
homotopy class is fixed in the space of sections of its twist.
\begin{lemma}\label{lem:action}
Suppose a degree-one equivalence over $P$ extends as a normal
invariant over $P_\infty$ at $p$. If its bundle difference
vanishes rationally on $P$, then this difference is zero in
$\widetilde{\mathrm{KO}}^0(P)_{(p)}$.
After oriented transport the equivalence fixes every stable
section of degree divisible by $p$. It acts as the identity on
all sections unless $p=2$ and $n\equiv1\pmod4$.
\end{lemma}
\begin{proof}
The second coordinate of the extension is null by
\cite[Theorem~5.28]{CN}. Since $\delta_1\iota_p$ is a rational
equivalence, the first coordinate restricts to a torsion
class on $P$. By \cite[Theorem~2]{Fu} this class is zero
except possibly when $p=2$ and $n\equiv1\pmod4$.

In the exceptional case the class restricts to zero on
$P_{n-1}$, so it is $c^*\beta$ for the collapse
$c:P\rightarrow S^{2n}$ and some
$\beta\in\pi_{2n}\mathrm{BSO}_{(2)}=\mathbb{Z}/2$.
The normal invariant is therefore $c^*w$ with
$w=(\iota_2)_*\beta$. Its bundle difference vanishes since
$\psi^3$ acts as the identity on
$\widetilde{\mathrm{KO}}^0(S^{2n})$ by Bott periodicity
and the action on the Hopf line over $S^2$.
As $\pi_{2n}\mathrm{SO}=0$, the forgetful fibration gives
a lift $\epsilon\in(\pi_{2n}^S)_{(2)}$ of $w$ with
$2\epsilon=0$. Thus after transport the equivalence represents
$1+c^*\epsilon$ in stable cohomotopy. Represent $c^*\epsilon$
on a closed disc in the top cell, relative to its boundary.
Trivialize the twist on this disc. A section of degree $d$
restricts there to a map homotopic to the constant family of
degree $d$. Its product with the relative representative is
therefore $d\epsilon$. For even $d$ this is zero already in
the relative group, and hence also in the group of sections.
\end{proof}

\begin{proof}[Proof of Proposition~\ref{prop:local}]
After padding and permuting the entries, write
\[
 a_i=p^{e_i}u_i,\qquad b_i=p^{e_i}u_i',\qquad
 U=\prod_i u_i=\prod_i u_i'.
\]
Here $e_i\geq0$ and $p\nmid u_i u_i'$. The common indexing
exists by the hypothesis on the profiles.
The identity
\[
 t_{a_i}(L)=t_{u_i}(L^{p^{e_i}})\circ t_{p^{e_i}}(L)
\]
expresses the sections as
\[
 \rho_A=U\rho E_A,\qquad \rho_B=U\rho E_B,\qquad
 \rho=\prod_i t_{p^{e_i}}(L),
\]
where $E_A=\prod_i e_{u_i}(L^{p^{e_i}})$ and $E_B$ is defined
using $u_i'$. Products denote fibrewise smash after cancelling
common source and target factors by the rotation above.
The ratio $E_AE_B^{-1}$ extends over $P_\infty$ and has
bundle difference $v_A-v_B$. This difference is rationally
zero on $P$ by the even power sums and the Chern character
of $L^a+L^{-a}$. Lemma~\ref{lem:action} therefore identifies
the two sections after transport, except possibly when
$p=2$, $n\equiv1\pmod4$ and $D$ is odd.

In the remaining case $\ell=(n+1)/2$ is odd and at least three.
Let $a$ be the
first coordinate of the ratio on $P_{n+1}$. Its second coordinate
vanishes by \cite[Theorem~5.28]{CN}, so
$(\psi^3-1)a=\sum_i(Y_{a_i}(y)-Y_{b_i}(y))$.
The calculation in \cite[proof of Proposition~4.2, equations (4.3)--(4.4) and the ensuing divisibility argument]{Sh} uses
only the common length of the lists, the oddness of all entries
and equality of the even power sums through $n-1$. It gives
$a\in 2\mathbb{Z}_{(2)}y^\ell$. Thus $a$ restricts to zero on
$P_n$ by \cite[Theorem~2]{Fu}. In particular this application
does not require equality of the Euler characteristics.

In all cases Lemma~\ref{lem:transport} identifies the localized
normal invariants, and parametrized duality identifies the
transported Pontryagin--Thom classes. The assertions on the
choice of isomorphism follow from uniqueness of transport
and the integral comparison at two.
\end{proof}

\section{An integral lift of the bordism difference}\label{sec:filt}
\subsection{The Adams filtration}
For a prime $p$ let $H\mathbb{F}_p$ be the mod-$p$
Eilenberg--Mac Lane spectrum. Write $I$ for the fibre of
$S_{(p)}\rightarrow H\mathbb{F}_p$, $T_iY=I^{\wedge i}\wedge Y$ for
the stages of the Adams tower, and $F^i\pi_kY$ for the image
of $\pi_k T_iY$ in $\pi_kY$. We use the same filtration on
stable maps, with the target replaced by its Adams tower.
We take $I^{\wedge0}=S_{(p)}$ and localize the spectra at $p$
when computing this filtration. A map that induces zero on
mod-$p$ homology has filtration at least one, and lower bounds
for filtration add under composition
\cite[Definition~2.101 and Propositions~2.102, 2.104(2)]{vN}.
The projectivity hypothesis holds because the coefficient
ring of $H\mathbb{F}_p$ is a graded field.

In applications requiring convergence, $Y$ before completion
is bounded below with degreewise finitely generated $p$-local
homotopy groups. Suspend to the connective case and write
$C_a(Y)=\operatorname{cofib}(T_aY\rightarrow Y)$.
We use the classical Adams convergence theorem
\cite[proof of Theorem~2.1.1(b) and Lemmas~2.1.12, 2.1.16]{Ra}.
We record how the filtration on the completed group restricts
to the one above. Write $Y/p^m$ for the cofibre of multiplication
by $p^m$ and $Y^\wedge_p=\operatorname{holim}_m Y/p^m$
for its $p$-completion.
Each $Y/p^m$ has degreewise finite $p$-groups as homotopy groups.
Thus the tower $T_a(Y/p^m)$ has zero homotopy limit. Since
$T_a(Y/p^m)=(T_aY)/p^m$, interchanging the two homotopy
limits gives
$\operatorname{holim}_a(T_aY)^\wedge_p=0$.

The layers $H\mathbb{F}_p\wedge T_iY$ have degreewise finite
homotopy groups by the K\"unneth formula. Hence $C_a(Y)$ is
$p$-complete and $C_a(Y)\simeq C_a(Y^\wedge_p)$, since completion
is a mod-$p$ equivalence. It follows that
$Y^\wedge_p\simeq\operatorname{holim}_a C_a(Y)$, with vanishing
Milnor $\lim^1$ by finiteness. The filtration on $\pi_kY^\wedge_p$
is complete and separated with associated graded $E_\infty$.
Its inverse image on $\pi_kY$ is the kernel filtration of
$\pi_kY\rightarrow\pi_k C_a(Y)$, namely $F^a\pi_kY$.

The normalized Thom spectrum $T_A$ has one cell in each
dimension $0,2,\ldots,2n$. We orient its top integral
homology by the complex orientation of $P$ and the Thom
isomorphism. In what follows the Hurewicz map takes values
in integral homology, localized at $p$ when appropriate.

For $s\geq1$ define $f_p(s)$ to be the classical sphere vanishing function
\[
\begin{split}
 f_2(s)&=2s-
 \begin{cases}
 1&s\equiv0,1\pmod4,\\
 2&s\equiv2\pmod4,\\
 3&s\equiv3\pmod4 ,
 \end{cases}\\
 f_p(s)&=2(p-1)s-
 \begin{cases}
 1&p\nmid s,\\
 2&p\mid s
 \end{cases}
 \qquad(p\text{ odd}).
\end{split}
\]
In particular each $f_p$ is nondecreasing.

\begin{lemma}\label{lem:fil}
The Hurewicz image of $x_A$ is $D$ times the oriented top
generator. At every prime $p$ the class $(x_A)_{(p)}$ has
mod-$p$ Adams filtration at least $\lambda_p$.
\end{lemma}
\begin{proof}
The Hurewicz assertion follows from the degree of the normal
map. We adapt Traving's argument \cite[Section~8, Proposition~11]{Kr}
to the finite spectrum $T_A$, before passage to normal bordism.
Start with the Pontryagin--Thom fundamental class of $P$ in
$\pi_{2n}P^{\nu_P}$. Factor each $t_{a_i}(L)$ into tensor maps
of prime degree. A step of degree $b$ replaces $L^e$ by $L^{eb}$.
The composite gives $x_A$ by the rotation argument of
Section~\ref{sec:local} and \cite[Theorems~5.6 and 5.19]{CN}.
In each step we smash the map of fibre spheres with the
identities of the remaining factors and of the sphere of the
complementary virtual bundle. Under the Thom isomorphism the
resulting map on homology is multiplication by $b$.
Each of the $\lambda_p$ steps with $b=p$ acts trivially on
mod-$p$ homology and hence has Adams filtration at least one.
Adding these lower bounds gives the assertion.
\end{proof}

\begin{lemma}\label{lem:remove}
Let $W$ be a finite spectrum built from cells in even dimensions
between $0$ and $2n$, with at least one $2n$-cell. Write $R$
for its $(2n-2)$-skeleton. If $z\in\pi_{2n}(W)_{(p)}$ has
filtration at least $q\geq0$ and zero Hurewicz image, it lifts
to a class of filtration at least $q$ on $R$.
\end{lemma}
\begin{proof}
Choose a lift to $\pi_{2n}(I^{\wedge q}\wedge W)$.
The connective spectrum $I$ has $\pi_0I=p\mathbb{Z}_{(p)}$,
with its usual inclusion into $\pi_0S_{(p)}$. The tensor
product formula for $\pi_0$ of connective spectra shows that
$\pi_0(I^{\wedge q})\rightarrow\pi_0 S_{(p)}$ is injective with image
$p^q\mathbb{Z}_{(p)}$. Since $W/R$ is a wedge of $2n$-spheres,
the zero Hurewicz image of $z$ implies that our lift projects
to zero in $\pi_{2n}(I^{\wedge q}\wedge(W/R))$. Exactness
gives the desired lift on $R$.
\end{proof}

\begin{lemma}\label{lem:van}
Under the hypotheses of Lemma~\ref{lem:remove}, if $q\geq1$ and $2n<f_p(q)$, then $z=0$.
\end{lemma}
\begin{proof}
For $s\geq q$ and $1\leq j\leq n$ we have
\[
 \operatorname{Ext}^{s,s+2j}_{\mathcal{A}_p}(\mathbb{F}_p,\mathbb{F}_p)=0
\]
by \cite[Theorem~3.4.5]{Ra}, where $\mathcal{A}_p$ is the
mod-$p$ Steenrod algebra. Filtering $R$ by its even cells
gives short exact sequences of cohomology modules.
The long exact sequences of Ext give vanishing of the
Adams $E_2$-term of $R$ in stem $2n$ for $s\geq q$.
By strong convergence the lift in Lemma~\ref{lem:remove}
vanishes after completion. The group $\pi_{2n}R_{(p)}$
is a finitely generated $\mathbb{Z}_{(p)}$-module and injects
into its completion.
\end{proof}

\subsection{The common Thom spectrum}
The parity of a single integer determines whether the two
stable real twists agree on $P$. In this subsection $c_1(A)$
and $c_1(B)$ denote the numbers of even entries.

\begin{lemma}\label{lem:twistdifference}
Under the hypotheses of Theorem~\ref{thm:normal}, let
$\delta=c_1(A)-c_1(B)$. Then $2^{2m}\mid\delta$ and
\[
  \xi_A-\xi_B=\frac{\delta}{2^{2m}}\,y^{m+1}
  \quad\text{in }\widetilde{\mathrm{KO}}^0(P).
\]
In particular, the twists differ if and only if $n\equiv1\pmod4$
and $\delta/2^{2m}$ is odd.
\end{lemma}
\begin{proof}
Let $G(T)=\sum_i(Y_{a_i}(T)-Y_{b_i}(T))$. Substitution of
$T=e^z+e^{-z}-2=z^2+O(z^4)$ and the even power sums give
$G(T)=T^{m+1}H(T)$ for some $H\in\mathbb{Z}[T]$.
Evaluation at $-4$ yields
$4\delta=(-4)^{m+1}H(-4)$, since $Y_b(-4)$ is $0$ for even
$b$ and $-4$ for odd $b$. Thus $\delta/2^{2m}$ is an integer
congruent to $H(0)$ modulo two. By \cite[Theorem~2]{Fu},
$y^{m+2}=2y^{m+1}=0$, and $y^{m+1}$
is nonzero precisely for $n\equiv1\pmod4$. Evaluating $G$
at $y$ proves the assertion.
\end{proof}

\begin{proposition}\label{prop:compare}
Suppose $n\geq3$ and the total degrees and Pontryagin
coefficients agree. There exist a finite Thom spectrum $W$
with cells in dimensions $0,2,\ldots,2n$, a map from $W$
to the Thom spectrum of $\mathcal{B}$ and a class
$z\in\pi_{2n}W$ with the following properties.
\begin{enumerate}
\item $W^{(2n-2)}=(P_{n-1})^{\xi_A}$, with the exponent denoting restriction of the twist.
\item $z$ has zero Hurewicz image and mod-$p$ filtration at least $\lambda_p$ for every prime $p$.
\item $z_{(p)}=0$ whenever $V_p(A)=V_p(B)$.
\item The image of $z$ in the bordism group of $\mathcal{B}$ is the difference of two normal $(n-1)$-smoothings of $X_n(B)$ and $X_n(A)$.
\end{enumerate}
\end{proposition}

\begin{proof}
If $\xi_B\cong\xi_A$ stably, take $W=T_A$ and
$z=x_B-x_A$ using an oriented stable isomorphism.
When the dyadic profiles agree, choose the isomorphism
given by Proposition~\ref{prop:local}. The comparison at
odd primes is independent of this choice. The map on Thom
spectra is induced by the inclusion into
$P_\infty$ and a constant second coordinate.
The assertions follow from Proposition~\ref{prop:local} and
Lemma~\ref{lem:fil}.

If the twists differ, Lemma~\ref{lem:twistdifference} gives
$n\equiv1\pmod4$ and unequal numbers of even entries. In
particular $D$ is even. The difference restricts to zero on
$P_{n-1}$ by \cite[Theorem~2]{Fu}. Exactness for the top cell
gives a virtual oriented bundle $\omega$ of rank zero on
$S^{2n}$ such that
\[
 \xi_B-\xi_A=c^*\omega,\qquad
 [\omega]\in\widetilde{\mathrm{KO}}^0(S^{2n})=\mathbb{Z}/2,
\]
where $c$ collapses the lower skeleton. Take
\[
 W=(P\vee S^{2n})^{\xi_A\vee\omega}.
\]
Let $i:T_A\rightarrow W$ be induced by the first inclusion. Pinch a
disc in the top cell to obtain a cellular map
$P\rightarrow P\vee S^{2n}$ of degrees $(1,1)$, fixing the lower
skeleton and projecting to a map homotopic to the identity
of $P$. The pullback of $\xi_A\vee\omega$ along this map
is stably isomorphic to $\xi_B$. Choosing an oriented
identification gives $j:T_B\rightarrow W$. Thus $W$ has the required
lower skeleton and two top cells.

Let $g:S^{2n}\rightarrow S^{2n}$ have degree two. Since
$2[\omega]=0$, the bundle $g^*\omega$ and the normalized
stable normal bundle of the source sphere are both stably
trivial. An oriented stable identification defines a class
$u\in\pi_{2n}((S^{2n})^\omega)$. Denote its image in
$\pi_{2n}W$ by the same letter. Its homology vector is
$(0,2)$, so its mod-two Hurewicz image vanishes and it has
mod-two Adams filtration at least one. Define
\[
 z=j_*x_B-i_*x_A-(D/2)u .
\]
The homology vector is $(D,D)-(D,0)-(0,D)=0$.
Multiplication by an integer divisible by $p^a$ raises
filtration by at least $a$. For odd $p$ we have
$\nu_p(D/2)=\lambda_p$. At two, $u$ supplies the additional
stage required since $\nu_2(D/2)=\lambda_2-1$.
Lemma~\ref{lem:fil} now gives the claimed filtration.

Map $P$ into $\mathcal{B}$ as before. On the extra sphere use
a constant first coordinate and lift $\omega$ to
$\mathrm{BO}\langle n+1\rangle$ in the second coordinate. The cover
induces an isomorphism on $\pi_{2n}$, so this lift exists and
becomes nullhomotopic after pullback by $g$. The resulting
framing of the source sphere is homotopic to a bounding one
since $2n\equiv2\pmod8$ and $\pi_{2n}\mathrm{SO}=0$. Hence $u$ maps
to zero in normal bordism. More explicitly, let $h$ denote
the pinch map, $r_P,r_S$ the wedge projections, and
$\widetilde{\omega}$ the chosen lift. The two coordinates
of the normal structure representing the image of $j_*x_B$
are $r_Ph f_B$ followed by $P\hookrightarrow P_\infty$ and
$\widetilde{\omega}r_Sh f_B$. Its bundle identification is
the one defining $j$. Since $r_Ph\simeq\operatorname{id}_P$,
the first coordinate is the hyperplane map up to homotopy,
as it is for $i_*x_A$. Both structures are therefore normal
smoothings over the stated $\mathcal{B}$.

The choices defining $z$ and the map to the bordism spectrum
are now fixed. At an odd prime the extra bundle $\omega$ is
stably trivial after localization. A trivialization gives a splitting
\[
 W_{(p)}\simeq (T_A)_{(p)}\vee S^{2n}_{(p)} .
\]
Indeed, the Thom spectrum of the wedge is a pushout over
the bottom sphere. Choose the nullhomotopy of $\omega$ in
$\mathrm{BSO}_{(p)}$ relative to the wedge point. This splits
the second Thom spectrum as $S_{(p)}\vee S^{2n}_{(p)}$ relative
to the bottom sphere. The retraction onto $(T_A)_{(p)}$ is
the Thom map of $r_P$ with the resulting identification of
twists. By $r_Ph\simeq\operatorname{id}_P$, its composite with $j$
represents the unique homotopy class of transport from
Section~\ref{sec:local}. The projection of
$u$ factors through the bottom sphere. The trivialization of
$g^*\omega$ used to define $u$ and the pullback of our local
trivialization of $\omega$ differ by an element of
$\pi_{2n}\mathrm{SO}_{(p)}=0$. Hence the bottom component is
represented by the bounding framing and vanishes. Thus at every
odd prime, regardless of the profiles, the projection of
$z_{(p)}$ to $(T_A)_{(p)}$ is the transported difference
$x_B-x_A$. Its projection to the extra sphere is zero by degree.
When the profiles agree, Proposition~\ref{prop:local} gives
vanishing of the first projection as well.
\end{proof}

\subsection{Truncation of the valuation profiles}
The following use of power maps applies at all primes, including two.
It removes an arbitrarily long tail of the valuation profile
without appealing to any calculation of stable stems. For $P=P_n$
write $[b]$ for the self-map classifying $L^b$, for integers $b\geq0$,
with $[0]$ the constant map. These maps are unique up to homotopy
since $P\rightarrow P_\infty$ is $(2n+1)$-connected. Retain
$a_{+}$ from the introduction. For $h\geq1$ let $V_{p,h}(A)$ be
the multiset obtained from $V_p(A)$ by replacing each $e$ by
$\min(e,h)$, with multiplicities.

\begin{theorem}\label{thm:truncprofile}
Proposition~\ref{prop:local} holds with the equality of profiles
replaced by $V_{p,2a_{+}}(A)=V_{p,2a_{+}}(B)$.
\end{theorem}

\begin{lemma}\label{lem:binom}
Let $E$ be a spectrum, $\alpha\in\widetilde{E}^0(P)$ and
$\lambda:\widetilde{E}^0(P)\rightarrow H$ a homomorphism of abelian
groups. The function on nonnegative integers
\[
 d(b)=\lambda([b]^*\alpha)
\]
has zero $(n+1)$st forward difference. If $d(ub)=d(b)$
for every $b\geq0$ and every positive integer $u$ prime to
$p$, then $d(p^{a_{+}})=0$.
\end{lemma}
\begin{proof}
Use the multiplication on $P_\infty$ classifying tensor product.
The suspension spectrum with disjoint basepoint is a ring spectrum
and the stable diagonal of $P_+$ defines a convolution product
on stable maps from $P_+$ into this ring spectrum. The map induced
by inclusion is $1+x$, where $1$ is the constant map at the
multiplicative identity and $x$ is reduced and lands in the reduced
summand. Its $b$th convolution power is induced by $[b]$ followed by
inclusion. We have $x^{n+1}=0$ since this product factors through
the smash of $n+1$ reduced copies of $P_\infty$, whose bottom
cell has dimension $2n+2$. Thus the $(n+1)$st difference of the
powers is zero. This identity holds already with target
$\Sigma^\infty P_+$. Indeed, the quotient of $\Sigma^\infty
(P_\infty)_+$ by this spectrum starts in dimension $2n+2$.
Both the source $\Sigma^\infty P_+$ and its suspension have
dimension at most $2n+1$, so passage to the larger target
is injective on these homotopy classes.
Composition with $\alpha$ and application of $\lambda$ give the
first assertion.

For $1\leq j\leq n+1$ one has $\nu_p(p^{a_{+}}+j)=\nu_p(j)$, whence
$d(p^{a_{+}}+j)=d(j)$. Subtract the forward difference identities at
$p^{a_{+}}$ and at zero. Only the terms with $j=0$ remain. Their common
coefficient is $(-1)^{n+1}$, and $d(0)=0$.
\end{proof}

\begin{lemma}\label{lem:tail}
For every $j\geq 2a_{+}$ the fibrewise map $t_p(L^{p^j})$ is
$p$ times a degree-one equivalence obtained from products,
inverses and pullbacks of the $e_u(L^b)$, after oriented stable
bundle identification over $P$.
\end{lemma}
\begin{proof}
Write $y_b=(L^b)_{\mathbb{R}}-2$ and let $I$ be the additive
subgroup of $\widetilde{\mathrm{KO}}^0(P)$ generated by
$y_{ub}-y_b$ with $(u,p)=1$ and $u,b>0$. Apply
Lemma~\ref{lem:binom} to $y_1$ and the quotient by $I$.
It gives $y_{p^{a_{+}}}\in I$. The subgroup $I$ is preserved by
$[p]^*$, so $y_{p^{a_{+}+1}}-y_{p^{a_{+}}}\in I$ as well. By expressing
this difference in the indicated generators we obtain a product
$E$ of the normalized equivalences and their inverses with that
bundle difference on $P$. Set $M=L^{p^{a_{+}}}$. After stable
identification the expression
\[
                  F=t_p(M)E^{-1}
\]
is an ordinary class of degree $p$ in $\pi_S^0(P)_{(p)}$,
where $\pi_S^0(P)$ denotes the unreduced stable cohomotopy ring.

We claim $[u]^*F=F$ for every $u>0$ prime to $p$. The identity
$t_p(M^u)t_u(M)=t_u(M^p)t_p(M)$ for compositions implies
\[
 [u]^*F=F\cdot e_u(M^p)e_u(M)^{-1} E([u]^*E)^{-1}
\]
in stable cohomotopy by cancellation of the source and target
spheres. The multiplier is formed as a product on $P_\infty$
with its own bundle difference. Only on $P$ do we use the
vanishing of this difference to regard it as untwisted.
Uniqueness of transport makes the identification compatible
with that used for $[u]^*F$. Since $F$ has degree $p$,
Lemma~\ref{lem:action} shows that the multiplier fixes $F$.

Now apply Lemma~\ref{lem:binom} to the reduced class $F-p$ with
$\lambda$ the identity. It follows that $[p^{a_{+}}]^* F=p$.
Pulling back the equation for $F$ along $[p^{a_{+}}]$ gives the assertion
at $j=2a_{+}$. Further pullbacks prove all the other cases.
\end{proof}

\begin{proof}[Proof of Theorem~\ref{thm:truncprofile}]
After padding and reordering we have common truncated valuations
\[
 f_i=\min(\nu_p(a_i),2a_{+})=\min(\nu_p(b_i),2a_{+}).
\]
Factor the two systems of tensor maps at $L^{p^{f_i}}$.
Their initial factors coincide. For each side the remaining
$p$-power steps contribute a scalar
$p^{\lambda_p-\sum_i f_i}$ times a product of degree-one equivalences
as in Lemma~\ref{lem:tail}. The remaining unit steps contribute
the common scalar $D/p^{\lambda_p}$ times such a product. The ratio of
the two products of equivalences has rationally zero bundle
difference by equality of Pontryagin coefficients. If the full
profiles differ then $p\mid D$, so the ratio fixes the composite
of degree $D$ by Lemma~\ref{lem:action}. For equal profiles
we use Proposition~\ref{prop:local}. The passage to
integral transport at two and to the Thom classes is exactly the
one in Section~\ref{sec:local}. This also shows that the twist
discrepancy in Proposition~\ref{prop:compare} cannot arise when the
dyadic truncated profiles agree.
\end{proof}

\section{Divisibility counts and common tensor factors}\label{sec:arithmetic}
Write $c_j(A)=\#\{i:\nu_p(a_i)\geq j\}$ and likewise for
$B$. At a prime with different profiles let $d$ be the first index
with $c_d(A)\neq c_d(B)$. For $j<d$ write $c_j$ for the common count.

\subsection{A sharp divisibility theorem for the first unequal count}
Fix $p$ and $m$ and retain the polynomials $Y_b$ of
Section~\ref{sec:local}.

\begin{proof}[Proof of Theorem~\ref{thm:optimal}]
Let $R=\mathbb{Z}_{(p)}$ and $V=(T)\subset R[T]/(T^{m+1})$.
Write $Y_b$ also for the image of the polynomial in $V$.
For $b\geq1$ the original polynomial is monic of degree $b$,
so $Y_1,\ldots,Y_m$ form an $R$-basis. Substituting $X=\exp z$
in the defining identity gives
\[
  Y_b(e^z+e^{-z}-2)
  \equiv 2\sum_{j=1}^m \frac{b^{2j}z^{2j}}{(2j)!}
             \pmod{z^{2m+2}} .
\]
The substitution is injective on $V\otimes\mathbb{Q}$ since
$e^z+e^{-z}-2$ starts with $z^2$. Thus the coefficients of
$Y_b$ in $V$ are rational polynomials in $b$ of degree at most
$2m$, and equality of the even power sums gives
$\sum_i Y_{a_i}=\sum_i Y_{b_i}$.

For $u>0$ define $\Psi_u(H)=H(Y_u)$ on $V$.
Then $\Psi_u Y_b=Y_{ub}$. Let $I$ be the $R$-span of all
$Y_{ub}-Y_b$ with $u,b>0$ and $p\nmid u$.
At two let $g=3$, and at an odd prime take an integer $g>1$
generating the units modulo $p^2$. The elements $\pm g^k$,
$k\geq0$, exhaust all unit residues modulo every power of $p$.
For odd primes this follows by lifting a primitive root,
and for two by $\nu_2(3^{2^i}-1)=i+2$ for $i\geq1$ and reduction
modulo eight. We claim $I=(\Psi_g-1)V$.
Indeed the matrix of $\Psi_g-1$ in the powers of $T$ is triangular
with diagonal $g^{2i}-1$, $1\leq i\leq m$, so its cokernel is a finite
$p$-group. The claim follows by telescoping for $u=g^k$, and then
for every unit by approximation, since $Y_{-b}=Y_b$ and the finitely
many coefficients of $Y_b$ are rational polynomials in $b$.
Explicitly, matching $u$ to $\pm g^k$ modulo a sufficiently high
power of $p$ makes the coefficient differences divisible by the
exponent of the cokernel. The reverse inclusion follows from
the displayed basis.

For $j\geq1$ write $u_j=p^{j-1}$, $\ell_j=\varphi(p^j)$ and
$e_j=\lfloor 2m/\ell_j\rfloor$. The determinant calculation gives
\[
          \log_p|V/I|=\sum_{i=1}^m\nu_p(g^{2i}-1)=\sum_{j\geq1}e_j.
\]
At an odd prime the contribution is zero unless $(p-1)\mid2i$,
in which case it is $1+\nu_p(2i/(p-1))$.
At two the left sum is $3m+\nu_2(m!)$ and the right sum is
$2m+m+\sum_{k\geq1}\lfloor m/2^k\rfloor$.

In $V/I$, positive indices of equal $p$-adic valuation give
the same class. Let $V_j$ be the subgroup generated there by
$Y_{u_i}$ for $i\geq j$. Then $V_1=V/I$ and $V_j=0$ for large
$j$ by polynomial continuity at zero. We prove that the order
of the cyclic quotient $V_j/V_{j+1}$ divides $p^{e_j}$.
Write $u=u_j$, $\ell=\ell_j$, $e=e_j$, $s=(e+1)\ell-1\geq2m$.
The $s$th forward difference of $Y_{b+u}-Y_b$ is zero since
translation minus the identity lowers its degree. At zero this gives
\[
       \sum_{b=0}^s(-1)^b\binom{s}{b}(Y_{b+u}-Y_b)=0 .
\]
Terms with $u\nmid b$ vanish in $V/I$. Modulo $V_{j+1}$ the
coefficient of $Y_u$ is
\[
      \lambda_s=\sum_{b\equiv0\ (pu)}(-1)^b\binom{s}{b}
              -\sum_{b\equiv(p-1)u\ (pu)}(-1)^b\binom{s}{b} .
\]
Indeed $Y_0=0$ and the only changes between zero and $Y_u$ occur
at these two residues. This is the constant coefficient of the
remainder of $(1-X)^s$ modulo
$\Phi_{p^j}(X)=\sum_{k=0}^{p-1}X^{ku}$, by reduction first
modulo $X^{pu}-1$ and then by this monic polynomial.
In the first remainder only exponents $(p-1)u+t$, $0\leq t<u$,
still require reduction. Replacing $X^{(p-1)u+t}$ by
$-\sum_{k=0}^{p-2}X^{ku+t}$ changes the constant term only for
$t=0$.

In $R[X]/(\Phi_{p^j})$ write $(1-X)^\ell=pU$.
One can take $U=((1-X)^\ell-(-1)^\ell\Phi_{p^j})/p$, whose
coefficients lie in $R$ by reduction modulo $p$ and whose value
at one is $-(-1)^\ell$. Thus after division by $p^e$ the remainder
reduces modulo $p$ to
\[
              U(1)^e(1-X)^{\ell-1}
                 \quad\text{in }\mathbb{F}_p[X]/((1-X)^\ell).
\]
Its constant coefficient is a unit. Hence $\nu_p(\lambda_s)=e$.
All the cyclic quotient orders must now be exactly $p^{e_j}$,
since their product is $|V/I|$.
For $i<d$ the two lists have equal numbers of entries of
valuation $i-1$, by the length and count equalities.
Terms of valuation at least $d$ vanish modulo $V_{d+1}$.
The relation in $V$ therefore reduces to
\[
  -(c_d(A)-c_d(B))Y_{u_d}=0\quad\text{in } V_d/V_{d+1},
\]
which proves divisibility.

For all powers through $N$ the preceding argument with
$m=\lfloor N/2\rfloor$ suffices unless $p=2,d=1$ and $N$ is odd,
since every other $\ell_d$ is even. In the exceptional case
$G(X)=\sum_i X^{a_i}-\sum_i X^{b_i}$ is divisible by
$(X-1)^{N+1}$, as is seen by differentiating at one.
Now $G(-1)=2(c_1(A)-c_1(B))$, giving the extra factor of two.

To prove sharpness for all powers through $N$, set
$u=p^{d-1}$, $\ell=\varphi(p^d)$, $e=\lfloor N/\ell\rfloor$.
Use signed sums of symbols $\langle b\rangle$ for differences of lists.
For $s\geq N$ define
\[
  \mathcal{D}_s=\sum_{b=0}^{s}(-1)^b\binom{s}{b}
        \bigl(\langle p^d+b+u\rangle-\langle p^d+b\rangle\bigr).
\]
The length and powers through $N$ cancel by finite differences.
Counts below $d$ cancel term by term and the discrepancy at $d$
is $-\lambda_s$, with $\lambda_s$ defined by the same two
residue sums as above. The greatest common divisor of these
discrepancies is $p^e$. Indeed $s\geq N\geq e\ell$, so the
remainder of $(1-X)^s$ is divisible by $p^e$, and
$s=(e+1)\ell-1$ attains this valuation.
The relation $\Phi_{p^d}(1-Z)=0$ at $Z=1-X$ gives a recurrence
of order $\ell$ for $\lambda_s$, with constant coefficient $p$ and
leading coefficient $\pm1$. A common divisor of
$\lambda_N,\ldots,\lambda_{N+\ell-1}$ divides $p^N\lambda_0=p^N$
by applying the recurrence backwards. Since
$N\leq(e+1)\ell-1\leq N+\ell-1$, the greatest common divisor of
this finite block is $p^e$. B\'ezout's identity gives an
integer combination of its signed lists with discrepancy
exactly $p^e$.

Finally let $A_0,B_0$ be the products on the two sides of this
combination. Choose an integer $v>1$ prime to $p$ and consider
\[
 \mathcal{R}_j=\langle v^{j+2}\rangle-2\langle v^{j+1}\rangle+\langle v^j\rangle,\qquad 0\leq j<N.
\]
They preserve length, product and all positive $p$-counts.
Their matrix of power sums of orders $1,\ldots,N$ is
$M_{ij}=(v^i-1)^2(v^i)^j$, with nonzero determinant by
Vandermonde. Take $W=p^d|\det M|$ and add
$\langle W B_0\rangle-\langle W A_0\rangle$. The products now agree and the counts through
$d$ have not changed. The differences of the power sums are
multiples of $\det M$. By the adjugate formula an integral
combination of the $\mathcal{R}_j$ cancels these differences.
Positive and negative multiplicities give genuine lists of
positive integers.
Taking $N=2m$ proves the first sharpness assertion as well.
\end{proof}

Taking $N=n$ in the construction gives multidegrees to which
Theorem~\ref{thm:allmom8} applies. Bertini's theorem gives
smooth complete intersections of these multidegrees.

\subsection{Power sums and elementary symmetric functions}\label{sec:tests}
Write $s_p(k)$ for the sum of the base-$p$ digits of $k$,
and use $\nu_p(0)=+\infty$. We will use the bound
\[
  \frac{s_p(k)}{p-1}+\nu_p(k)\leq 1+\lfloor\log_p k\rfloor
  \qquad(k\geq1),
\]
since the last $\nu_p(k)$ digits vanish.
For lists $X,Y$ of integers let
$P_X(T)=\prod_{x\in X}(1-xT)$ and similarly for $Y$.
Write $B_j=\sum_{x\in X}x^j-\sum_{y\in Y}y^j$. If
$\nu_p(B_j/j)\geq b$ for $1\leq j\leq i$ and $b$ is an integer,
the coefficients of $P_X-P_Y$ through degree $i$ have
valuation at least $b$. For $b\leq0$ this is immediate.
For $b>0$ use
\[
       P_X/P_Y=\exp\left(-\sum_{j\geq1}B_j T^j/j\right)
\]
and $kb-\nu_p(k!)\geq b$ for $k\geq1$.

For lists of equal product with distinct profiles let $t$ be
the smaller of the two counts at $d$ and write $q=\lambda_p$.
The tails of the counts starting at $d$ sum to the same
integer on both sides, so $t\geq1$ and $q\geq d(t+\Delta)$.
In the rest of this section interchange $A$ and $B$ if necessary
so that $c_d(A)=t$ and $c_d(B)=t+\Delta$. If $d\geq2$, let
$i=c_1-t$. The $i$ entries of $A$ with valuations in
$[1,d-1]$ have total valuation $w$ satisfying
\[
 i\leq w\leq q-dt-\Delta,\qquad i\leq w-d+2 .
\]
Indeed the omitted positive valuations sum to
$(d-1)t+\sum_{j\geq d}c_j(A)\geq dt+\Delta$. There is at least
one valuation $d-1$. In the elementary symmetric function of
degree $i$ on the $p$-divisible entries of $A$, the product of
the entries of valuation less than $d$ is the unique term of
least valuation. On side $B$ there are only $i-\Delta$ such
entries. Their valuations sum to $w-(d-1)\Delta$, since the
counts agree below level $d$. Even the $i$ smallest positive
valuations on this side sum to at least
$w-(d-1)\Delta+d\Delta=w+\Delta$. Thus the discrepancy has
valuation $w$, or $2w$ when using squares.

\begin{proof}[Proof of Theorem~\ref{thm:allmom8}]
Fix $p$ and write $N=N_p$ and $q=\nu_p(D)$.
Suppose the profiles differ and $q\leq N+1$. Then $q\geq2$,
so $N\geq1$. Let $p^{b-1}\leq N<p^b$. Set
$\Delta=|c_d(A)-c_d(B)|$ at the first difference.
Since $\sum_{j\geq1}c_j=q$ on both sides, the smaller count $t$
there is positive. By Theorem~\ref{thm:optimal},
$\Delta\geq p^{\lfloor N/p^{d-1}\rfloor}$. Hence $d\geq2$,
since $1+p^N>N+1$. Also $d+\Delta\geq b+2$. For $d\leq b$
use $p^{p^{b-d}}\geq b-d+2$, and for $d>b$ use $\Delta\geq1$.

Let $G(X)=\sum_i X^{a_i}-\sum_i X^{b_i}$.
Equality of the lengths and of the first $n$ power sums gives
$(X-1)^{n+1}\mid G(X)$. Over the $p$-adic cyclotomic field use
the coefficient weight $\nu_p$ and variable weight $1/(p-1)$
on $T=X-1$, taking the minimum weight of the monomials.
For each $p$th root of unity $\zeta$, $\zeta(1+T)-1$ has weight
at least $1/(p-1)$. Consequently the polynomial
\[
            H(1+T)=p^{-1}\sum_{\zeta^p=1}G(\zeta(1+T))
\]
has weight at least $(n+1)/(p-1)-1$ and retains precisely
the entries divisible by $p$. If $B_j$ is their discrepancy
of ordinary $j$th powers, substitution $T=\exp z-1$ gives
\[
 \nu_p(B_j)\geq (n+1-s_p(j))/(p-1)-1 ,
\]
where $s_p$ denotes the digit sum. Indeed the multiplier of
$[T^i]H(1+T)$ is a sum of multinomials with $i$ positive parts,
each of valuation at least $(i-s_p(j))/(p-1)$ by Legendre's
formula. The digit bound above and $n+1>(p-1)N$ give
$\nu_p(B_j/j)>N-2-\lfloor\log_p j\rfloor$.
The valuation is integral, so
$\nu_p(B_j/j)\geq N-1-\lfloor\log_p j\rfloor$.

Take $i=c_1-t$, so $1\leq i\leq N$. The exponential argument of
Section~\ref{sec:tests} now applied to the unsquared entries
shows that the discrepancy of their elementary symmetric
functions of index $i$ has valuation at least $N-b$.
Thus $N-b\leq w\leq q-d-\Delta\leq q-b-2$, contradicting
$q\leq N+1$.

Write $c(TX)$ for the total Chern class. The normal exact
sequence gives $c(TX)=(1+h)^{n+r_0+1}\prod_i(1+a_i h)^{-1}$.
Taking formal logarithms shows that the two top Chern classes
have the same coefficient of $h^n$. Since $\int_X h^n=D$,
the Chern--Gauss--Bonnet theorem gives equal Euler characteristics.
The even power sums give equal Pontryagin coefficients.
Construct $z$ by Proposition~\ref{prop:compare}.
At each prime it vanishes by part~(3) of that proposition
if the profiles agree, and otherwise by Lemma~\ref{lem:van}
since $f_p(N_p+2)>2n$. Hence $z=0$, so part~(4) supplies
bordant normal smoothings. The argument after
Theorem~\ref{thm:normal} now gives the oriented diffeomorphism.
\end{proof}

\subsection{An odd-primary estimate from the even power sums}
\begin{proposition}\label{prop:oddnum}
Let $p$ be an odd prime. Under the hypotheses of
Theorem~\ref{thm:normal}, write $q=\lambda_p$
and $N=N_p$.
If the profiles differ and $q\leq N$, then
\[
      2q\geq N+5+\lfloor\log_p N\rfloor+\mathbf{1}_{\{p=3\}} .
\]
If $p=3$, the profiles differ, $q\leq N$ and $N\geq9$, then
$q\geq10$.
\end{proposition}
\begin{proof}
Here $N\geq q\geq2$. Write $\ell=\lfloor\log_p N\rfloor$ and
$\epsilon=\mathbf{1}_{\{p=3\}}$. Since $2m\geq(p-1)N$,
Theorem~\ref{thm:optimal} gives
$\Delta\geq p^{\lfloor N/p^{d-1}\rfloor}$.
Consequently $d\geq2$ and $d+\Delta\geq \ell+3$. Indeed $d=1$
would give $q\geq1+p^N$, and for $d\leq \ell+1$ one has
$\Delta\geq p^{p^{\ell+1-d}}\geq \ell+3-d$.

Using the untruncated polynomials $Y_b$, let $G(T)=\sum_i(Y_{a_i}(T)-Y_{b_i}(T))$, with
$T=X+X^{-1}-2$. We have $T^{m+1}\mid G(T)$. At three,
$G(-3)=0$ by evaluating at a primitive cube root of unity,
since the first counts agree. Thus $(T+3)^\epsilon T^{m+1}$
divides $G(T)$ over the integers.

Give $U=X-1$ weight $1/(p-1)$ and coefficients their $p$-adic
valuation. Over the $p$-adic cyclotomic field, each substitution
$X=\zeta(1+U)$ with $\zeta^p=1$ gives $T=(X-1)^2/X$ weight
at least $2/(p-1)$, since $X^{-1}=\zeta^{-1}(1+U)^{-1}$ has weight zero. At three $T+3$ has weight at least one.
The constant summands cancel because the lists have the same
length. Averaging over the $p$ substitutions retains the terms
$X^b+X^{-b}$ with $p\mid b$. The average vanishes at $U=0$
because $c_1(A)=c_1(B)$. Its weight is
at least $(2m+2)/(p-1)+\epsilon-1$. Substitute $U=\exp z-1$.
The coefficient of $z^{2j}$ multiplied by $(2j)!$ is $2B_j$
for the lists of squares of the $p$-divisible entries.
The multinomial estimate from the preceding proof yields
\[
 \nu_p(B_j/j)\geq
 \left\lceil\frac{2m+2-s_p(2j)}{p-1}\right\rceil+\epsilon-1-\nu_p(j)
 \geq N-1+\epsilon-\lfloor\log_p(2j)\rfloor .
\]
The last inequality follows from the digit bound applied to
$2j$, since $\nu_p(2j)=\nu_p(j)$ and $2m+2>(p-1)N$.
If the asserted bound on $2q$ failed, then
\[
  2i\leq 2w\leq 2q-2\ell-6<N-1-\ell+\epsilon\leq N .
\]
Thus $\lfloor\log_p(2j)\rfloor\leq\ell$ for $1\leq j\leq i$.
The coefficient comparison at index $i$ for the squared entries
would give $2w\geq N-1+\epsilon-\ell$, a contradiction.

Finally suppose $p=3$, $N\geq9$ and $q\leq9$. The divisibility
of $\Delta$ and $q\geq d(1+\Delta)$ force $d\geq4$.
Then $w\leq4$ and $i\leq2$. Since $s_3(2)=s_3(4)=2$, the first
lower bound gives $2w\geq N$, a contradiction.
\end{proof}

\section{The weight-zero summand at an odd prime}\label{sec:weights}

Fix an odd prime $p$. We work $p$-locally and retain the hypotheses of
Theorem~\ref{thm:normal}. Throughout the odd-primary argument, $r$ denotes
the cell spacing. Write
\[
 r=2(p-1),\qquad N=N_p=\lfloor n/(p-1)\rfloor,\qquad
 P=P_n,\qquad R_n=(P_{n-1})^{\xi_A}.
\]
In the proof of Proposition~\ref{prop:compare}, the extra
sphere, when present, splits off at $p$ and the projection
of $z_{(p)}$ to it is zero. We may therefore regard $z_{(p)}$
as $x_B-x_A$ in $\pi_{2n}T_A$ using the transport of
Section~\ref{sec:local}.

\begin{theorem}\label{thm:eigen}
There is a splitting of the skeletal filtration of $T_A$ into
$p-1$ summands indexed by $w\in\mathbb{Z}/(p-1)$. The summand of weight $w$
has precisely the cells of dimensions $2n-2i$ with
$0\leq i\leq n$ and $i\equiv w\pmod{p-1}$. The class $z_{(p)}$
belongs to weight zero. It lifts with Adams filtration at least $\lambda_p$
to the weight-zero summand $R_n^{[0]}$ of $R_n$, whose cells are in
dimensions
\[
                  2n-rj,\qquad 1\leq j\leq N .
\]
\end{theorem}

\begin{proof}
Choose a positive integer $u$ whose reduction generates $\mathbb{F}_p^\times$.
The map $f:P\rightarrow P$ that raises each homogeneous coordinate to the
$u$th power preserves the coordinate flag and satisfies $f^*L\cong L^u$.
For the lists of common length $r_0$, write
$V_A=\bigoplus_{a\in A}L^a$ and $V_*=L^{\oplus r_0}$, with repetitions
included in the direct sum. Thus $v_A=(V_A-V_*)_{\mathbb{R}}$. We use the
underlying real bundles for sphere spectra. Define
\[
 b_A=u^{-r_0}\bigwedge_a t_u(L^a):S^{V_A}\longrightarrow S^{f^*V_A}
\]
and define $b_*$ in the same way for the list of ones. Both are
fibrewise equivalences of degree one. Cancelling the source factors
gives an equivalence
\[
 B_A:S^{v_A}\longrightarrow S^{f^*v_A}.
\]
Explicitly, on the fibrewise function spectrum from $S^{V_*}$ to
$S^{V_A}$ this is postcomposition by $b_A$ and precomposition by
$b_*^{-1}$. On the spectrum of sections let
$\Phi_A=(B_A^{-1})_* f^*$. For the section $\rho_A$ defining $x_A$,
the identity
\[
 t_u(L^a)\circ t_a(L)=t_a(L^u)\circ t_u(L)
\]
on each line gives $\Phi_A\rho_A=\rho_A$ in the group of components.

To compare the action on the two sections, choose a path of stable
oriented bundles from $V_B$ to $V_A$ after localization. Such a path
exists because the even power sums agree and $\mathrm{KO}^0(P)$ has no odd
torsion. The classes of $b_A$ and $b_B$ over $P$ extend to
$P_\infty$. Their ratio has rationally trivial bundle
difference on $P$. By Lemma~\ref{lem:action}, applied to
the ratio at this odd prime, the two classes agree.
The induced path of bundle differences
agrees up to homotopy relative to its ends with the path obtained by
applying $f^*-1$ to our chosen path, since
$\widetilde{\mathrm{KO}}^{-1}(P)_{(p)}=0$. Consequently $b_A$ and $b_B$
correspond under transport of both source and target. The common
factor $b_*$ gives the same assertion for $B_A$ and $B_B$.
Thus $\Phi_A$ fixes both sections in the group of components.

For $0\leq i\leq n+1$ define the relative section spectrum
\[
 E_i=\Sigma^{2n}\operatorname{fib}\big(
 \Gamma(P,S^{v_A})\longrightarrow\Gamma(P_{i-1},S^{v_A})\big).
\]
We have $E_{n+1}=0$. By parametrized Atiyah duality as in
Section~\ref{sec:local}, $E_0\simeq T_A$ and the section
classes correspond to the Pontryagin--Thom classes.
Here the suspension by $2n$ replaces $-TP$ by its rank-zero
normalization $\nu_P$.
The successive quotients $E_i/E_{i+1}$ are spheres $S^{2n-2i}$,
by taking sections relative to the boundary of the $2i$-cell.
This filtration agrees with the skeletal filtration. Indeed $E_i$
has cells only in dimensions at most $2n-2i$, whereas the quotient
of $T_A$ by its $(2n-2i)$-skeleton starts in dimension $2n-2i+2$.
The groups of maps from $E_i$ and from $\Sigma E_i$ to this quotient
both vanish. Thus $E_i\rightarrow T_A$ lifts uniquely up to homotopy to that
skeleton. The lift induces an isomorphism on homology, as one sees
from the even-dimensional successive quotients, and hence is an
equivalence. The same uniqueness gives compatibility for consecutive
arrows. Choosing these homotopies identifies the two finite diagrams.

The operator $\Phi_A$ acts on the whole sequence $E_i$, using the same
fibre equivalence restricted to every subspace in the flag. It acts
by $u^i$ on $E_i/E_{i+1}$. Indeed its fibre degree is one and
$f^*$ multiplies the relative cohomology generator in degree $2i$
by $u^i$. Write $\Phi$ for this suspended operator. For each $w$
form the endomorphism of the filtered spectrum
\[
 C_w=\prod_{\substack{0\leq k\leq n\\ k\not\equiv w\bmod (p-1)}}
             (\Phi-u^k).
\]
Take its mapping telescope at each stage, denoting the resulting
filtration by $E_i^{[w]}$. The telescope commutes with cofibres.
On the $i$th quotient $C_w$ has unit degree for $i\equiv w$
and degree zero otherwise. Hence the map from $E_i$ to the finite
direct sum of these telescopes, given by the initial inclusions,
is an equivalence on every successive quotient and therefore at every
stage. This also shows directly that the summands have finite cell
models with the asserted cells.

For $w\neq0$ the factor $\Phi-1$ occurs in $C_w$, so the image of
each fixed class in that telescope is zero. The projection to weight
zero preserves Adams filtration by naturality and the projected
difference still has zero Hurewicz image. Applying
Lemma~\ref{lem:remove} to $E_0^{[0]}$ lifts it with the required
filtration to $E_1^{[0]}=R_n^{[0]}$.
\end{proof}

\begin{corollary}\label{cor:eigen}
If $\lambda_p\geq1$ and $rN<f_p(\lambda_p)$, then $z_{(p)}=0$.
More generally it suffices that
\[
 \operatorname{Ext}^{s,s+rj}_{\mathcal{A}_p}(\mathbb{F}_p,\mathbb{F}_p)=0
       \qquad (s\geq \lambda_p,\ 1\leq j\leq N).
\]
\end{corollary}
\begin{proof}
Filter $R_n^{[0]}$ by the cells of Theorem~\ref{thm:eigen} and use
the long exact sequences of Ext as in Lemma~\ref{lem:van}. The
numerical condition implies the displayed vanishing by
\cite[Theorem~3.4.5]{Ra}.
\end{proof}
\subsection{A vanishing region in the selected stems}

Continue to write $r=2(p-1)$ and $N=\lfloor n/(p-1)\rfloor$.
The sparseness in Theorem~\ref{thm:eigen} allows a sharper Adams
estimate than a bound on all positive stems.

\begin{proposition}\label{prop:ce}
Let $p$ be odd and $j>0$. If
$\operatorname{Ext}^{s,s+rj}_{\mathcal{A}_p}(\mathbb{F}_p,\mathbb{F}_p)\neq0$, then
\[
 j\geq p(p-1)-1,\qquad j\geq s+(p-2)^2-1 .
\]
Consequently $z_{(p)}=0$ if either
\[
 n<(p-1)\big(p(p-1)-1\big)
 \quad\text{or}\quad
 N<\lambda_p+(p-2)^2-1 .
\]
\end{proposition}

\begin{proof}
Write $\mathcal{A}_*$ for the dual Steenrod algebra. In this
proof, Section~\ref{sec:synthetic} and Appendix~\ref{sec:localization}
we use its polynomial subalgebra $\mathsf{P}=\mathbb{F}_p[\xi_i:i\geq1]$,
where $\xi_i$ are the Milnor generators and $\xi_0=1$.
Let $Q=\mathbb{F}_p[q_i:i\geq0]$. Give $q_a$ shifted internal
degree $|\xi_a|=2(p^a-1)$ and the left coaction
\[
 q_a\longmapsto\sum_{b=0}^a\xi_{a-b}^{p^b}\otimes q_b.
\]
Write $Q^{(t)}$ for the homogeneous part of $Q$ of polynomial
degree $t$.
Apply the Cartan--Eilenberg spectral sequence for the exterior
quotient of the dual Steenrod algebra
\cite[Remark~8.15 and (8.16)]{MillerRel}. Its exterior cohomology is
$Q$ with the displayed coaction, in the notation of
\cite[Section~3.1]{Andrews}. A nonzero class in the stated bidegree
requires
\[
 H^{k,rj+k}(\mathsf{P};Q^{(t)})\neq0\qquad\text{for some }k+t=s .
\]
Here $H$ denotes comodule cohomology. Each $q_a$ contributes one
to Adams filtration and one more than its shifted degree to Adams
internal degree. This accounts for the shift by $t$ in both indices.

The assignment $q_a\mapsto\xi_a$ embeds $Q^{(t)}$ as the subcomodule
of the regular comodule $\mathsf{P}$ spanned by monomials of length at most
$t$. The missing exponents are supplied uniquely by $q_0$, and the
coaction formula is the Milnor diagonal. Hence the only invariants in
$Q^{(t)}$ are multiples of $q_0^t$, of shifted degree zero. Since $j>0$
we have $k>0$. The shifted degrees in the cobar complex are multiples
of $r$, so $k\equiv0\pmod r$ and in particular $k\geq r$.

Measure shifted internal degree in units of $r$, calling this
integer the weight for the rest of the proof. For trivial
coefficients the minimum possible weight in $H^d(\mathsf{P};\mathbb{F}_p)$ is at least
\[
 p\lfloor d/2\rfloor+
 \begin{cases}0&d\text{ even},\\1&d\text{ odd}.\end{cases}
\]
Use the polynomial factors of the odd-primary May filtration
\cite[Theorem~3.2.5]{Ra}. The digit generator $\xi_a^{p^b}$ has
filtration $2a-1$ and weight $w=p^b(p^a-1)/(p-1)$ for $a\geq1$,
$b\geq0$. On the first page it contributes an exterior generator
in bidegree $(1,w)$ and a polynomial generator in $(2,pw)$.
Precisely one exterior generator has weight one. Every other
exterior generator has weight at least $p$. Pairing the exterior
factors gives the bound on this page. The filtration is finite in
each internal degree, so the bound passes to cohomology.

If a coefficient comodule is supported in weights at least $c$,
one can add $c$ to the last lower bound. Indeed the increasing
filtration by coefficient weight has trivial coaction on its
successive quotients and is finite in the degree under consideration.
Applying this first to $Q^{(t)}$ with $c=0$, and using that $k$ is even,
gives
\[
                j+k/r\geq pk/2 .
\]
This implies $j\geq p(p-1)-1$ since $k\geq r$.

For the second estimate use the cokernel $C_t=\mathsf{P}/Q^{(t)}$ of the embedding
above. Since the regular comodule is cofree and $k\geq2$, the connecting
homomorphism gives
\[
 H^{k-1,rj+k}(\mathsf{P};C_t)\cong H^{k,rj+k}(\mathsf{P};Q^{(t)}).
\]
Every monomial remaining in $C_t$ has length at least $t+1$, hence
weight at least $t+1$. Applying the odd cohomological degree estimate
now gives
\[
 j+k/r\geq t+1+p(k-2)/2+1 .
\]
Substituting $s=k+t$ yields
\[
 j\geq s+(p-2)(k/2-1)-k/r\geq s+(p-2)^2-1,
\]
where the last expression is obtained at $k=r$.
The conclusion follows by applying the Ext criterion of
Corollary~\ref{cor:eigen} to all $1\leq j\leq N$.
\end{proof}
\section{Preserving filtration on a shorter subcomplex}\label{sec:trunc}
To apply Proposition~\ref{prop:ce} we remove several cells at once.
The following lemma preserves the filtration of the lift.

\begin{lemma}\label{lem:truncate}
Let $A\rightarrow X\rightarrow Y$ be a cofibre sequence of finite connective
$p$-local spectra, short exact on mod-$p$ homology.
Suppose $q\geq1$ and the Adams term $E_2^{s,k+s}(Y)$ vanishes
for all $s\geq q$. Every class in $F^q\pi_k X$ comes from
$F^q\pi_k A$.
\end{lemma}
\begin{proof}
Use the tower $T_s Z=I^{\wedge s}\wedge Z$ of
Lemma~\ref{lem:remove}. Take a lift $v\in\pi_k T_q X$ and let
$v_Y$ be its image in $\pi_k T_qY$. We first show that $v_Y$ maps
to zero in $\pi_k T_{q-1}Y$. At any stage $s\geq q$ the projection
of a representative to $\pi_k(H\mathbb{F}_p\wedge T_sY)$ is a
$d_1$-cycle and hence, by the hypothesis on $E_2$, a $d_1$-boundary.
Subtract the connecting image from
$\pi_{k+1}(H\mathbb{F}_p\wedge T_{s-1}Y)$ realizing this boundary.
It dies at stage $s-1$, and the difference lifts to stage $s+1$.
Each correction therefore leaves the image in $T_{q-1}Y$
unchanged. We only need a lift to each finite stage.
Starting with $v_Y$ and iterating this argument shows that its image
at stage $q-1$ lies in every Adams filtration of $Z=T_{q-1}Y$,
since $T_sY=T_{s-q+1}Z$ for $s\geq q-1$.
This intersection is zero. Indeed $Z$ is
connective with degreewise finitely generated $p$-local
homotopy groups, by induction up the tower using the field
K\"unneth formula. Thus $\pi_k Z$ injects into its completion
and the separation argument of Section~\ref{sec:filt} applies.

Consequently the stage-$q$ image on $Y$ itself is the connecting
image of a class in $\pi_{k+1}(H\mathbb{F}_p\wedge T_{q-1}Y)$. Lift this
last class to the corresponding group for $X$, using surjectivity
on homology and the field K\"unneth theorem. Subtracting its
connecting image from $v$ leaves the ordinary class unchanged and
kills its stage-$q$ projection to $Y$. Exactness at stage $q$
finishes the proof.
\end{proof}

Return to Theorem~\ref{thm:eigen} and suppose the profiles differ.
Set $q=\lambda_p$ and $C=(p-1)(p-3)=(p-2)^2-1$. Let $T$ denote
the subcomplex of $R_n^{[0]}$ consisting of the cells with
$q+C\leq j\leq N$. The quotient has only cells with $j<q+C$.
Their Ext groups in stem $2n$ vanish in filtrations $s\geq q$
by Proposition~\ref{prop:ce}. The cellular exact sequences give the
same vanishing on the quotient. Lemma~\ref{lem:truncate} therefore
lifts $z_{(p)}$ to $F^q\pi_{2n}T$.
In that summand the action of the first Steenrod reduced power $P^1$ between the retained cells
is the original Thom action. In fact each cohomological degree
occurs in exactly one summand, and the splitting maps are
isomorphisms there. The following estimates use only the positions
of its zero coefficients.

\section{Grouping the cells at an odd prime}
Retain the notation of Section~\ref{sec:trunc}. If $T$ is empty
the comparison already vanishes. Otherwise let $\ell$ be the
number of cells and $B$ the following bound on the number of layers.
\[
 \ell=N-q-C+1,\qquad
  B=\begin{cases}
  \lfloor (1-2/p)\ell+5\rfloor,&p\geq5,\\
  \lfloor\ell/3+2\rfloor,&p=3.
  \end{cases}
\]

\begin{lemma}\label{lem:group}
The spectrum $T$ admits a filtration with at most $B$ successive
quotients, called layers. Each layer has a filtration by a subset
of the cells of $T$, and its mod-$p$ homology comodule is a direct
sum of the shifts of the trivial comodule corresponding to those cells.
\end{lemma}
\begin{proof}
Let $x$ be the reduction of $h$ modulo $p$ and let $U$ be the
mod-$p$ Thom class. For the first Steenrod reduced power $P^1$
the Thom and Cartan formulae give
\[
 P^1(x^i U)=(i-n-1-|V_p(A)|)x^{i+p-1}U.
\]
Indeed each line of degree $a$ contributes $a^{p-1}$ to
the coefficient for the Thom class, with the sign of its
virtual multiplicity. The exponents $i$ here increase in steps
of $p-1$, so precisely one congruence class of successive gaps
modulo $p$ has vanishing coefficient.

Order the cells by increasing dimension. Whenever the $P^1$
across a gap is zero, the two-cell subquotient splits as a spectrum
at $p$. Indeed the attaching element is in
$(\pi^S_{r-1})_{(p)}=\mathbb{Z}/p$
\cite[Theorems~1.1.13--1.1.14]{Ra}. To identify a generator,
apply the telescope construction of Section~\ref{sec:weights}
to the reduced suspension spectrum of $P_p$ with the power
map $[u]$ itself. The summand with exponents $1,p$ has two
cells and $P^1x=x^p\neq0$, so its attaching map is nonzero.
Every nonzero multiple differs by a unit and hence has the
same detection property.
We may interchange these cells by taking the inverse image of
the second wedge summand under projection onto the subquotient,
using a homotopy pullback. This argument works for disjoint pairs
simultaneously. A successive subquotient in which all positive
cell dimension differences belong to $\{2r,4r\}$ has split
homology comodule. The
Bockstein is zero and no generator $P^{p^a}$ of the Steenrod
algebra can act across one of these differences.

For $p\geq5$ take four consecutive cells $A,B',C',D$ with zero
$P^1$ across the middle gap. Interchange $B',C'$ and group the
first two and the last two cells separately. This saves two layers.
All such quadruples are disjoint, and there are at least
$\lfloor(\ell-3)/p\rfloor$ of them if $\ell\geq3$. Counting the
other cells separately gives the asserted bound. For $\ell<3$
the bound is immediate.

At $p=3$, pad the list by at most two formal positions at each end
to obtain consecutive triples $A_i,B_i,C_i$, $1\leq i\leq t$,
with zero gaps between $C_i$ and $A_{i+1}$. If $t=1$ take singletons.
Otherwise interchange the cells across each of these gaps. Both cells
of each interchanged pair belong to the original list. The first
two layers are $(A_1)$ and $(B_1,A_2)$, followed by
$(C_i,B_{i+1},A_{i+2})$ for $1\leq i\leq t-2$, and the last two are
$(C_{t-1},B_t)$ and $(C_t)$. The positive dimension differences
within a layer are $2r$ or $4r$. Delete the formal positions.
There were $t+2$ layers before deletion, and each padded end loses
at least its singleton layer. As each such end contributed at most
two positions, at most $\ell/3+2$ layers remain.
\end{proof}

\section{Uniform bounds at odd primes}
\label{sec:synthetic}
We now estimate how the Adams filtration behaves under extensions
of these layers. Let $p$ be odd, $r=2(p-1)$, $N=N_p$,
$C=(p-1)(p-3)$ and $q=\lambda_p\geq1$. We consider the lift of
$z_{(p)}$ to $F^q\pi_{2n}T$ constructed in Section~\ref{sec:trunc}.
The cells of $T$ are in dimensions $2n-rj$ for $q+C\leq j\leq N$.
We use the filtration of Lemma~\ref{lem:group} and the localization
properties established in Appendix~\ref{sec:localization}.

\subsection{Synthetic spectra and localization}

Let $\nu$ be the synthetic analogue functor for $H\mathbb{F}_p$
and put $\mathbf{S}=\nu S^0$. We work $p$-locally. Write
$C(g)$ for the cofibre of a map $g$. If $\Sigma^{a,b}$ denotes
synthetic suspension of bidegree $(a,b)$, we use the conventions
\[
 \pi_{[k,s]}X=\pi_{k,k+s}X,\qquad
 \Sigma^{[u,v]}X=\Sigma^{u,u+v}X .
\]
Thus $\nu S^a$ shifts by $[a,0]$, ordinary synthetic suspension by
$[1,-1]$, and multiplication by $\tau$ by $[0,-1]$. We use the sphere
identifications of \cite[Remark~4.17]{vN}, so that the Koszul
sign for bigraded homotopy is determined by the stem.
The functor $\nu$ is symmetric monoidal for these coefficients
\cite[Example~4.11]{vN}. It preserves cofibre sequences that are
short exact on mod-$p$ homology \cite[Lemma~9.7]{BHSA}.
The bigraded spheres are compact
\cite[Proposition~4.8(3) and Definition~4.13]{vN}.

Inverting $\tau$ recovers the original spectrum. For a finite spectrum
$X$, reduction of $\nu X$ modulo $\tau$ corresponds to its homology
comodule under the fully faithful monoidal functor from $C\tau$-modules
to stable comodules. In particular
\[
 \pi_{[k,s]}(C\tau\otimes\nu X)
 =\operatorname{Ext}^{s,k+s}_{\mathcal{A}_*}(\mathbb{F}_p,H_*X),
\]
where $\mathcal{A}_*$ is the dual Steenrod algebra and homology has
coefficients in $\mathbb{F}_p$. A split short exact sequence of
homology comodules therefore gives a split triangle after reduction
\cite[Theorem~9.12 and Corollary~9.13]{BHSA}.

For any $p$-local spectrum $X$ and $s\geq0$, the image of
$\pi_{[k,s]}\nu X$ in $\pi_k X$ under $\tau$-inversion is precisely
$F^s\pi_k X$ \cite[Propositions~2.102 and 2.104(2), Corollary~4.79]{vN}.
Here the algebraic and topological Adams filtrations agree since
$\pi_*H\mathbb{F}_p$ is a graded field. We use this identification
for maps from spheres. For maps between finite spectra we also
use the lifting result of \cite[Lemma~9.15]{BHSA}.

Let $S/p$ be the mod-$p$ Moore spectrum and $V(1)$ the cofibre
of its Adams self-map $v_1:\Sigma^r S/p\rightarrow S/p$. Write
$M=\nu(S/p)$ and $V=\nu V(1)$. Choose the filtration-one
lifts $\widetilde{p}$ and $\widetilde{v}_1$ of $p$ and $v_1$
given by the boundary maps of the rotated cofibre sequences.
Thus
\[
 M=C(\widetilde{p}:\Sigma^{[0,1]}\mathbf{S}\rightarrow\mathbf{S}),
 \qquad V=C(\widetilde{v}_1:\Sigma^{[r,1]}M\rightarrow M).
\]
The original attaching maps induce zero on mod-$p$ homology, so
the rotated sequences are short exact there.

The first beta element $\beta_1\in\pi^S_{rp-2}$ is detected by
$b_0=b_{1,0}$ in the mod-$p$ Adams spectral sequence
\cite[Section~3.2, p.~73]{MillerK}. This class generates
$\operatorname{Ext}^{2,rp}_{\mathcal{A}_p}(\mathbb{F}_p,\mathbb{F}_p)$
\cite[Theorem~1.2.14]{Ra}. Choose a lift
$b\in\pi_{[rp-2,2]}\mathbf{S}$ with $\tau^2b=\nu(\beta_1)$.
Its reduction modulo $\tau$ is nonzero, since divisibility of $b$
by $\tau$ would place $\beta_1$ in filtration at least three.
Thus the reduction is $b_{1,0}$ up to a unit.

Let $\mathsf{L}$ be the smashing localization of synthetic spectra whose
kernel is the localizing tensor ideal generated by $V$.
We write $(\mathcal{L}_p)$ for the following three properties.
\begin{enumerate}
\item $M[\widetilde{v}_1^{-1}]$ is $\mathsf{L}$-local.
\item For every $j\geq1$ and every $s$,
$\tau\pi_{[rj,s]}\mathsf{L}\mathbf{S}=0$.
\item The image of $\tau b$ in $\mathsf{L}\mathbf{S}$ is zero.
\end{enumerate}
For the origin of these statements, see Burklund
\cite[Example~6.1.30 and Proposition~6.3.10(1)--(2)]{Cook}.
The torsion bounds there concern classes with zero image
in the classical $L_1$-local sphere. In the two cases above,
$rj\not\equiv-2\pmod r$ and $\nu_p(rp)=1$, respectively.
Appendix~\ref{sec:localization} establishes $(\mathcal{L}_p)$
for this localization, including the compatibility of the
filtrations required to apply the calculations of Miller and Andrews.

\subsection{Two bounds on fibres}

For a synthetic spectrum $X$, call $(m,c)$ a vanishing line if
$\pi_{[k,s]}X=0$ for $s>mk+c$. Write $F$ for the fibre of
$\mathbf{S}\rightarrow \mathsf{L}\mathbf{S}$, and $G$ for the fibre of
$F\rightarrow F[b^{-1}]$. Set
\[
 m_1=(p^2-p-1)^{-1},\qquad m_2=(2p^2-2)^{-1}.
\]

\begin{lemma}\label{lem:synlines}
Under part~(1) of $(\mathcal{L}_p)$, the spectra $F,G$ have
vanishing lines $(m_1,1+3m_1)$ and $(m_2,1+4m_2)$, respectively.
Moreover $\tau^{A_p}$ is zero as a map on $\mathbf{S}[b^{-1}]$,
where $A_3=5$ and $A_p=2(p^2-p+1)$ for $p\geq5$.
\end{lemma}

\begin{proof}
First we claim that $V$ has line $(m_1,1-(r-1)m_1)$. Use Milnor's
generators for left coactions. The homology of $V(1)$ is the exterior
subcomodule on $\tau_0,\tau_1$ in the dual Steenrod algebra.
Here $\tau_i$ denotes the exterior Milnor generator of degree
$2p^i-1$, and $Q_i$ the corresponding Milnor primitive. Let $x$
be the bottom cohomology class. The Bockstein $Q_0x$ is nonzero,
and the Adams self-map is detected by $Q_1$
\cite[p.~294, immediately before (4.7)]{MillerRel}. Thus
$Q_1x$ is a nonzero multiple of the bottom class of the
upper Moore quotient, on which $Q_0$ is again nonzero.
Hence $x,Q_0x,Q_1x$
and $Q_0Q_1x$ form a basis. The corresponding homology
classes map injectively to the dual Steenrod
algebra via the bottom cohomology class. After normalization
the class of degree $2p-1$ has image $\tau_1+c\,\xi_1\tau_0$.
Its coproduct contains $c\,\tau_0\otimes\xi_1$. Since the
right factor has no class in degree $2p-2$, we have $c=0$.
In degree $2p$ the only monomial is $\tau_0\tau_1$, and its
coefficient is nonzero by the calculation of $Q_0Q_1x$.
In the May filtration, with digit weights $2i-1$ for $\xi_i^{p^a}$
and weight $2i+1$ for $\tau_i$, the associated graded is cofree on these two exterior generators.
Consequently the May $E_1$ for the required Ext groups has the
usual exterior $h_{i,a}$ and polynomial $b_{i,a}$ for $i\geq1$,
$a\geq0$, and polynomial $q_i$ for $i\geq2$. In $[k,s]$ their degrees,
with $d_i=2(p^i-1)$, are
\[
 [p^a d_i-1,1],\quad [p^{a+1}d_i-2,2],\quad [d_i,1].
\]
This follows by taking the cobar complex of the May associated
graded, a tensor product of primitive truncated polynomial and
exterior factors \cite[Theorem~3.2.5]{Ra}. Only $h_{1,0}$
contributes positively to $s-m_1 k$, and it occurs at most once.
The bound passes from Adams $E_2$ to $V$ by
\cite[Corollary~9.20]{BHSA}. Indeed $V(1)$ is finite and
$p$-torsion, hence $H\mathbb{F}_p$-nilpotent complete with strongly
convergent mod-$p$ Adams spectral sequence.

Next $V\otimes C(b)$ has line $(m_2,1+3m_2)$. Here one can compute
directly modulo $\tau$. The derived primitives of
$C\tau\otimes V$ are computed by the normalized cobar complex
of the dual Steenrod algebra with coefficients in $H_*V(1)$.
In this model the map induced by $b$ is left multiplication,
up to a unit, by the cocycle
\[
 \sum_{a=1}^{p-1}\frac{1}{p}\binom{p}{a}
        [\xi_1^a\mid\xi_1^{p-a}].
\]
This is the divided binomial cocycle for the primitive $\xi_1$.
Each term has May weight $p$, and the associated graded class
is $b_{1,0}$. We justify the choice of chain map before introducing
a filtration on its cone. Derived primitives preserve finite
cofibre sequences. Concatenating the cocycle on the left gives the
Yoneda action of the reduction of $b$ on cohomology. In each internal
degree the underlying complexes are over a field, so two chain
maps inducing the same cohomology map are chain homotopic.
Thus we may use the ordinary cone of this cobar multiplication
to compute the derived primitives. We need no comparison of
filtered chain maps.

Filter the mapping cone of this multiplication
by assigning a source word of May weight $w$ the weight $w+p$.
The map then has filtration degree zero. On taking
associated graded and then cohomology the cone has just the
cokernel, since $b_{1,0}$ acts injectively on the May $E_1$ above.
The filtration is finite in each internal degree. Thus one may omit
$b_{1,0}$ in bounding the result. The only generators with positive
$s-m_2 k$ are now $h_{1,0},h_{1,1},h_{2,0}$, each exterior. Their
total excess is
\[
     1-(r-1)m_2+(2p-1)m_2+m_2=1+3m_2.
\]
This proves the line modulo $\tau$. In each fixed stem the
unreduced groups vanish for all sufficiently high filtrations
by the first line and the cofibre sequence defining $V\otimes C(b)$.
Descending in filtration using $C\tau$ proves the asserted line.

We use the telescope argument of \cite[Lemma~12.9]{BHSA} with
explicit intercepts. Let $H$ be an exact colimit-preserving functor
commuting with bidegree shifts. If $H$ kills $X[a^{-1}]$, where
$a$ is a self-map in $[u,v]$ with $v\geq mu$, then a line $(m,c)$
for $HC(a)$ gives
the line
\[
          (m,c+1+m-v+mu)\quad\text{for }HX.
\]
Indeed $HX$ is the desuspension of the colimit of
$\Sigma^{[-Nu,-Nv]}HC(a^N)$ over $N\geq1$. Each term is filtered
by $\Sigma^{[-iu,-iv]}HC(a)$, $1\leq i\leq N$, by the octahedral
axiom. Bigraded spheres are compact. The final desuspension shifts
by $[-1,1]$.

Take $H=F\otimes -$. It fixes $V$, kills
$M[\widetilde{v}_1^{-1}]$ by part~(1), and kills
$\mathbf{S}[\widetilde{p}^{-1}]$ since inverting $\widetilde{p}$
annihilates $V$. Applying the calculation twice, first to
$\widetilde{v}_1$ and then to $\widetilde{p}$, adds $(r+2)m_1$ to
the first intercept. For $H=G\otimes -$, begin instead with
$V\otimes C(b)$, which it fixes. Use successively $b$ on $V$,
$\widetilde{v}_1$ on $M$ and $\widetilde{p}$ on $\mathbf{S}$.
The respective telescopes are killed, and the total change of
intercept is
\[
  -1+(rp-1)m_2+(r+1)m_2+m_2=m_2 .
\]

For $p\geq5$, the relation $\beta_1^{p^2-p+1}=0$
\cite[Lemma~12.10]{BHSA} gives $\tau^{A_p} b^{p^2-p+1}=0$.
Inverting $b$ proves the assertion in this case.
At three the exponent five occurs in
\cite[Notation~6.3.11 and Lemma~6.3.12]{Cook}. To relate the
bound to our choice of lift, we use the injectivity assertion
of Lemma~\ref{lem:stemforty} below, whose proof is independent
of localization. Since $\beta_1^6$ lies in the zero group
$(\pi_{60}^S)_{(3)}$ \cite[Corollary~1.3 and Table~1]{IWX},
the class $b^6$ in bidegree $[60,12]$ vanishes after inversion
of $\tau$. By compactness it is $\tau$-torsion. The class
$\tau^5 b^6$ has filtration seven, where all subsequent
multiplications by $\tau$ are injective. It is therefore zero.
This works for every such lift and gives the assertion after
inversion of $b$.
\end{proof}

\subsection{Grouping the cells}

\begin{lemma}\label{lem:synlayers}
Assume part~(2) of $(\mathcal{L}_p)$. If $T$ has a filtration with
at most $B$ layers as in Lemma~\ref{lem:group}, then
$\tau^B\pi_{[2n,s]}(\mathsf{L}\mathbf{S}\otimes\nu T)=0$ for every $s$.
\end{lemma}

\begin{proof}
All the cellular sequences are short exact on homology because the
cells are even dimensional. We show by induction on the number of
cells in a single layer that one power of $\tau$ suffices for that
layer. The projection of a class to its last
cell is killed by $\tau$ by part~(2). Hence that projection is a
connecting image from the cofibre of $\tau$. After reduction
modulo $\tau$ the projection splits, also after tensoring with
$\mathsf{L}\mathbf{S}$. Lift the preimage by the splitting and subtract its
connecting image. This changes the class by an element killed by
$\tau$ and leaves a class coming from the preceding cells.
Induction proves the claim for the layer. Across layers the
exponents add by the long exact sequences.
\end{proof}

\subsection{Two low-dimensional calculations at three}
\begin{lemma}\label{lem:stemforty}
At three the classical Adams term of the sphere satisfies
\[
  E_2^{10,50}=0,\qquad E_2^{s,61+s}=0 \quad(s\leq5).
\]
In particular multiplication by $\tau$ on $\pi_{[60,s]}\mathbf{S}$
is injective for every $s\leq7$.
\end{lemma}
\begin{proof}
Use the Cartan--Eilenberg calculation of Proposition~\ref{prop:ce}.
For a positive stem $u$ the possible terms are
$H^{i,u+i}(\mathsf{P};Q^{(t)})$ with $i+t=s$, $i>0$ and $w=(u+i)/4$ integral.
In stem $40$ and filtration ten one has
$(i,t)=(4,6)$ or $(8,2)$. In stem $61$ and filtration at
most five, $i=3$ and $0\leq t\leq2$ are the only possibilities.
The table gives the middle dimension
and adjacent ranks over $\mathbb{F}_3$ in the normalized cobar complex.
\[
\begin{array}{rrr|rrr}
 w&i&t&\dim C^i&\operatorname{rank}d^{i-1}&\operatorname{rank}d^i\\
 \hline
11&4&6&682&287&395\\
12&8&2&559&386&173\\
16&3&0&600&85&515\\
16&3&1&1250&195&1055\\
16&3&2&1772&298&1474
\end{array}
\]
For the calculation let $\overline{\mathsf{P}}$ be the augmentation ideal
of $\mathsf{P}$. Only the generators $\xi_1,\xi_2,\xi_3$ of weights $1,4,13$
occur in this range. A monomial basis of
$C^e=(\overline{\mathsf{P}}^{\otimes e}\otimes Q^{(t)})_w$ is indexed by the
tuples $(m_0,\ldots,m_e)$ of total weight $w$ with
$m_j\neq1$ for $j<e$ and total exponent of $m_e$ at most $t$.
The last entry uses the embedding of $Q^{(t)}$ in $\mathsf{P}$ by $q_0=1$.
For each column, replace $m_j$ successively by the two factors
of each term in its Milnor coproduct, with the convention of
Proposition~\ref{prop:ce}. Multiply each coefficient by $(-1)^j$
and discard tuples with
a unit before the last position. Add equal terms modulo three.
The supplementary program \texttt{cobar.py} forms both matrices,
verifies $d^i d^{i-1}=0$ on every basis vector and computes
their ranks by column reduction over $\mathbb{F}_3$.
In each row the ranks sum to $\dim C^i$, as required.

Finally, the kernel of multiplication by
$\tau$ in $[60,s]$ is the image of
$\pi_{[61,s-2]}C\tau=E_2^{s-2,61+s-2}$ by the cofibre sequence.
The second vanishing assertion applies when $s\leq7$.
\end{proof}

\subsection{Using the first vanishing line after inversion}
\begin{theorem}\label{thm:oddcriteria}
Assume $(\mathcal{L}_p)$ and let $B$ be a positive layer bound
as in Lemma~\ref{lem:synlayers}. If $T$ is empty then $z_{(p)}=0$.
For nonempty $T$, each of the following inequalities suffices
for $z_{(p)}=0$, with $A_p$ as in Lemma~\ref{lem:synlines}.
\begin{align}
 q&>\max\{2+(3+rN)m_1,\ B+2+(4+rN)m_2\},\label{eq:faster}\\
 q&>\max(B,A_p)+2+(4+rN)m_2.\label{eq:synsecond}
\end{align}
\end{theorem}
\begin{proof}
If $T$ is empty there is nothing to prove. Otherwise choose a
synthetic lift $x\in\pi_{[2n,q]}\nu T$ of the filtered lift of
$z_{(p)}$. We first record a consequence common to both bounds.
Since $\mathsf{L}$ is smashing, $\mathsf{L}\mathbf{S}$ is the unit of the local
category. By part~(3) of $(\mathcal{L}_p)$ the image of
$\tau b$ in this unit is zero. Multiplication by $\tau b$
is therefore null as an $\mathsf{L}\mathbf{S}$-module map. After
inverting $b$, multiplication by $\tau$ on
$(\mathsf{L}\mathbf{S})[b^{-1}]$ is null, also after tensoring with $\nu T$.

Under \eqref{eq:faster}, the equality $m_1(rp-2)=2$
implies that $F[b^{-1}]$ still
has line $(m_1,1+3m_1)$. Indeed the groups of the telescope
are the colimits of the groups in degrees $[k+i(rp-2),s+2i]$
by compactness, and each lies above the same line if $[k,s]$ does.
Thus the image of $\tau x$ in $\mathbf{S}[b^{-1}]\otimes\nu T$
comes from
\[
              \pi_{[2n,q-1]}(F[b^{-1}]\otimes\nu T).
\]
This group vanishes by the cell sequences and
$q-1>1+(3+rN)m_1$. In particular only one power of $\tau$
is needed for this factor, independently of the nilpotence
exponent of $\beta_1$.

Form the homotopy pullback
\[
 \mathcal{P}=\mathsf{L}\mathbf{S}\times_{(\mathsf{L}\mathbf{S})[b^{-1}]}\mathbf{S}[b^{-1}].
\]
The fibre of $\mathbf{S}\rightarrow\mathcal{P}$ is $G$ by exactness of the
telescope. Set $e=B$ under \eqref{eq:faster} and $e=\max(B,A_p)$
under \eqref{eq:synsecond}. The image of $\tau^e x$ in each of
the two factors of the pullback tensored with $\nu T$ is zero.
For $\mathsf{L}\mathbf{S}$ this follows from Lemma~\ref{lem:synlayers}.
For $\mathbf{S}[b^{-1}]$ it follows from the preceding paragraph
or from Lemma~\ref{lem:synlines}. By exactness the image of
$\tau^e x$ in $\mathcal{P}\otimes\nu T$ comes from the desuspension of
$(\mathsf{L}\mathbf{S})[b^{-1}]\otimes\nu T$. One more power of $\tau$
kills this image by the preceding nullhomotopy. Thus $\tau^{e+1}x$
lifts to $\pi_{[2n,q-e-1]}(G\otimes\nu T)$. This group vanishes by
Lemma~\ref{lem:synlines} and $q-e-1>1+(4+rN)m_2$.
Inverting $\tau$ proves the assertion.
\end{proof}

\section{Vanishing at all odd primes}
Throughout this section we consider the class of
Proposition~\ref{prop:compare} with $n\geq3$. Its lift to $T$
is provided by Theorem~\ref{thm:eigen} and Section~\ref{sec:trunc}
when the profiles differ.
\subsection{Primes at least five}
\begin{theorem}\label{thm:allfive}
Assume the localization properties for the prime under
consideration. For every prime $p\geq5$ the comparison of
Proposition~\ref{prop:compare} vanishes at $p$ in every dimension.
\end{theorem}
\begin{proof}
We may assume that the two profiles differ and, by
Proposition~\ref{prop:ce}, that
\[
 N\geq p^2-p-1,\qquad q+C\leq N,\qquad C=(p-1)(p-3).
\]
Since $N\geq p$, Proposition~\ref{prop:oddnum} gives
$q\geq N/2+3$. We have $rm_1\leq8/19$ and $m_1\leq1/19$, whence
$q-2-(3+rN)m_1\geq3N/38+1-3/19>0$. Set $a=1-2/p$.
Using $B\leq a(N-q-C+1)+5$ and $rm_2=1/(p+1)$, we obtain
\[
\begin{split}
 q-B-2-(4+rN)m_2
 &\geq \frac{N}{p(p+1)}+a(C-1)-7-4m_2+3(1+a)\\
 &\geq \frac{21}{5}-7-\frac{1}{12}+\frac{24}{5}>0 .
\end{split}
\]
The result follows from Theorem~\ref{thm:oddcriteria}, \eqref{eq:faster}.
\end{proof}
\subsection{The prime three}
\begin{proposition}\label{prop:threelarge}
At $p=3$ assume the localization properties
$(\mathcal{L}_3)$. Then $z_{(3)}=0$ for $N\geq13$.
\end{proposition}
\begin{proof}
Assume unequal profiles and $q\leq N$. Proposition~\ref{prop:oddnum}
gives $q\geq N/2+4$, and Lemma~\ref{lem:group} gives
$B\leq(N-q+1)/3+2$. Therefore
\[
 q-B\geq N/3+3>(N+9)/4,\qquad q-5\geq N/2-1.
\]
The last lower bound exceeds $(N+9)/4$ for $N>13$, and
for $N=13$ we have $q\geq11$. Thus \eqref{eq:synsecond} of
Theorem~\ref{thm:oddcriteria} applies.
\end{proof}

\begin{proposition}\label{prop:threesmall}
For $p=3$ and $N\leq12$ one has $z_{(3)}=0$.
\end{proposition}
\begin{proof}
We may suppose the profiles differ and $5\leq N$ and $q\leq N$
by Proposition~\ref{prop:ce}. For $N\leq8$, Proposition~\ref{prop:oddnum}
excludes $N=5,6$ and gives $q\geq7$ otherwise. For $N\geq9$
the same proposition gives $q\geq10$.
The indices retained in Section~\ref{sec:trunc} therefore lie in
$\{7,8\}$ for $N\leq8$ and in $\{10,11,12\}$ for $9\leq N\leq12$.
In the latter range the lift has filtration at least ten.
If $j=10$ occurs it is the top
cell of this subcomplex. Its relative stem is $40$. The $E_2$
term vanishes there in filtration ten by Lemma~\ref{lem:stemforty}
and in higher filtration by Proposition~\ref{prop:ce}.
Remove this cell by Lemma~\ref{lem:truncate}. The remaining relative
stems lie in $\{28,32,44,48\}$. In each of these stems the
$3$-local stable homotopy group of spheres is zero
\cite[Corollary~1.3 and Table~1]{IWX}. The cellular exact
sequences in homotopy give $z_{(3)}=0$.
\end{proof}

\begin{theorem}\label{thm:oddvan}
For the integral class of Proposition~\ref{prop:compare},
$z_{(p)}=0$ at every odd prime, in all dimensions $n\geq3$.
\end{theorem}
\begin{proof}
For equal profiles apply Proposition~\ref{prop:compare}(3).
For unequal profiles Theorem~\ref{thm:eigen} and
Section~\ref{sec:trunc} give the required filtered lift.
Proposition~\ref{prop:oddcomparison} in the appendix establishes
$(\mathcal{L}_p)$. Apply Theorem~\ref{thm:allfive} at $p\geq5$
and Propositions~\ref{prop:threelarge} and~\ref{prop:threesmall}
at three.
\end{proof}

\section{The dyadic comparison and its arithmetic}\label{sec:two}
\subsection{Removing odd factors}
Throughout this section suppose that the hypotheses of
Theorem~\ref{thm:normal} hold, that $n\geq7$ and that the
profiles at two differ. We work at two unless an integral
assertion is specified. For a partition $\alpha$ set
\[
 v_\alpha=\sum_{e\in\alpha}(L^{2^e}-L)_{\mathbb{R}},\qquad
 \rho_\alpha=\prod_{e\in\alpha}t_{2^e}(L).
\]
Products of sections are fibrewise smash products. An empty
partition gives the zero twist and the unit section. We retain
$\rho_A,\rho_B$ for the original tensor products. Let $\alpha_j$
be the multiset of positive values of $\nu_2(a_i)-j+1$, and
define $\beta_j$ similarly. Each part is counted with its
multiplicity. Equality of total degrees and agreement of the counts
below $d$ give the common sum of the parts of $\alpha_j$ and $\beta_j$
\[
 q_j=\sum_{k\geq j}c_k(A)=\sum_{k\geq j}c_k(B)\qquad(1\leq j\leq d).
\]
In particular $q_1=\lambda_2$. For $j<d$ set $c_j=c_j(A)=c_j(B)$.
Factoring off the first squaring in each tensor map gives, for
the coordinate squaring map $f=[2]$ and $1\leq j<d$,
\[
 \rho_{\alpha_j}=t_2(L)^{c_j}f^*\rho_{\alpha_{j+1}},
 \qquad v_{\alpha_j}=c_j(L^2-L)_{\mathbb{R}}+f^*v_{\alpha_{j+1}},
\]
and similarly for $\beta_j$. Set $D_j=v_{\alpha_j}-v_{\beta_j}$.
Write $\Psi=\psi^3-1$ on reduced real $K$-theory and
$J_\ell=\Psi\widetilde{\mathrm{KO}}^0(P_\ell)_{(2)}$. This notation refers to
the image of a group endomorphism.

\begin{lemma}\label{lem:notop7}
If $d\geq2$, then $\xi_A=\xi_B$ integrally on $P_n$ and
$D_1\in J_n$. There is a degree-one spherical equivalence $E$
of difference $D_1$ extending as a normal invariant over
$P_\infty$. It suffices for $z_{(2)}=0$ to show
$\rho_{\beta_1}E=\rho_{\alpha_1}$ on $P_n$ for any such $E$.
\end{lemma}
\begin{proof}
Since $d\geq2$, the counts of even entries agree.
Lemma~\ref{lem:twistdifference} gives $\xi_A=\xi_B$ on $P_n$.
Factor the tensor maps as
\[
 \rho_A=(D/2^{q_1})\rho_{\alpha_1}E_A,\qquad
 \rho_B=(D/2^{q_1})\rho_{\beta_1}E_B,
\]
where $E_A$ is the product of the degree-one equivalences
$e_u(L^{2^e})$ for $a_i=2^eu$ with $u$ odd, and similarly for $B$.
The ratio $E_BE_A^{-1}$ extends as a normal invariant over
$P_\infty$. Its bundle difference on $P_n$ is
$v_B-v_A+D_1=D_1$. The second coordinate of the extension in the
Sullivan splitting is null by \cite[Theorem~5.28]{CN}. Applying
$\delta_1$ to the first factor gives $\Psi$, hence $D_1\in J_n$.
Any other choice differs by an extendible equivalence of bundle
difference zero on $P_n$. By Lemma~\ref{lem:action} it fixes
the even-degree section $\rho_{\beta_1}$. The stated equality
therefore identifies the
original transported sections.
\end{proof}
In this and all subsequent dyadic estimates set
$a=\lceil\log_2(n+1)\rceil$, allowing $2^a=n+1$.
For the numerical estimates only, order the lists so that
$c_d(A)=t<c_d(B)=t+\Delta$.
The common tail $q_d$ is positive, so $t\geq1$ and
$q_1\geq d(t+\Delta)$. Theorem~\ref{thm:optimal} gives
\[
              \nu_2(\Delta)\geq\lfloor 2m/2^{d-1}\rfloor .
\]
In particular $d+\Delta\geq a+2$. Indeed if $d\leq a$ then
$2m\geq2^{a-1}$ and $\Delta\geq 2^{2^{a-d}}\geq a-d+2$.
If $d>a$ use $\Delta\geq1$.

\subsection{Weighted polynomial estimates}
For $T=X+X^{-1}-2$ write
\[
 F(X)=\sum_{b\in A}(X^b+X^{-b})-\sum_{b\in B}(X^b+X^{-b})=G_0(T).
\]
When $d\geq3$, the even power sums and the identities $F(-1)=0$,
$F(\sqrt{-1})=0$ show that $T^{m+1}(T+4)(T+2)$ divides $G_0$
in $\mathbb{Z}[T]$. These monic factors are relatively prime over $\mathbb{Q}$.

\begin{lemma}\label{lem:dygauss}
Suppose $d\geq3$. For $j,k\geq1$ let $B_{j,k}$ be the sum of
$(b/2^{j-1})^{2k}$ over $b\in A$ with $2^j\mid b$, minus the
corresponding sum for $B$. Set
\[
 W_j=\left\lfloor\frac{2m+5}{2^{j-1}}\right\rfloor
\]
and write $s_2(k)$ for the binary digit sum. Then
\[
 \nu_2(B_{j,k})\geq W_j-2-s_2(k).
\]
For $1\leq j<d$ set $i_j=c_j-t$. Since $c_j\geq c_d(B)$,
we have $i_j\geq\Delta\geq1$. Then
\[
 q_j\geq(d-j+1)t+\Delta+
     \left\lceil\frac{W_j-3-\lfloor\log_2 i_j\rfloor}{2}\right\rceil .
\]
\end{lemma}
\begin{proof}
For $j\geq0$ define $G_j$ as above using only entries divisible
by $2^j$ and replacing each such $b$ by $b/2^j$. Taking the
even part in $X$ gives
\[
 E_j(T)=\frac{1}{2}\bigl(G_j(T)+G_j(-4-T)\bigr)=G_{j+1}(T(4+T)).
\]
For $G=\sum_i g_iT^i$ set $w(G)=\min_i(\nu_2(g_i)+2i)$,
with $w(0)=+\infty$. The factors of $G_0$ above give $w(G_0)\geq2m+5$.
We have $w(E_j)\geq w(G_j)-1$, and
\[
 w(G(T(4+T)))=\min_i(\nu_2(g_i)+4i).
\]
Indeed substitute $T=4U$ and divide by the indicated power of
two. The reduction modulo two is nonzero for nonzero $G$,
since the powers of $U(U+1)$ are linearly independent.
Integrality of the coefficients of $G_{j+1}$ now gives
$2w(G_{j+1})\geq w(E_j)$, hence
$w(G_{j+1})\geq\lfloor w(G_j)/2\rfloor$. In particular
$w(E_{j-1})\geq W_j-1$ for $j\geq1$.

Substitute $T=\exp z+\exp(-z)-2$. In $E_{j-1}$ the coefficient
of $z^{2k}$ multiplied by $(2k)!$ is $2B_{j,k}$.
The contribution of $T^i$ before multiplication by its coefficient
is a sum over $\ell_1+\cdots+\ell_i=k$ with $\ell_\mu\geq1$ of
\[
                  \frac{2^i(2k)!}{(2\ell_1)!\cdots(2\ell_i)!}.
\]
Each summand has valuation $i+\sum_\mu s_2(\ell_\mu)-s_2(k)
\geq2i-s_2(k)$ by Legendre's formula. The weight bound proves
the first assertion.

For $j<d$ set
\[
  P_{j,A}(Z)=\prod_{\substack{b\in A\\2^j\mid b}}
       \bigl(1+(b/2^{j-1})^2 Z\bigr)
\]
and define $P_{j,B}$ in the same way. Both have degree $c_j$.
The coefficient of $Z^k$ in $\log(P_{j,A}/P_{j,B})$ is
$(-1)^{k-1}B_{j,k}/k$. Since
$s_2(k)+\nu_2(k)\leq1+\lfloor\log_2 k\rfloor$, for $1\leq k\leq i_j$
these coefficients have valuation at least
$W_j-3-\lfloor\log_2 i_j\rfloor$. The coefficient differences
have the same bound, by exponentiation as in
Section~\ref{sec:tests} when it is positive and by integrality
otherwise. Side $A$ has at least $\Delta$ entries of valuation
$d-1$, so $i_j>0$. At index $i_j$ the unique least term on
side $A$ uses all entries of original valuation $j,\ldots,d-1$.
Write their adjusted valuation sum as
\[
 S=\sum_{s=j}^{d-1}(s-j+1)\bigl(c_s(A)-c_{s+1}(A)\bigr).
\]
On side $B$ the multiplicities of valuations below $d-1$ are unchanged, but
there are $\Delta$ fewer entries of valuation exactly $d-1$.
Any choice of $i_j$ indices must therefore replace at least
$\Delta$ entries of valuation at most $d-1$ on side $A$ by entries
of valuation at least $d$. Thus the coefficient difference
has valuation exactly $2S$. Since the omitted adjusted sum is
$q_j-S=(d-j)t+q_d\geq(d-j+1)t+\Delta$, the asserted bound follows.
\end{proof}

\begin{corollary}\label{cor:dyautomatic}
Suppose $n\geq7$, $d\geq4$ and $q_1\leq n+1$. Then
\[
 q_1\geq n/2+a/2+3,\qquad
 q_1+q_2+2q_3\geq n+2a+4.
\]

\end{corollary}
\begin{proof}
We have $i_1<2^a$, $i_2,i_3<2^{a-1}$ from $jc_j\leq q_1\leq2^a$ and $t\geq1$.
Use $W_1\geq n+4$, $W_2\geq n/2+3/2$, $W_3\geq n/4+1/4$.
With $D'=d+\Delta-a/2$ the bounds of Lemma~\ref{lem:dygauss} give
\[
 q_1\geq n/2+D'+1,\qquad q_2\geq n/4+D'-3/4,\qquad
 q_3\geq n/8+D'-19/8 .
\]
Since $D'\geq a/2+2$ by the opening inequality of this section, the sum
$q_1+q_2+2q_3$ is at least $n+2a+7/2$, proving the inequalities
by integrality.
\end{proof}
\begin{proposition}\label{prop:band6}
If $1\leq q=\nu_2(D)\leq n+1$ and $f_2(q)\leq2n$, then
$d\geq4$. Moreover, if $d=4$ then $\Delta$ is even.
\end{proposition}
\begin{proof}
Theorem~\ref{thm:optimal} gives
$q\geq d(1+2^{\lfloor 2m/2^{d-1}\rfloor})$.
For $d=1,2,3$ this exceeds $n+1$ since $m\geq3$.
For the last inequality set $\ell=\lfloor m/2\rfloor\geq1$
and use $2^\ell\geq2\ell$ and $n+1\leq4\ell+4$.
If $d=4$ then $q\geq8$, excluding $n=7$ by $f_2(8)=15$.
For $n\geq8$ the same theorem gives even $\Delta$.
\end{proof}
\begin{proposition}\label{prop:dyinitial}
For $7\leq n\leq11$, if the total degrees and Pontryagin
coefficients agree and the dyadic profiles differ, then
$2n<f_2(\nu_2(D))$.
\end{proposition}
\begin{proof}
Suppose the assertion fails. Then $q=\nu_2(D)>0$ satisfies
$q\leq n+1$ by the vanishing function and $q\leq11$ since
$f_2(12)=23$. Proposition~\ref{prop:band6} leaves $d\geq4$,
with $\Delta$ even at $d=4$. Since $d(t+\Delta)\leq q$,
only $d=5$, $t=\Delta=1$ remain. The side with two entries
of valuation at least five has room for at most one further
positive valuation. Consequently $q\geq10$ and $i_1=c_1-1\leq2$.
As $f_2(10)=18$ we have $n\geq9$. For $n\geq10$,
Lemma~\ref{lem:dygauss} gives
$q\geq6+\lceil(15-3-1)/2\rceil=12$. For $n=9$ we have
$q=10$, $i_1=1$ and the same bound gives
$q\geq6+\lceil(13-3)/2\rceil=11$. Both are impossible.
\end{proof}

\subsection{A coefficient at the first unequal level}
We return to the notation $m=\lfloor n/2\rfloor$ and
$a=\lceil\log_2(n+1)\rceil$.
\begin{lemma}\label{lem:sharpq8}
Suppose $n\geq12$, $q_1\leq n+1$ and $4\leq d\leq a$.
Under the assumptions of Lemma~\ref{lem:dygauss} set
$u=2^{\nu_2(\Delta)-1}$ and $I_j=c_j-c_{d-1}+u$ for $j<d$.
Then
\[
 q_j\geq (d-j)(c_{d-1}-u)+q_d+
 \left\lceil\frac{W_j-4-\lfloor\log_2 I_j\rfloor}{2}\right\rceil .
\]
In particular,
\[
  q_1\geq m+2+\lceil 3a/2\rceil+\mathbf{1}_{\{a=4\}},
      \qquad q_2\geq\left\lceil\frac{m+3a}{2}\right\rceil-1 .
\]
\end{lemma}
\begin{proof}
Since $d\leq a$, Theorem~\ref{thm:optimal} gives
$h=\nu_2(\Delta)\geq2^{a-d}\geq1$. For $1\leq b\leq u$ we have
\[
 \nu_2\binom{\Delta}{b}=h-\nu_2(b).
\]
Indeed $\binom{\Delta-1}{b-1}$ is odd since
$\nu_2(\Delta-i)=\nu_2(i)$ for $1\leq i<b$.
Thus only $b=u$ gives valuation one, and Vandermonde's identity
shows
\[
 \binom{v+\Delta}{u}-\binom{v}{u}\equiv2\pmod4
       \qquad(v\geq0).
\]

Consider the coefficient of $Z^{I_j}$ in $P_{j,A}$ and $P_{j,B}$
from the proof of Lemma~\ref{lem:dygauss}. The least
possible sum of adjusted valuations before squaring is
\[
 S=\sum_{s=j}^{d-2}(s-j+1)(c_s-c_{s+1})+(d-j)u.
\]
To attain this minimum one must take every available entry of
original valuation $j,\ldots,d-2$ and then $u$ entries of valuation
$d-1$. If such a choice is impossible the corresponding count
is zero. Every other choice has valuation at least $2S+2$ after
squaring. Each minimal product, divided by $2^{2S}$, is one modulo
four because its odd factors are squares. Thus modulo four the
difference of the coefficients divided by $2^{2S}$ is given by
\[
             \binom{c_{d-1}-t}{u}-
             \binom{c_{d-1}-t-\Delta}{u}\equiv2\pmod4 .
\]
Since $u\leq\Delta/2\leq c_{d-1}-t$, we have $1\leq I_j\leq i_j$.
Apply the logarithm estimate in the proof of
Lemma~\ref{lem:dygauss} through degree $I_j$ to obtain
$2S+1\geq W_j-3-\lfloor\log_2 I_j\rfloor$.
Substitution of $q_j=S+(d-j)(c_{d-1}-u)+q_d$ proves the first
assertion.

Since $u\leq\Delta/2$, $c_{d-1}\geq t+\Delta$ and $q_d\geq t+\Delta$,
\[
  (d-j)(c_{d-1}-u)+q_d
       \geq(d-j)(1+\Delta/2)+1+\Delta\geq2(a-j)+3 .
\]
Indeed $\Delta/2\geq2^{2^{a-d}-1}\geq a-d+1$. As $I_j\leq i_j$,
the estimates used in Corollary~\ref{cor:dyautomatic} give
$I_1<2^a$ and $I_2<2^{a-1}$. Also $W_1=2m+5$ and $W_2=m+2$.
When $a=4$ we also have $d=4$, and
\[
 I_1\leq q_1-(d-1)c_{d-1}-q_d+u
          \leq16-9-2=5 .
\]
Here we used $q_1\geq c_1+(d-2)c_{d-1}+q_d$ and $q_d-u\geq2$.
Thus $\lfloor\log_2 I_1\rfloor\leq2$ when $a=4$. Inserting these
bounds in the first assertion gives the two estimates.
\end{proof}

\begin{corollary}\label{cor:num8}
In Lemma~\ref{lem:sharpq8} set
\[
 R=2\lfloor n/4\rfloor,\qquad R'=2\lfloor R/4\rfloor,\qquad
 N=R-\lfloor\log_2(2n+R+2)\rfloor,\quad
 N'=R'-\lfloor\log_2(2R+R'+2)\rfloor.
\]
The integer $N'$ may be negative. With the indicated signed
values we have
\[
 q_1+\min\{N,q_2-1+2\min(N',q_3-1)\}\geq n+2.
\]
\end{corollary}
\begin{proof}
We have $R\geq m-1$, $2R'\geq R-2$, $2n+R+2<2^{a+2}$
and $2R+R'+2<2^{a+1}$. Thus $N\geq m-a-2$ and
$2N'\geq m-3-2a$. By Lemma~\ref{lem:sharpq8},
\[
 q_2-1+2N'\geq m-5+(m-a)/2\geq m-a-2
\]
since $m+a\geq6$. Moreover
$q_1+m-a-2\geq2m+\lceil a/2\rceil+\mathbf{1}_{\{a=4\}}\geq n+2$.
The last alternative $q_1+q_2+2q_3-3\geq n+2$ follows from
Corollary~\ref{cor:dyautomatic}.
\end{proof}
\section{Adams operations and power maps}\label{sec:desc}
\subsection{Detection on an even skeleton}
We retain $f$, $\Psi$ and $J_\ell$ from Section~\ref{sec:two}.
By \cite[Theorem~2]{Fu},
every class in $\widetilde{\mathrm{KO}}^0(P_\ell)_{(2)}$ is a polynomial
in $y=L_{\mathbb{R}}-2$ without constant term. Pullback by $f$
and the operation $\psi^3$ act by substitution of
$Y_2(T)=T(T+4)$ and $Y_3(T)=T(T+3)^2$, respectively.
These substitutions commute.

\begin{lemma}\label{lem:detect7}
Let $D(T)\in T\mathbb{Z}_{(2)}[T]$. If $f^*D(y)\in J_\ell$, then
$D(y)\in J_{2\lfloor \ell/4\rfloor}$ on the indicated skeleton.
\end{lemma}
\begin{proof}
Let $G=\sum_{i\geq1}g_i T^i$ be the unique series over $\mathbb{Q}$
with $G(Y_3(T))-G(T)=D(T)$. On $P_{2R}$ membership of $D(y)$
in $J_{2R}$ is equivalent to $g_i\in\mathbb{Z}_{(2)}$ for
$1\leq i\leq R$. Indeed $y,\ldots,y^R$ form a basis there
and $y^{R+1}=0$ \cite[Theorem~2]{Fu}.
The triangular system has diagonal $9^i-1$ of valuation
$3+\nu_2(i)$. In the system for the unknowns $ig_i$ the
coefficient in row $i$ and column $j<i$ with $i\leq3j$ is
\[
 \frac{i}{j}\binom{2j}{i-j}3^{3j-i}
 =\frac{2i}{i-j}\binom{2j-1}{i-j-1}3^{3j-i}.
\]
Thus division by the diagonal costs at most
$2+\nu_2(i-j)\leq2(i-j)$ powers of two for this contribution.
Suppose $g_i$ is the first coefficient of negative valuation.
Subtracting the integral initial segment from the series changes
the right hand side by a polynomial over $\mathbb{Z}_{(2)}$. For $k\geq1$
this triangular estimate gives
\[
 \nu_2((i+k)g_{i+k})\geq
 \min\{\nu_2(i g_i)-2k,\,-3-2(k-1)\}.
\]
Indeed a forcing coefficient introduced at any subsequent index
$j$ has valuation at least $-3$ after multiplication by $j$ and
division by $9^j-1$. Propagation from $j$ to $\ell>j$ costs at most
$2(\ell-j)$ by the off-diagonal estimate.

By commutativity the solution of the same triangular system
with right hand side $D(Y_2(T))$ is $G(Y_2(T))$.
In degree $2i$ its term of index $i$ is $g_i$.
An index $j=i+k$ with $1\leq k\leq i$ contributes
$g_j\binom{j}{2k}4^{2k}$. Since the binomial coefficient has
valuation at least $\nu_2(j)-1-\nu_2(k)$, this contribution
has valuation at least
\[
 \min\{\nu_2(g_i)+\nu_2(i)+2k-1-\nu_2(k),\,2k-2-\nu_2(k)\}
             >\nu_2(g_i).
\]
Thus the coefficient at degree $2i$ has exactly the negative
valuation of $g_i$. If $f^*D(y)\in J_\ell$, restriction to
$P_{2\lfloor \ell/2\rfloor}$ implies $2i>\lfloor \ell/2\rfloor$.
Hence $G$ is integral at two through degree $\lfloor \ell/4\rfloor$,
as required.
\end{proof}

\subsection{Relative sections}
For a rank-zero virtual real bundle $v$ on $P_n$ we write
\[
 Y(v)=D(P^{-v}),\qquad
 Y_{\geq k}(v)=D(P^{-v}/P_{k-1}^{-v}),\qquad P=P_n .
\]
Here $D$ applied to a spectrum denotes Spanier--Whitehead
duality. We use the same notation for localized stable spherical
twists, interpreting $-v$ as the fibrewise dual. Since $P^{-v}$
is the homotopy colimit of the spheres
$S^{-v_x}$ for $x\in P$, its dual is the homotopy limit of the
$S^{v_x}$, namely $\Gamma(P,S^v)$. This identification is natural
under pullback and transport of twists.
The diagonal of $P$ induces a pairing
$Y(v)\wedge Y(w)\rightarrow Y(v+w)$ given on sections by fibrewise
smash. Filtrations add because smashing lifts in $T_i$ and
$T_j$ gives a lift in $T_{i+j}$. A section of degree divisible
by $p$ has filtration at least one, since restriction to a
point detects its mod-$p$ Hurewicz class by the Thom isomorphism.
For finite spectra the monoidality of $\nu$ gives the corresponding
synthetic pairing and the action on sections with truncated
coefficients. The following pullback estimate works at every prime.
We use the Adams filtration on the homotopy of the section spectra.
For $s\geq1$ set
\[
                   k_p(s)=\lceil f_p(s)/2\rceil .
\]

The next assertion uses the expression of $v$ as the
realification of a virtual sum of complex line bundles of rank
zero. We retain this hypothesis for the interval version below.

\begin{lemma}\label{lem:pull}
If $x\in\pi_0Y(v)_{(p)}$ has degree zero and filtration at
least $s\geq1$, its pullback by $[p]$ has filtration at least
$s+k_p(s)$ in $\pi_0Y([p]^*v)_{(p)}$. If $k_p(s)>n$ then $x=0$.
\end{lemma}
\begin{proof}
The degree-zero hypothesis gives a lift in filtration $s$ to
$Y_{\geq1}(v)$ by Lemma~\ref{lem:remove}, after suspending by
$2n$. Set $k=k_p(s)$. The dual cells indexed by $1\leq i<k$
have relative stems $2i<f_p(s)$.
The sphere vanishing line and the cell sequences, still after suspension by $2n$, give
the $E_2$ vanishing of Lemma~\ref{lem:truncate} for the quotient
supported on these cells. This proves vanishing if $k>n$ and
otherwise gives a lift in the same filtration to $Y_{\geq k}(v)$.

Choose the coordinatewise power map, preserving each $P_i$.
On the relative section spectra the map in question is dual to
\[
 P^{-[p]^*v}/P_{k-1}^{-[p]^*v}\longrightarrow
 P^{-v}/P_{k-1}^{-v}.
\]
The complement of $P_{k-1}$ is the total space of $kL$ over
$P_{n-k}$ by projection onto the last $n-k+1$ coordinates.
A line in this complement is the graph of a map from its
last-coordinate line to $\mathbb{C}^k$. Projection identifies
the hyperplane bundle with the pullback from the base. This
identification commutes with the coordinate power maps and
restricts to every smaller coordinate flag. It therefore
identifies the twists, built from powers of $L$, also on
the subspaces used for relative sections. One-point
compactification over the complement adds $kL$ to the twists
on $P_{n-k}$, with stabilization for virtual bundles.
Explicitly, write $w^{[p]}$ for coordinatewise $p$th powers.
Over the line spanned by $w$, a graph map $\varphi$ is sent
to the linear map on the line spanned by $w^{[p]}$ taking
$w^{[p]}$ to $\varphi(w)^{[p]}$. This is independent of the
choice of $w$ on the line, since rescaling $w$ by $a$ rescales
both vectors by $a^p$. The resulting Thom map factors through
$k$ successive replacements
of $L$ by $L^p$ followed by the map on Thom spectra covering
the base power map. Each replacement acts by zero on mod-$p$
homology by the Thom isomorphism. Its dual has the same property.
Thus each dual replacement raises filtration by at least one,
as in Lemma~\ref{lem:fil}. The lift just obtained proves the claim.
\end{proof}

For a variable base $P_\ell$ use the same notation and write, for
$0\leq i\leq j\leq \ell+1$,
\[
 Y_{[i,j)}(v)=D(P_{j-1}^{-v}/P_{i-1}^{-v}),\qquad
 Y_{\geq i}(v)=Y_{[i,\ell+1)}(v).
\]
Here $P_{-1}=\varnothing$, its Thom spectrum is zero, and an
empty interval gives the zero spectrum.
\section{Thom orientations with truncated coefficients}
\label{sec:tauorientation}

We continue to work at two with $f=[2]$ and $\Psi=\psi^3-1$
on reduced real $K$-theory. An integral trivialization on a skeleton
need not extend to the whole base. We construct a section with
truncated coefficients whose pullback is prescribed.

\subsection{Coefficients and orientations}\label{sec:dycoeff}
Use the $H\mathbb{F}_2$-synthetic conventions of
Section~\ref{sec:synthetic}. Set $\mathbf{S}=\nu S^0$,
$A_b=C(\tau^b)$ for $b\geq1$ and $A_0=0$, where the cofibre
is taken on $\mathbf{S}$. Write
$\overline{Y}_b=A_b\otimes\nu Y$ for a finite spectrum $Y$.
Factoring $\tau^c=\tau^b\tau^{c-b}$ gives exact triangles
\[
 \Sigma^{[0,-b]}A_{c-b}\longrightarrow A_c\longrightarrow A_b
                     \qquad(0\leq b\leq c).
\]
The $\tau$-tower of $\mathbf{S}$ is the Whitehead tower of the
$\tau$-inverted sphere for the homological $t$-structure
\cite[Proposition~4.45(2)]{vN}. Consequently $A_b$ is the
$(b-1)$-truncation of $\mathbf{S}$. The source of
$\tau^b:\Sigma^{[0,-b]}A_b\rightarrow A_b$ is the cofibre of the
map from the $2b$-connective cover to the $b$-connective cover.
It is therefore $b$-connective, whereas $A_b$ is
$(b-1)$-truncated. The map is null by the orthogonality
of the homological $t$-structure.
We use only the action of untruncated maps and classes on
truncated coefficients. The finite constructions are localized
at two. Since $\nu$ is additive and preserves filtered colimits
\cite[Proposition~4.9(1)]{vN}, it preserves the telescope
inverting the odd integers. All duals are taken in the localized
categories.

\noindent\emph{Lifts and the bottom class.}
For finite spectra $U,V$ and a map $u:U\rightarrow V$ of positive Adams
filtration, there is a unique homotopy class $[\widetilde{u}]$ such that
\[
  \nu U\xrightarrow{\ \widetilde{u}\ }\Sigma^{[0,-1]}\nu V
                  \xrightarrow{\ \tau\ }\nu V
\]
represents $\nu u$. Existence follows from \cite[Lemma~9.15]{BHSA}.
In fact the space of lifts over the specified map $\nu u$
is contractible. The cofibres of multiplication by $\tau$ give
a fibre sequence of mapping spaces
\[
 \operatorname{Map}(\nu U,\Sigma^{[0,-1]}\nu V)
 \longrightarrow\operatorname{Map}(\nu U,\nu V)
 \longrightarrow\operatorname{Map}(\nu U,A_1\otimes\nu V).
\]
By \cite[Propositions~4.45 and 4.47]{vN}, $\nu U$ is connective
and $A_1\otimes\nu V$ is the zeroth truncation of $\nu V$
for the homological $t$-structure. Hence the last mapping
space is discrete. The space of paths from the reduction
of $\nu u$ to zero is nonempty and contractible. The lift
is therefore natural for pullbacks and prescribed identifications
of twists. We use this uniqueness only for one factor of $\tau$.

For a rank-zero oriented stable spherical twist $v$ on a finite
connected based complex $K$, let $W=K^{-v}$ and $\widetilde{W}=W/S^0$.
A section modulo $\tau^b$ means a map $\nu W\rightarrow A_b$. Its
degree is its restriction to the bottom sphere. Degree one
means that this restriction is the canonical map
$\mathbf{S}\rightarrow A_b$. The dual
description uses $\pi_{[0,0]}(A_b\otimes\nu DW)$, by monoidality
on finite spectra. This description is natural for based maps
with specified identifications of twists. Finite Thom spectra of
localized spherical fibrations are taken in the localized category.
Write $\epsilon_b:\mathbf{S}\rightarrow A_b$ for the bottom class and
$r_{b,c}:A_b\rightarrow A_c$ for $0\leq c\leq b$. The squares of powers
of $\tau$ defining the coefficient maps are the identity on the
target $\mathbf{S}$. Consequently
\[
 r_{b,c}\epsilon_b=\epsilon_c,\qquad
 r_{c,d}r_{b,c}=r_{b,d}\quad(0\leq d\leq c\leq b).
\]
In particular $\epsilon_b\ne0$ for $b\geq1$. Its image in $A_1$
corresponds to $1$ in
$\operatorname{Ext}^{0,0}_{\mathcal{A}_*}(\mathbb{F}_2,\mathbb{F}_2)$
by \cite[Theorem~9.12(5) and Corollary~9.13]{BHSA}.
For an ordinary section $\sigma:W\rightarrow S^0$ its reduction is
$\operatorname{red}_b(\sigma)=\epsilon_b\circ\nu\sigma$.
Precomposition by a Thom map commutes with both reduction and
change of coefficients. In particular every based pullback of a
degree-one section has bottom class $\epsilon_b$.

\begin{lemma}\label{lem:orientation8}
Suppose the bottom inclusion is injective on mod-two homology.
If the boundary $\partial:\widetilde{W}\rightarrow\Sigma S^0$ has Adams
filtration at least $g\geq2$, there exists a section modulo
$\tau^{g-1}$ of degree one.
\end{lemma}
\begin{proof}
The bottom triangle is short exact on mod-two homology, so
$\nu$ preserves it \cite[Lemma~9.7]{BHSA}. Its connecting map
\[
 \delta:\nu\widetilde{W}\longrightarrow\Sigma^{[1,-1]}\mathbf{S}
\]
satisfies $\tau\delta=\nu\partial$. Here $\tau$ denotes the
suspension comparison $\Sigma^{[1,-1]}\mathbf{S}\rightarrow
\nu(\Sigma S^0)$. After inversion of $\tau$ both maps agree
with the ordinary boundary. Both maps being compared have source
$\nu\widetilde{W}$ and target $\nu(\Sigma S^0)$. On this full
subcategory $\tau$-inversion is a left inverse to the fully
faithful functor $\nu$ \cite[Proposition~4.9(1)]{vN},
\cite[Corollary~4.38 and Proposition~4.40]{Pstr}.
It therefore detects the equality $\tau\delta=\nu\partial$.
This argument applies to the composite $\tau\delta$ only.
By \cite[Lemma~9.15]{BHSA},
$\nu\partial$ factors through $\tau^g$. Uniqueness of the lift
through one $\tau$ identifies $\delta$ with the remaining
$\tau^{g-1}$ times this lift. To see the extension explicitly,
rotate the synthetic triangle and put $a=g-1$. Up to the rotation
sign, its first map is
$\Sigma^{-1}\delta:\Sigma^{-1}\nu\widetilde{W}\rightarrow\mathbf{S}$,
which factors through $\tau^a$. Postcomposition with $\epsilon_a$
therefore kills it. In the exact sequence
\[
 [\nu W,A_a]\longrightarrow[\mathbf{S},A_a]
      \longrightarrow[\Sigma^{-1}\nu\widetilde{W},A_a]
\]
we can lift $\epsilon_a$ through the first arrow. Here brackets
denote homotopy classes. Composing this one lift with the maps
$r_{a,c}$ gives compatible sections for every $1\leq c\leq a$.
\end{proof}

\subsection{The mapping cone and the Whitehead tower}

Set $X=\mathrm{BSO}_{(2)}$ and fix a based self-map representing
$\Psi=\psi^3-1$. Fix the lift $\iota_2$ of Section~\ref{sec:local}
and a based homotopy $\delta_1\iota_2\simeq\Psi$.
By the homotopy fibre description of $G/O$
\cite[Remark~5.9]{CN}, the lift specifies a trivialization
of the spherical fibration classified by $J\Psi$.
Under the equivalence over $\mathrm{BSO}_{(2)}$ in
Lemma~\ref{lem:transport} it is the degree-one
equivalence $\mathbf{1}\rightarrow S^\Psi$ classified by
$\iota_2$, where $S^\Psi$ is the pullback of the universal
sphere spectrum along $\Psi$. On every stage of the tower
we use the pullback of its dual $S^{-\Psi}\rightarrow\mathbf{1}$.

For $j\geq2$, model $K_j=\mathrm{BO}\langle j\rangle_{(2)}$ by the realization
of the simplicial subset of $\operatorname{Sing} X$ of simplices
constant at the basepoint on their $(j-1)$-skeleton. It is Kan.
Horns in dimensions at most $j$ have the constant filler, and
higher horns already contain the entire $(j-1)$-skeleton.
The description of homotopy groups by simplices with constant
boundary and their simplicial homotopies shows that the map to
$\operatorname{Sing}X$ induces isomorphisms on $\pi_i$ for
$i\geq j$. The groups in lower degrees vanish since the
$(j-1)$-skeleton is a point. The inclusions $K_{j+1}\rightarrow K_j$
are cellular, and the maps induced by $\Psi$ commute with them
strictly.

Let $C_j$ be the reduced based mapping cone of $\Psi:K_j\rightarrow K_j$.
The universal spherical twist on $X$ and the preceding
trivialization on the source of $\Psi$ define a spherical twist
on the reduced mapping cone of $\Psi:X\rightarrow X$. The evaluation
maps $K_j\rightarrow X$ commute with $\Psi$ and induce maps on
cones. Denote the pullbacks of this one twist by $\gamma_j$.
Their restrictions are compatible, with the specified
trivialization on every cone.

Set $h(x)=\#\{s:1\leq s\leq x,\ s\equiv0,1,2,4\bmod8\}$
as in \cite[Notation~10.3]{BHSA}. For $j\geq2$ in these residue
classes, the projection $K_{j+1}\rightarrow K_j$ induces zero on reduced
mod-two cohomology in degrees below $2^{h(j)}$. Localization
at two preserves the mod-two cohomology of these simply
connected covers and their bottom Postnikov spaces, and
the Postnikov projections commute with localization.
By Stong's calculation \cite[Notation~10.11 and Theorem~10.12]{BHSA}, the polynomial
generators outside the image of the bottom Postnikov map
$K_j\rightarrow K(\pi_j(\mathrm{BO})_{(2)},j)$ have degrees
$i$ satisfying $s_2(i-1)\geq h(j)$, hence $i\geq2^{h(j)}$.
In lower degrees that map is therefore surjective on cohomology.
Its composite with $K_{j+1}\rightarrow K_j$ is null.

\begin{lemma}\label{lem:tworows8}
Let $B_i\rightarrow W_i'\rightarrow D_i$, $0\leq i\leq g$, be cofibre sequences
with maps from $i+1$ to $i$ given by coherent diagrams of
cofibre sequences, including the defining nullhomotopies.
Suppose the maps
on $B_i$ and $D_i$ induce zero on mod-two homology at each step.
If $u_0:W_0'\rightarrow Z$ restricts to a map of filtration at least one
on $B_0$, then $W_g'\rightarrow W_0'\rightarrow Z$ has filtration at least $g$.
\end{lemma}
\begin{proof}
Let $I$ be the fibre of the mod-two unit. Write
$T_iZ=I^{\wedge i}\wedge Z$ and $H_i=H\mathbb{F}_2\wedge T_iZ$.
Use the fibre sequence
\[
 T_{i+1}Z\longrightarrow T_iZ\xrightarrow{h_i}H_i.
\]
Inductively choose $u_i:W_i'\longrightarrow T_iZ$ and a lift
$\ell_i:B_i\longrightarrow T_{i+1}Z$ of its restriction.
The lift specifies a nullhomotopy of $(h_i u_i)|_{B_i}$.
The universal property of the cofibre gives a map
$\overline{u}_i:D_i\longrightarrow H_i$ representing $h_i u_i$
with this nullhomotopy. Its composite with $D_{i+1}\longrightarrow D_i$
is null. Indeed the adjoint map of $H\mathbb{F}_2$-modules
is zero on homotopy since the transition on the $D_i$ induces
zero on mod-two homology. Over a field this implies nullity.

Choose a nullhomotopy of this composite as a map from
$D_{i+1}$ to $H_i$. More explicitly, the homotopy pullback
\[
 \operatorname{Map}(D_{i+1},H_i)\simeq
 \operatorname{Map}(W_{i+1}',H_i)
 \times_{\operatorname{Map}(B_{i+1},H_i)} *
\]
records the homotopy on $B_{i+1}$ as part of the lift.
The mapping-space universal properties of
the cofibre $D_{i+1}$ and the fibre $T_{i+1}Z$ give a lift
$u_{i+1}:W_{i+1}'\longrightarrow T_{i+1}Z$ of the composite
to $T_iZ$, whose restriction to $B_{i+1}$ is the pullback
of $\ell_i$. Thus the nullhomotopy on $B_{i+1}$ is homotopic
relative to its endpoints to the specified one. Finally, the composite
\[
 B_{i+1}\longrightarrow B_i\xrightarrow{\ell_i}T_{i+1}Z
 \longrightarrow H\mathbb{F}_2\wedge T_{i+1}Z
\]
is null by the same module argument. Choosing such a
nullhomotopy gives $\ell_{i+1}$ and completes the induction.
Thus $u_g$ is the required filtration-$g$ lift.
\end{proof}

\begin{lemma}\label{lem:conebound8}
Let $R$ be positive and even, $R<\ell$, and set
\[
        b(\ell,R)=R-\lfloor\log_2(2\ell+R+2)\rfloor .
\]
Suppose $b(\ell,R)\geq1$. Let $K$ be a finite connected based
complex of dimension at most $2\ell+1$. For every based map
$\varphi:K\rightarrow C_{2R+2}$, the twist $\varphi^*\gamma_{2R+2}$ admits
a section of degree one modulo $\tau^{b(\ell,R)}$.
\end{lemma}
\begin{proof}
Set $t=2\ell+1$, $J=2R+2$, and $g=b(\ell,R)+1$.
Since $R$ is even, $h(J-1)=R+1$. Thus there are precisely
$g=R+1-\lfloor\log_2(t+R+1)\rfloor$ indices $2\leq j<J$ with
\[
                  h(j)>\lfloor\log_2(t+R+1)\rfloor
       \quad\text{and}\quad j\equiv0,1,2,4\bmod8 .
\]
For each such $j$ we have $t+g\leq t+R+1<2^{h(j)}$.
Descend from $K_J$ through these projections, composing each with
any intervening equivalences of covers. Each resulting map kills
positive mod-two cohomology through degree $t+R+1$.

Index the resulting $g+1$ stages by $0\leq u\leq g$, with $K_J$
at $u=0$. At stage $u$ take the reduced
mapping cone from the $(t-1+u)$-skeleton of that stage to its
$(t+u)$-skeleton, using the restriction of $\Psi$. This is the
$(t+u)$-skeleton of the full cone in its mapping-cone cell
structure. The maps between these truncated cones are inclusions
of CW pairs and preserve the spherical twists with their
specified trivializations. We use all cells in the indicated
degrees. The Adams filtration argument on this tower applies to
arbitrary spectra. Only the final pullback to a finite complex
will be used synthetically.

Write $A\rightarrow B$ for the map of skeleta at such a stage and $C$
for its reduced cone. If $v$ is the restriction of the negative
twist to $C$, the Thom pushout gives the triangle
\[
 B^{v|_B}/S^0 \longrightarrow C^v/S^0
                 \longrightarrow \Sigma \Sigma^\infty A .
\]
Indeed, for each based space $U$ in the pushout write
$T(U)=U^{v|_U}/S^0$. The Thom construction takes the homotopy
pushout $B\cup_A CA$ to the pushout
of $B^{v|_B}\leftarrow A^{v|_A}\rightarrow(CA)^{v|_{CA}}$ in spectra
under $S^0$.
Taking the cofibre of this sphere preserves the pushout.
In the cone trivialization $T(CA)=0$ and
$T(A)\simeq\Sigma^\infty A$ with reduced suspension spectrum.
Thus $T(C)$ is the cofibre of $\Sigma^\infty A\rightarrow T(B)$.
The trivialization on every cone is restricted from the one
over the cone for $X$, so these identifications also preserve
the defining nullhomotopies of Lemma~\ref{lem:tworows8}.
On the outside terms the transitions kill
mod-two homology by the Thom isomorphism and the cone quotient.
At consecutive stages the target skeleta have dimensions
$t+u$ and $t+u+1$, while the source skeleta have dimensions
$t-1+u$ and $t+u$. Consequently, in the top homological
degree of either old skeleton, the new skeleton already has
the homology of the full space. The full-space vanishing
therefore applies at these endpoints as well as in all lower degrees.

Index the initial highest cover by $g$ and the lowest by zero.
Thus the downward step at index $i$ is $u=g-i$.
Let $\mathcal{C}_i$ be the cone at index $i$ and $v_i$ its
negative twist. Put $W'_i=\mathcal{C}_i^{v_i}/S^0$. The compatible
bottom inclusions give a diagram of stable cofibre sequences
\[
 \begin{array}{ccccccc}
 S^0&\longrightarrow&\mathcal{C}_{i+1}^{v_{i+1}}&\longrightarrow&W'_{i+1}
           &\xrightarrow{\partial_{i+1}}&\Sigma S^0\\
 \Vert&&\downarrow&&\downarrow&&\Vert\\
 S^0&\longrightarrow&\mathcal{C}_i^{v_i}&\longrightarrow&W'_i
           &\xrightarrow{\partial_i}&\Sigma S^0 .
 \end{array}
\]
The end maps are identities by the chosen identification at the
basepoint. The mod-two Thom isomorphism identifies the bottom
map on homology with inclusion of the basepoint in a connected
space. Thus $\partial_0$ is zero on mod-two homology. In
particular, writing $B_{\mathrm{low}}$ for the target skeleton at the
lowest cover, the composite
\[
 B_{\mathrm{low}}^{v_0|_{B_{\mathrm{low}}}}/S^0\longrightarrow W'_0
       \xrightarrow{\partial_0}\Sigma S^0
\]
has Adams filtration at least one
\cite[Propositions~2.102 and 2.104(2)]{vN}.
Lemma~\ref{lem:tworows8} now
places the stable boundary $\partial_g$ in filtration at least $g$.

By based cellular approximation the map $\varphi$ in the
statement factors up to homotopy through $\mathcal{C}_g$, the
$t$-skeleton of $C_J$. For the pulled-back negative twist $w$,
the boundary of $K^w/S^0$ is the composite of the induced Thom
quotient map with $\partial_g$. Precomposition preserves the
lift to $T_g(\Sigma S^0)$. The bottom homology injection again
follows from the Thom isomorphism. Lemma~\ref{lem:orientation8}
applies to this finite Thom spectrum and gives the required
order $g-1=b(\ell,R)$.
\end{proof}

\subsection{Matching the two restrictions}
Call a degree-one spherical equivalence on $P_\ell$ \emph{extendible}
if its normal invariant, including the bundle difference, extends
over $P_\infty$ at two. By uniqueness of transport in
Section~\ref{sec:local} and Lemma~\ref{lem:action},
two extendible equivalences with the same
bundle difference agree after transport for even $\ell$. For any
$\ell$ their ratio fixes every even-degree section. A polynomial
in $y$ without constant term over $\mathbb{Z}_{(2)}$ extends over
$P_\infty$ by the localized additive structure
on $\mathrm{BSO}$. Applying $\iota_2$ gives an extendible equivalence
whose bundle difference is $\Psi$ of that class.

Here $D$ denotes a twist on $P_\ell$. Since $\Psi$ kills
constant classes, subtracting the ranks of $H$ and $H_0$
does not change either of the two equations below.

\begin{proposition}\label{prop:match8}
Let $R$ be positive and even, with $R<\ell$. Let $D,H,H_0$
be classes in $\widetilde{\mathrm{KO}}^0(P_\ell)_{(2)}$ represented
by polynomials in $y$ over $\mathbb{Z}_{(2)}$ with zero constant
term. Suppose that
\[
       f^*D=\Psi H,\qquad D|_{P_R}=(\Psi H_0)|_{P_R}.
\]
If $b=b(\ell,R)\geq1$, there is
a degree-one section $E$ of twist $D$ modulo $\tau^b$ on $P_\ell$
such that
\begin{enumerate}
\item its restriction on $P_R$ is the reduction of an extendible
equivalence of twist $D|_{P_R}$,
\item its pullback by $f$ is the reduction of an extendible
equivalence of twist $f^*D$ on $P_\ell$.
\end{enumerate}
All identities use the oriented bundle transports of
Section~\ref{sec:local}.
\end{proposition}
\begin{proof}
Set $D'=D-\Psi H_0$, $H'=H-f^*H_0$ and let $i:P_R\rightarrow P_\ell$
be the inclusion. Then $i^*D'=0$ and $f^*D'=\Psi H'$ by
naturality. Since $f$ preserves the flag, $\Psi i^*H'=0$.
On $P_R$ the matrix of $\Psi$ in the basis $y,\ldots,y^{R/2}$
is triangular with diagonal $9^a-1$ for $1\leq a\leq R/2$.
The group is torsion-free since $R$ is even
\cite[Theorem~2]{Fu}, so $i^*H'=0$.

Write $\pi:P_\ell\rightarrow Q=P_\ell/P_R$. With reduced real $K$-groups
localized at two, the exact sequence of this quotient contains
\[
 0=\widetilde{\mathrm{KO}}^{-1}(P_R)_{(2)}
 \longrightarrow \widetilde{\mathrm{KO}}^0(Q)_{(2)}
 \xrightarrow{\pi^*}\widetilde{\mathrm{KO}}^0(P_\ell)_{(2)}
 \xrightarrow{i^*}\widetilde{\mathrm{KO}}^0(P_R)_{(2)} .
\]
The first vanishing is \cite[Theorem~2]{Fu}. Denote the unique
lifts of $D',H'$ by $\overline{D},\overline{H}$ and the induced power
map by $\overline{f}$. Then $\overline{f}^*\overline{D}-\Psi\overline{H}$ pulls back to
zero, so $\overline{f}^*\overline{D}=\Psi\overline{H}$ on $Q$ by injectivity.

Choose based maps to $X$ representing these bundle classes
and a based homotopy realizing the equality. Since $Q$ has no
positive cells below $2R+2$, the space of based maps from $Q$
to the $(2R+1)$-st Postnikov truncation of $X$ is contractible.
By the fibre description of the connected cover,
\[
 \operatorname{Map}_*(Q,K_{2R+2})\longrightarrow
 \operatorname{Map}_*(Q,X)
\]
is an equivalence. We may thus lift the representatives
together with the chosen homotopy.

We thus have a homotopy commutative square of based spaces
\[
\begin{array}{ccc}
 Q&\xrightarrow{\ \overline{H}\ }&K_{2R+2}\\
 {\scriptstyle\overline{f}}\downarrow&&\downarrow{\scriptstyle\Psi}\\
 Q&\xrightarrow{\ \overline{D}\ }&K_{2R+2}.
\end{array}
\]
Write $\mathcal{H}$ for the chosen based homotopy from
$\overline{D}\overline{f}$ to $\Psi \overline{H}$. On $C(\overline{f})=Q\cup_{\overline{f}} CQ$ define the map
to $C_{2R+2}$ by $\overline{D}$ on the target copy of $Q$. On the first
half of each cone segment follow $\mathcal{H}$ and on the
second half take the cone on $\overline{H}$. Let $v$ be the pullback of
$\gamma_{2R+2}$ under this map. The mapping cone $C(\overline{f})$
is finite and connected of dimension at most $2\ell+1$.
Lemma~\ref{lem:conebound8} supplies a degree-one
section with the stated coefficients. Restrict it to the
target copy of $Q$, where $v$ is classified by $\overline{D}$.

Let $j:CQ\rightarrow C(\overline{f})$ be the canonical map, and denote
the cone base and the target inclusion by $a:Q\rightarrow CQ$ and
$i_Q:Q\rightarrow C(\overline{f})$, respectively. By construction
\[
 j\circ a=i_Q\circ\overline{f},\qquad
 a^*j^*v=\overline{f}^*i_Q^*v .
\]
Thus we can compute the power pullback of the target section
by restricting its extension first to the cone and then to the
cone base. Transport
along $\mathcal{H}$ identifies $\overline{f}^*\overline{D}$ with $\Psi \overline{H}$.
Under this identification the bottom inclusion and the
gluing map for the negative twist are respectively
\[
 S^0\xrightarrow{\ \simeq\ }(CQ)^{-j^*v},\qquad
 S^{-\Psi \overline{H}}\xrightarrow{\ \iota_2(\overline{H})^\vee\ }\mathbf{1}.
\]
The first map is an equivalence since $CQ$ is contractible.
In the chosen trivialization the pullback along $j$ is thus
homotopic to the constant unit, as it has degree one. On the
base of the cone it gives the reduction of the displayed dual
map, equivalently the reduction of the section $\iota_2(\overline{H})$ of the positive twist.

Throughout the construction on $Q$ we retain the chosen
homotopy in the square. By Lemma~\ref{lem:transport} its
transport pulls back to the transport on $P_\ell$. Only on
$P_\ell$ do we invoke the vanishing of $\widetilde{\mathrm{KO}}^{-1}$
to discard the choice of path. Dualization takes the section
$\mathbf{1}\rightarrow S^{\Psi \overline{H}}$ to the displayed map of the
negative twist and commutes with this pullback.
Let $z$ be the section restricted along $i_Q$ and put
$E'=\pi^*z$. Since $\pi i$ is constant and $\pi f=\overline{f}\pi$, the bottom condition and the cone calculation
give
\[
 i^*E'=\operatorname{red}_b(\mathbf{1}),\qquad
 f^*E'=\operatorname{red}_b\bigl(\iota_2(H')\bigr).
\]
Here $\mathbf{1}$ denotes the constant unit section in the
trivialization over $P_R$ induced by the quotient. Use the
action of the genuine equivalence $F_0=\iota_2(H_0)$ to form
$E=E'F_0$, of twist $D'+\Psi H_0=D$. By naturality of that
action and of reduction we obtain
\[
 \begin{split}
 i^*E&=\operatorname{red}_b(i^*F_0),\\
 f^*E&=\operatorname{red}_b\bigl(\iota_2(H')\,f^*F_0\bigr).
 \end{split}
\]
The two ordinary equivalences extend by the polynomial
construction and the product and pullback operations on
$P_\infty$ of Section~\ref{sec:local}. The based restrictions
of $E$, $i^*E$ and $f^*E$ are all $\epsilon_b$, since the
ordinary factors have degree one. The calculation uses only
the specified trivialization of $J\Psi$ and the action of
ordinary equivalences on truncated sections.
\end{proof}

\section{Successive pullbacks at the prime two}
For $P=P_\ell$ we use the section spectra of Section~\ref{sec:desc}.
In Lemmas~\ref{lem:interval8} and~\ref{lem:mix8} we take $v$
to be the realification of a virtual sum of complex line
bundles of rank zero in total.
The cofibre sequences of intervals are short exact on mod-two
homology because all cells are even. They remain exact after
$\nu$ and reduction modulo $\tau^b$. A class in bidegree
$[0,s]$ has \emph{degree zero} if it restricts to zero at the
basepoint, with the same coefficients.

For classes on the untruncated section spectra, we read the Adams
filtration from the image under $\tau$-inversion as in
Section~\ref{sec:synthetic}, now with $p=2$.

\begin{lemma}\label{lem:short8}
Let $b\geq1$ and $s\geq2$. Every degree-zero class in bidegree
$[0,s]$ of $\overline{Y(v)}_b$ lifts to the relative object
starting at index $\min(\ell+1,s-1)$.
\end{lemma}
\begin{proof}
First lift relative to the point. On the remaining cells with
$1\leq i<s-1$ the sphere groups on the reductions modulo $\tau$
in question are $\operatorname{Ext}^{s+j,s+j+2i}$ for $j\geq0$.
They vanish since $2i\leq2s-4<f_2(s+j)$
\cite[Theorem~3.4.5]{Ra}. The coefficient triangles and the
cell triangles give the assertion.
\end{proof}

\begin{lemma}\label{lem:interval8}
For $0\leq k\leq\ell+1$ the synthetic pullback by $f$
on relative sections starting at $k$ is divisible by $\tau^k$.
For $k\leq\ell$ it factors as the base power map of
Lemma~\ref{lem:pull} followed by $k$ fibre replacements.
For $k\leq r\leq\ell+1$ the base power map on $[r,\ell+1)$
is divisible by $\tau^{r-k}$.
\end{lemma}
\begin{proof}
For $k=\ell+1$ both relative spectra are zero. Suppose
$k\leq\ell$. If $r=\ell+1$, only the assertion for the
subinterval is vacuous.
Let $B=P_{\ell-k}$ be the complementary coordinate subspace
and let $g=[2]:B\rightarrow B$. By the description
of the open complement in Lemma~\ref{lem:pull}, the map before
duality factors as
\[
 B^{kL-g^*(v|_B)}\longrightarrow B^{g^*(kL-v|_B)}
                \xrightarrow{\ g\ } B^{kL-v|_B}.
\]
The first arrow replaces $L$ by $L^2$ in $k$ successive
steps. Each step induces zero on mod-two homology. After
duality the synthetic maps are thus divisible by $\tau$
by \cite[Lemma~9.15]{BHSA}.
For $r\leq\ell$, projection onto the last $\ell-k+1$
coordinates identifies $P_{r-1}\setminus P_{k-1}$ with the
total space of $kL$ over $P_{r-k-1}\subset B$.
We therefore take all three Thom spectra relative to this
subspace, which is preserved by $g$. For the second arrow
apply the complement description to the rank-zero twist
$(kL)_{\mathbb{R}}-v|_B-2k$ and its pullback. Restore the
common suspension by $2k$ in ordinary spectra before applying
duality and $\nu$. This gives $r-k$ fibre replacements, each
zero on mod-two homology. The dual base map on this
subinterval is therefore divisible
by $\tau^{r-k}$. All these maps commute with forgetting
the relative condition.
\end{proof}

\begin{lemma}\label{lem:mix8}
Let $b\geq1$, $s\geq3$ and let
$x\in\pi_{[0,s]}\overline{Y(v)}_b$ have degree zero.
Suppose $b\leq r\leq \ell+1$, $0\leq c\leq b$ and the restriction
of $x$ to $P_{r-1}$ vanishes modulo $\tau^c$. If
$s-1+2c\geq b$, then $f^*x=0$ modulo $\tau^b$.
For $v=0$ one may replace $s\geq3$ by $s\geq1$ with the other
hypotheses unchanged.
\end{lemma}
\begin{proof}
If $c=b$, lift to the interval starting at $r$ and use
Lemma~\ref{lem:interval8}. Otherwise the coefficient triangle
\[
 \Sigma^{[0,-c]}A_{b-c}\longrightarrow A_b
                      \longrightarrow A_c
\]
shows that the restricted class comes from bidegree $[0,s+c]$
modulo $\tau^{b-c}$. Its preimage can be taken of degree zero.
For $c=0$ this is immediate. For $c>0$ the first map is
injective on the relevant group of a point provided
$\pi_{[1,s-1]}A_c=0$, by the long exact sequence.
For $0\leq j<c$ the $j$th layer contributes the sphere group
$\operatorname{Ext}^{s-1+j,s+j}$, which vanishes because
$1<f_2(s-1+j)$ for $s\geq3$. Exactness gives the desired zero.
For $v=0$ the evaluation at the basepoint has a section by
constant classes, natural in the coefficients. Project any
preimage to the kernel of evaluation using this splitting.
Its image is unchanged, so no lower bound on $s$ is needed
for this step. In every nontrivial case $s+c\geq2$, since
$s-1+2c\geq b\geq1$.

Let $k=\min(r,s+c-1)$. By Lemma~\ref{lem:short8} shorten the
preimage to $[k,r)$ and map it back to coefficients $A_b$.
This gives a relative representative on $[k,r)$ reducing to
zero modulo $\tau^c$ and mapping to the prescribed restriction.

Suppressing $v$, consider the square of section spectra
\[
 \begin{array}{ccc}
  Y_{[k,\ell+1)}&\longrightarrow&Y_{[0,\ell+1)}\\
  \downarrow&&\downarrow\\
  Y_{[k,r)}&\longrightarrow&Y_{[0,r)} .
 \end{array}
\]
The horizontal maps forget a relative condition and the vertical
maps are restrictions. Both vertical fibres are $Y_{[r,\ell+1)}$
and the induced map between them is the identity. Both fibre
sequences are short exact on mod-two homology. Hence the square
remains a homotopy pullback after applying $\nu$ and tensoring
with $A_b$. Choose a simultaneous lift of
$x$ to $[k,\ell+1)$ whose restriction to $[k,r)$ is the representative
just constructed. In detail, the two classes agree after mapping
to the $[0,r)$ corner. Choosing a path between their images
in the mapping space gives a point of the homotopy pullback.
No uniqueness of the lifts is needed.

If $k\geq b$, Lemma~\ref{lem:interval8} proves the assertion.
Otherwise $k=s+c-1$ and the numerical hypothesis gives
$b-k\leq c$. Reduce the simultaneous lift modulo $\tau^{b-k}$.
Its restriction to $[k,r)$ is zero, so exactness gives a
representative supported on $[r,\ell+1)$. The base power map
of Lemma~\ref{lem:interval8} is divisible by $\tau^{r-k}$,
where $r-k\geq b-k$. Thus it kills this representative by the
null action of $\tau^{b-k}$ on $A_{b-k}$ established in
Section~\ref{sec:dycoeff}.

Let $M$ denote the intermediate section spectrum after the base
power map and before the last $k$ fibre replacements, and let
$u\in\pi_{[0,s]}\overline{M}_b$ be the resulting class.
Its image with coefficients $A_{b-k}$ is zero. The coefficient
triangle
\[
 \Sigma^{[0,-(b-k)]}A_k\longrightarrow A_b
                           \longrightarrow A_{b-k}
\]
therefore supplies
$w\in\pi_{[0,s+b-k]}\overline{M}_k$ whose image is $u$.
The composite of the remaining $k$ fibre replacements is
divisible by $\tau^k$ before reduction of coefficients.
Its action on $w$ is zero, since the $\tau^k$ factor can be
moved to $A_k$ and
$\tau^k:\Sigma^{[0,-k]}A_k\longrightarrow A_k$ is null.
Naturality of the coefficient triangle shows that the same
composite kills $u$ with coefficients $A_b$.
Forgetting the relative condition proves the assertion.
\end{proof}

\subsection{The upper levels}
For $i\geq2$ set $M_i=2^i$ and write $y_b=Y_b(y)$.
On $P_{M_i-2}$ we have
\[
                y_{M_i},\ 2y_{M_i/2}\in J_{M_i-2}.
\]
Indeed take $p=2$ and $2m=M_i-2$ in the computation of
$V/I$ in the proof of Theorem~\ref{thm:optimal}.
Evaluation at $y$ identifies $V$ there with
$\widetilde{\mathrm{KO}}^0(P_{M_i-2})_{(2)}$ and $I$ with $J_{M_i-2}$.
The quotient exponents satisfy $e_i=1$ and $e_j=0$ for $j>i$.
Thus $V_{i+1}=0$ and $2V_i=0$ in the notation of that proof.
Both memberships extend to $P_{M_i-1}$. Indeed $M_i-1\equiv3\bmod4$,
so restriction to $P_{M_i-2}$ is an isomorphism on reduced $\mathrm{KO}^0$
by \cite[Theorem~2]{Fu}. The image of $\Psi$ is stable under
$[2]^*$.

Set $R_i=t_2(L^{2^{i-1}})$ for $i\geq1$. On $P_{M_i-1}$ the
bundle differences of $R_{i+1}$ and $R_i^2$ are
$([2]^*-1)y_{M_i}$ and $([2]^*-1)(2y_{M_i/2})$, respectively.
Both belong to $J_{M_i-1}$ for $i\geq2$.
Applying $\iota_2$ to polynomial solutions supplies extendible
degree-one equivalences
$U_i,V_i'$ with these two differences, respectively.
Define reduced stable cohomotopy classes
\[
      X_i=R_{i+1}U_i^{-1}-2,\qquad
      X_i'=R_i^2 (V_i')^{-1}-4\qquad\text{on }P_{M_i-1}.
\]
These classes are independent of the chosen equivalences
by Lemma~\ref{lem:action}, since the degrees before subtraction
are even. This argument also applies
to every restriction. Consequently, for $Z_i=X_i$ or $X_i'$,
\begin{equation}\label{eq:normpull}
     Z_{i+1}|_{P_{M_i-1}}=[2]^* Z_i .
\end{equation}

\begin{lemma}\label{lem:normpower}
For $i\geq3$ the restriction of either $Z_i$ to $P_{2^{i-1}-1}$
has Adams filtration at least $2^{i-2}+1$.
\end{lemma}
\begin{proof}
We apply the untwisted case of Lemma~\ref{lem:mix8}.
Every reduced stable cohomotopy class on $P_j$ has positive
Adams filtration by the degree test in Section~\ref{sec:desc}.
Its unique lift as a homotopy class in bidegree $[0,1]$
is natural in the base by
Section~\ref{sec:dycoeff}, and therefore has degree zero.

Both classes $Z_2$ vanish on $P_2$. In fact the Hopf attaching
map $\eta$ of $P_2$ gives the exact sequence
\[
  \pi_4^S\longrightarrow\widetilde{\pi}_S^0(P_2)
       \longrightarrow\pi_2^S\xrightarrow{\ \eta\ }\pi_3^S .
\]
At two the first group vanishes and $\eta^2$ generates
$\pi_2^S\cong\mathbb{Z}/2$. For the Hopf element
$\nu_{\mathrm{H}}\in\pi_3^S$ we have $\eta^3=4\nu_{\mathrm{H}}\neq0$
\cite[Theorems~1.1.13 and 1.1.14]{Ra}. Thus the bidegree
$[0,1]$ lift on $P_3$ comes from the
relative top cell. Pullback by $[2]$ adds three powers of
$\tau$ there by Lemma~\ref{lem:interval8}. By
\eqref{eq:normpull} this gives more than the required bound
for $i=3$.

For $i\geq4$, set $r=2^{i-2}$ and $h=r/2+1$.
Let $x$ be the unique bidegree $[0,1]$ lift of $Z_{i-1}$
on $P_{2r-1}$. Its underlying class on $P_{r-1}$ has
filtration at least $h$ by induction, so choose a bidegree
$[0,h]$ lift $\widetilde{x}$ there \cite[Lemma~9.15]{BHSA}. Uniqueness
at filtration one gives $x|_{P_{r-1}}=\tau^{h-1}\widetilde{x}$.
Apply Lemma~\ref{lem:mix8} to the reduction of $x$
with $s=1$, $b=r$ and $c=h-1=r/2$. Indeed $s-1+2c=r$.
Thus $[2]^*x$ is divisible by $\tau^r$ by the coefficient
triangle. After realization, \eqref{eq:normpull} gives filtration
at least $r+1$ for the required restriction of $Z_i$.
\end{proof}

\begin{theorem}\label{thm:oddlast}
Suppose $n\geq12$, set $a=\lceil\log_2(n+1)\rceil$, and let the
total degree and Pontryagin coefficients agree. If $d\geq a+1$
then $z_{(2)}=0$.
\end{theorem}
\begin{proof}
Take $m_0=2^{a-1}$, so $m_0\leq n\leq2m_0-1$ and $a\geq4$.
Write $q=\nu_2(D)$ and $t=\min(c_d(A),c_d(B))$.
We may assume $q\leq n+1$ by Lemma~\ref{lem:van}.
By Corollary~\ref{cor:dyautomatic} we have
$q\geq n/2+a/2+3\geq n+4-m_0$.

Set $C=\prod_{j=1}^a R_j^{c_j}$ and
$T=\sum_{j>a}c_j(A)=\sum_{j>a}c_j(B)$.
One has $T,c_a\geq t+\Delta\geq2$. Normalize all steps of
levels above $a$, replacing $R_{i+1}$ by $F_i=2+X_i$
for $i\geq a$. After the common odd scalar has been removed,
both section products now have the form
$C\prod_{b=1}^T F_{i_b}$. Let $U_A,U_B$ be the products of the $U_i$ removed on
the two sides. The lower steps agree, so the extendible
equivalence $E=U_AU_B^{-1}$ has difference $D_1$.
Cancelling $U_A$ in Lemma~\ref{lem:notop7} reduces the
comparison to equality of the two normalized products.

For $i\geq a+1$ one can replace $F_i$ by $2$ without changing
either full product. Indeed $X_i$ has filtration at least $m_0+1$
by Lemma~\ref{lem:normpower}, and the other $q-1$ factors each
have filtration at least one. Hence the difference has degree
zero and filtration greater than $n+1$ and vanishes by
Lemma~\ref{lem:pull}. Next $(U_a|_{P_n})^2$ and $V'_{a+1}|_{P_n}$ have
the same bundle difference. The ratio fixes the degree-four
section $R_{a+1}^2$ by Lemma~\ref{lem:action}, so
$F_a^2-4=X_{a+1}'|_{P_n}$. The same estimate with $q-2$ other
factors permits us to replace pairs of $F_a$ by $4$. According
to the parity of the number of copies of $F_a$, each normalized
product is now either $2^T C$ or $2^{T-1}CF_a$.
It suffices to prove $2^{T-1}C(F_a-2)=0$.

Remove two factors $R_a$ from $C$ and multiply the resulting
product by $2^{T-1}$. Call this section $D'$. It is a product
of $q-3$ degree-two factors. Write $x=X_a|_{P_n}=F_a-2$ and
$x'=X_a'|_{P_n}$. Since $4x+x^2=X_{a+1}'|_{P_n}$ has filtration
at least $m_0+1$, the product $D'(4x+x^2)$ has degree zero and
filtration at least $q+m_0-2>n+1$. Thus it vanishes by
Lemma~\ref{lem:pull}, since $f_2(n+2)\geq2n+1$.

It remains to prove $D'x^2=D'xx'=0$. Set
\[
 k_1=\lfloor(n+1)/2\rfloor,\qquad k_2=\lceil(n+1)/2\rceil.
\]
Then $m_0/2\leq k_i\leq m_0$, and
\[
       q-3\geq n+1-m_0=(k_1-m_0/2)+(k_2-m_0/2).
\]
Take $k_1-m_0/2$ factors of $D'$ for $D'_1$ and the remainder
for $D'_2$. Then $D'_i$ has at least $k_i-m_0/2$ factors.
On $P_{k_i-1}$ each of $D'_i x,D'_i x'$ has filtration at least
$k_i+1$ by Lemma~\ref{lem:normpower}. Since
$f_2(k_i+1)\geq2k_i-1>2(k_i-1)$, Lemma~\ref{lem:pull} makes
both products zero there. Hence the products $D'x^2$ and $D'xx'$
lie in skeletal filtration at least $k_1+k_2=n+1$ and vanish.
Indeed the external product of relative lifts is relative to
the union of $P_{k_1-1}\times P_n$ and $P_n\times P_{k_2-1}$.
This union contains the $2n$-skeleton of $P_n\times P_n$.
Pullback along a cellular approximation to the diagonal gives
zero, and transport along the approximating homotopy identifies
the pullback twist with the original sum of twists.

Subtracting $D'x^2=0$ from $D'(4x+x^2)=0$ gives $4D'x=0$.
Adding $D'xx'=0$ gives $D'(4+x')x=0$. Since $(4+x')V_a'=R_a^2$,
multiplication by $V_a'$ restores the
two removed factors $R_a$, giving $2^{T-1}C(F_a-2)=0$.
This proves the claimed vanishing by the unit comparison
of Lemma~\ref{lem:notop7}.
\end{proof}

\subsection{The dyadic vanishing theorem}
\begin{theorem}\label{thm:dyadic8}
For the class of Proposition~\ref{prop:compare}, $z_{(2)}=0$
for every $n\geq7$.
\end{theorem}
\begin{proof}
By Proposition~\ref{prop:compare}(3) we may assume that the
dyadic profiles differ. We resume the partition notation
$\alpha_j,\beta_j,q_j$ of Section~\ref{sec:two}, with
$q_1=\lambda_2$ and $a=\lceil\log_2(n+1)\rceil$.
By Lemma~\ref{lem:van} we may assume that $q_1\leq n+1$
and $f_2(q_1)\leq2n$. By
Propositions~\ref{prop:band6} and~\ref{prop:dyinitial} we have
$d\geq4$ and $n\geq12$. Theorem~\ref{thm:oddlast} covers $d>a$.
Suppose $4\leq d\leq a$. Write
\[
 R=2\lfloor n/4\rfloor,\quad R'=2\lfloor R/4\rfloor,\qquad
 D_j=v_{\alpha_j}-v_{\beta_j}.
\]
Thus $D_1=f^*D_2$, $D_2=f^*D_3$ since $c_1,c_2$ agree.

By Lemma~\ref{lem:notop7}, $D_1=\Psi H$ for a polynomial
$H$ on $P_n$ and the integral twists agree.
Apply Lemma~\ref{lem:detect7} twice. This gives
$D_2\in J_R$ on $P_R$ and $D_3\in J_{R'}$ on $P_{R'}$.
A polynomial solution on a smaller base can be evaluated on
the larger one.

Let $N=b(n,R)$ and $N'=b(R,R')$ as in
Corollary~\ref{cor:num8}. Choose the truncation orders
\[
 b=n+2-q_1,\qquad c=\max\{0,\lceil(b-q_2+1)/2\rceil\}.
\]
Since $q_1\leq n+1$, we have $b\geq1$. The tail bounds
$q_j\geq(d-j+1)(t+\Delta)$ for $j<d$ give $q_2\geq3$
and $q_3\geq2$. Thus $0\leq c\leq b$ and $q_2-1+2c\geq b$.
Corollary~\ref{cor:num8} gives $b\leq N\leq R+1$ and
$b-q_2+1\leq2\min(N',q_3-1)$. In particular, if $c>0$,
then $c\leq\min(N',q_3-1)$. If $N'\leq0$, the same inequality
for $b-q_2+1$ forces $c=0$, so no second orientation is needed.

Apply Proposition~\ref{prop:match8} with $D_2$ on $P_n$ and
denote the section modulo $\tau^b$ by $E_2$. Its pullback
and its restriction to $P_R$ are the reductions of extendible
equivalences $E_1$ and $E_2^0$, respectively. If $c>0$, then
$N'>0$ and $c\leq N'$, so we may apply the same proposition
with $D_3$ on $P_R$. Denote its reduction modulo $\tau^c$
by $E_3$. Its pullback is the reduction of an extendible
equivalence of twist $f^*D_3=D_2|_{P_R}$. Since $R$ is even,
this genuine equivalence agrees with $E_2^0$ after transport,
by Lemma~\ref{lem:action}. We use this equality before reducing
both sides to the same coefficient object $A_c$.

Let $\mathcal{S}(v)=\pi_{[0,0]}\nu Y(v)$
and $\mathcal{S}_b(v)=\pi_{[0,0]}\overline{Y(v)}_b$, where
the base of $Y(v)$ is the space on which $v$ is defined,
either $P_n$ or $P_R$.
Write $\operatorname{red}_b$ for reduction modulo $\tau^b$,
$\operatorname{red}_{b,c}$ for further reduction modulo
$\tau^c$ when $c\leq b$, and $i:P_R\rightarrow P_n$ for
the inclusion. For every genuine equivalence $F$ of twist
$w$ the following square commutes.
\[
\begin{array}{ccc}
\mathcal{S}(v)&\xrightarrow{\ \cdot F\ }&\mathcal{S}(v+w)\\
{\scriptstyle\operatorname{red}_b}\downarrow&&
     \downarrow{\scriptstyle\operatorname{red}_b}\\
\mathcal{S}_b(v)&\xrightarrow{\ \cdot F\ }&\mathcal{S}_b(v+w)
\end{array}
\]
The bottom map is the action of the original equivalence on the
coefficient object. The same diagram holds with $[0,s]$ in place
of $[0,0]$ and, with the corresponding degree shift, for the
action of any untruncated class. It follows by tensoring the
action map with the unit $\mathbf{S}\rightarrow A_b$. Pullbacks commute
with the square by naturality. The matching conditions just
proved read
\[
 f^*E_2=\operatorname{red}_b E_1,\qquad
 i^*E_2=\operatorname{red}_b E_2^0,\qquad
 f^*E_3=\operatorname{red}_c E_2^0\quad(c>0).
\]
In particular the genuine equivalences in these identities
act before or after reduction. No product of two truncated
classes is needed.

Each step $t_2(L^u)$ has even degree and hence positive Adams
filtration. With $w_u=(L^{2u}-L^u)_{\mathbb{R}}$, its lift
in $\pi_{[0,1]}\nu Y(w_u)$ is unique up to homotopy and is
preserved by pullback, by Section~\ref{sec:dycoeff}.
Multiply the lifts in increasing order of the
levels to form $\widetilde{\rho}_{\alpha_j}$ and
$\widetilde{\rho}_{\beta_j}$ of bidegree $[0,q_j]$.
Each factor has stem zero, so reordering introduces no sign
under the convention of Section~\ref{sec:synthetic}. The
corresponding permutations of the even real summands preserve
orientation, and the transport on homotopy classes is unique
by Section~\ref{sec:local}. For $j<d$
the first $c_j$ factors are lifts of $t_2(L)$ and each
remaining factor is the pullback of the corresponding lift
at level $j+1$. Thus the factorizations in
Section~\ref{sec:two} hold for these products by associativity.
We need no uniqueness of a lift through $\tau^{q_j}$.
Let $i_0$ denote the inclusion of the basepoint and let
$\widetilde{2}\in\pi_{[0,1]}\mathbf{S}$ be the unique
filtration-one lift of the degree-two map. Then
\[
 i_0^*\widetilde{\rho}_{\alpha_j}
  =i_0^*\widetilde{\rho}_{\beta_j}
  =(\widetilde{2})^{q_j}.
\]
On $P_n$ consider
\[
       x_2=\widetilde{\rho}_{\beta_2} E_2
                 -\operatorname{red}_b\widetilde{\rho}_{\alpha_2}
       \in \pi_{[0,q_2]}\overline{Y(v_{\alpha_2})}_b .
\]
The class $x_2$ has degree zero. Indeed, evaluation of both
terms at the basepoint gives
$\operatorname{red}_b((\widetilde{2})^{q_2})$ by the preceding
identity and the bottom condition on $E_2$. Suppose $c>0$.
Define $x_3$ on $P_R$ by the same formula at the next level
modulo $\tau^c$. Its degree is zero for the same reason.
The lifted
factorizations and compatibility of orientations give
\[
     \operatorname{red}_{b,c}(i^*x_2)
          =\widetilde{t_2(L)}^{\,c_2} f^*x_3 .
\]
Here $c_2$ counts entries divisible by four, whereas $c$ is
the truncation order. Both sides have bidegree $[0,q_2]$
since $c_2+q_3=q_2$.
Lemma~\ref{lem:short8} shortens $x_3$ to an interval starting
at $\min(q_3-1,R+1)$. Hence Lemma~\ref{lem:interval8} makes the
right side zero since $c\leq q_3-1$ and $c\leq R+1$.
If $c=0$ the required reduction is zero by definition.

Use Lemma~\ref{lem:mix8} on $x_2$ with $s=q_2$, $r=R+1$.
It gives $f^*x_2=0$ modulo $\tau^b$. The untruncated class
\[
             x_1=\widetilde{\rho}_{\beta_1} E_1
                        -\widetilde{\rho}_{\alpha_1}
\]
therefore reduces to zero modulo $\tau^b$, since its reduction
is $\widetilde{t_2(L)}^{\,c_1}f^*x_2$ in bidegree
$[0,c_1+q_2]=[0,q_1]$. Exactness of the
$\tau^b$-triangle gives a lift in bidegree $[0,q_1+b]$.
Consequently the ordinary realization has filtration at least
$q_1+b=n+2$. Its degree is zero, so it vanishes by
Lemma~\ref{lem:pull}.

After realization, $E_1$ and $E_BE_A^{-1}$ of
Lemma~\ref{lem:notop7} have the same bundle difference $D_1$ on
$P_n$. Both extend over $P_\infty$ as normal invariants. By
Lemma~\ref{lem:action} their ratio fixes the even-degree section
$\rho_{\beta_1}$, including when $n\equiv1\pmod4$. Hence
$\rho_{\beta_1}E_BE_A^{-1}=\rho_{\beta_1}E_1=\rho_{\alpha_1}$.
Lemma~\ref{lem:notop7} now gives $z_{(2)}=0$.
\end{proof}

\subsection{Conclusion}\label{sec:conclusion}
\begin{proof}[Proof of Theorems~\ref{thm:local9} and~\ref{thm:normal}]
Take $z$ as in Proposition~\ref{prop:compare}. For odd primes
combine Theorem~\ref{thm:eigen}, Proposition~\ref{prop:oddnum}
and Theorem~\ref{thm:oddvan}. At two, Theorem~\ref{thm:dyadic8}
proves vanishing for $n\geq7$. The separate numerical assertion
of Theorem~\ref{thm:local9}(2) follows from
Lemma~\ref{lem:sharpq8} in its stated range.
For $3\leq n\leq6$, unequal dyadic profiles force
$\lambda_2\geq n+2$. Indeed, equality of the products gives
$\lambda_2\geq d(t+\Delta)$ with $t\geq1$ as in
Section~\ref{sec:tests}. By Theorem~\ref{thm:optimal} this is at
least $d(1+2^{\lfloor 2m/2^{d-1}\rfloor})$. For $d\leq3$ the
minimum of this expression is $5,9,9,9$ for $n=3,4,5,6$,
respectively. For $d\geq4$ it is at least eight. Since
$f_2(\lambda_2)\geq f_2(n+2)\geq2n+1$, Lemma~\ref{lem:van}
applies in this range. Equal profiles have already been
treated in Proposition~\ref{prop:compare}(3).
This establishes Theorem~\ref{thm:local9}.

Let $\overline{\nu}_A,\overline{\nu}_B$ be the two normal smoothings
constructed in Proposition~\ref{prop:compare}, and let
$\Theta:W\rightarrow P_\infty^{\xi_A}\wedge
\mathrm{MO}\langle n+1\rangle$ be its Thom spectrum map.
By part~(4) of that proposition,
\[
 \Theta_*(z)=[X_n(B),\overline{\nu}_B]-[X_n(A),\overline{\nu}_A].
\]
The class $z$ was fixed before localization. Since $z_{(p)}=0$
for every prime $p$, its annihilator in $\mathbb{Z}$ is contained
in no maximal ideal. Hence $z=0$, so the displayed bordism
classes agree. This proves Theorem~\ref{thm:normal}.
\end{proof}

\appendix
\section{The filtered comparison at odd primes}\label{sec:localization}

We prove the localization properties $(\mathcal{L}_p)$ of
Section~\ref{sec:synthetic}. The first follows by a telescope
argument. For the other two, we formulate a comparison
$(\mathcal{C}_p)$ for the filtration by powers of $\widetilde{p}$.
Proposition~\ref{prop:verifylocal} deduces the torsion bounds
from this comparison, and Proposition~\ref{prop:oddcomparison}
constructs it. The comparison identifies the entire filtered diagram, including
its subquotient triangles and connecting maps. These maps are
needed to control the first $\tau$-Bockstein.

\subsection{The Moore telescope}\label{subsec:mooretelescope}
Fix an odd prime $p$. Keep the notation $r=2(p-1)$,
$\mathbf{S},M,V,\mathsf{L},b$ of Section~\ref{sec:synthetic}. All categories
are localized at $p$. The kernel of $\mathsf{L}$ is the localizing tensor
ideal generated by the compact dualizable object $V$. To see that
$\mathsf{L}$ is smashing, write $DV$ for the dual of $V$. An object $Y$
is local if and only if $DV\otimes Y=0$, by tensor--Hom adjunction.
The triangle identities make this equivalent to $V\otimes Y=0$.
Thus tensoring the localization triangle of the unit with any
object gives its localization triangle.

The estimate on $V$ at the start of the proof of
Lemma~\ref{lem:synlines} is independent of $(\mathcal{L}_p)$.
The two cells of $M$ give a line of slope
$m_1=1/(p^2-p-1)<1/r$ on $V\otimes M$. Hence
\[
 \pi_{[k,s]}(V\otimes M[\widetilde{v}_1^{-1}])
   =\operatorname*{colim}_{i}
      \pi_{[k+ri,s+i]}(V\otimes M)=0.
\]
The object on the left is built by colimits and cofibre sequences
from bigraded spheres, so this implies that it is zero. The
telescope is local, and $M\rightarrow M[\widetilde{v}_1^{-1}]$ is an
$\mathsf{L}$-equivalence since the cofibre of $\widetilde{v}_1$ is $V$.
This proves part~(1) of $(\mathcal{L}_p)$.

On inverting $\tau$, the localization triangle of the unit becomes
the classical finite localization triangle at height one. Indeed
the acyclic term belongs to the tensor ideal generated by $V(1)$,
and smashing the local term with $V(1)$ gives zero. By the
height-one telescope theorem \cite[Theorem~3.5]{Barthel}, this
localization agrees with $L_1$, localization at $E(1)$. For the
calculation on the odd-primary Moore spectrum see also
\cite[Theorem~4.11]{MillerRel}.

For a topological generator $g$ of $\mathbb{Z}_p^\times$,
the $K(1)$-local sphere is the fibre of $\psi^g-1$ on
$p$-complete complex $K$-theory \cite[equation~(1)]{CY}.
Its homotopy groups in degrees $2i$ and $2i+1$, for $i>0$,
are zero and $\mathbb{Z}_p/(g^{i+1}-1)$, respectively.
Both groups rationalize to zero. The chromatic fracture
square therefore gives $\pi_{2i}L_1S=0$. Thus every class in the
stems occurring in parts~(2) and~(3) has finite $\tau$-torsion
order. The remaining argument proves that $\tau$ annihilates
the classes required there.

\subsection{A sufficient comparison}
Write $\overline{X}=C\tau\otimes X$ and, for $a\geq1$, set
\[
 W_a=C\bigl(\widetilde{p}^a:\Sigma^{[0,a]}\mathbf{S}\longrightarrow\mathbf{S}\bigr).
\]
Thus $W_1=M$. We write $\pi_{**}$ for the collection of
bigraded homotopy groups. We write $A=\mathcal{A}_*$ and retain
the polynomial subalgebra $\mathsf{P}$ and the $\mathsf{P}$-comodule algebra $Q$
of the proof of Proposition~\ref{prop:ce}, with the conventions of
\cite[Section~3.1]{Andrews}. The cohomological and internal
degrees of $q_i$ are $1$ and $2p^i-1$, respectively. Its shifted
internal degree is $2p^i-2$. We call the total exponent of a
monomial its $q$-degree. For a $\mathsf{P}$-comodule $K$, write $H^*(\mathsf{P};K)$
for the derived functors of primitives.

We denote by $(\mathcal{C}_p)$ the following filtered comparison.
For every $a\geq1$ there is an identification
\begin{equation}\label{eq:algmoore}
 \pi_{**}\overline{\mathsf{L}W_a}
     \cong H^*(\mathsf{P};q_1^{-1}(Q/q_0^a)).
\end{equation}
Here inversion of $q_1$ means inversion of an invariant power
$q_1^{p^d}$ with $p^d\geq a$ on the indicated truncated comodule.
There is no assertion that $q_1$ is invariant in $Q$.
On the right we take the direct sum of ordinary comodule
cohomology groups over the coefficient degrees, using the
filtered colimit in these gradings. An element of $\mathsf{P}$-cohomological
degree $i$, $q$-degree $t$ and shifted internal degree $u$ has bidegree
$[u-i,i+t]$. The shifted internal degree subtracts $t$ from the
actual internal degree. We require compatibility with the maps
from the unlocalized objects, with transitions and quotients in
the $\widetilde{p}$-filtration, and with the connecting maps of
all subquotient triangles. On the right these are the corresponding
maps for the $q_0$-filtration. Compatibility refers to the
indexed diagram, with the normalization of a subquotient
inherited from its endpoints. More precisely, if the reduction
of $\widetilde{p}$ corresponds to $\kappa q_0$ with
$\kappa\in\mathbb{F}_p^\times$, scale the identification at
stage $j\geq0$ by $\kappa^{1-j}$. A quotient for $(i,j]$
inherits the target scalar, so the first Moore layer $(0,1]$
is unscaled. At $a=1$ we require the Moore
identification given by the cobar comparison of
\cite[Theorem~8.2.3 and Lemma~8.2.4]{Andrews} followed by
inversion of $q_1$.
Here agreement with the Moore comparison is understood after
the sign conversion in Lemma~\ref{lem:koszulfull}. The entire
$q_0$-filtration uses separate cochain and internal signs.
Only when comparing the Moore layer with the stem convention
do we make the indicated change of basis.

Assume $(\mathcal{C}_p)$ for the rest of this subsection. Let
\[
 U=\operatorname{fib}(\mathsf{L}\mathbf{S}\rightarrow
              (\mathsf{L}\mathbf{S})[\widetilde{p}^{-1}]).
\]
The target is $\mathbf{S}[\widetilde{p}^{-1}]$ because inverting
$\widetilde{p}$ kills $V$. After reduction modulo $\tau$ its
homotopy is supported in stem zero, since $Q[q_0^{-1}]$ is
a sum of regular $\mathsf{P}$-comodules, via $q_i/q_0\mapsto \xi_i$.
Here we apply Lemma~\ref{lem:koszulfull} below to the unit
and $\widetilde{p}$ independently of the localized comparison.
The normalized cobar complex in each cohomological degree
commutes with the filtered colimit under $q_0$.
In positive stems $\pi_{**}\overline{U}$ therefore agrees with
$\pi_{**}\overline{\mathsf{L}\mathbf{S}}$. The telescope formula
\[
 U=\Sigma^{-1}\operatorname*{colim}_a
                  \Sigma^{[0,-a]}\mathsf{L}W_a
\]
and \eqref{eq:algmoore} compute $\pi_{**}\overline{U}$ as
$H^*(\mathsf{P};q_1^{-1}(Q/q_0^\infty))$ shifted by $[-1,1]$. Here
$Q/q_0^\infty=Q[q_0^{-1}]/Q$, with localization at $q_1$ taken
on finite stages before forming the colimit. The resulting
filtration gives the $q_1^{-1}$-Bockstein spectral sequence of
\cite[Sections~3.1 and 5.5, Definition~3.5.2]{Andrews}.
In particular each layer before
taking the Bockstein differentials has the form
\[
 q_0^v H^*(\mathsf{P};q_1^{-1}Q/q_0),\qquad v<0 ,
\]
with the common extra shift $[-1,1]$.

We specify the maps controlling this filtration. For $a\geq1$ set
$F_a=\Sigma^{[0,-a]}W_a$, $G_a=\Sigma^{[0,-a]}M$,
$J_a=q_0^{-a}Q/Q$ and $H_a=q_0^{-a}(Q/q_0)$.
Set $F_0=0$ and $J_0=0$. In this appendix $J_a$ denotes a
comodule. For each $a\geq1$ the following diagram
consists of
cofibre sequences in synthetic spectra.
\[
\begin{array}{ccccccc}
 F_{a-1}&\longrightarrow&F_a&\longrightarrow&G_a&
       \xrightarrow{\partial_a}&\Sigma F_{a-1}\\
 \downarrow&&\downarrow&&\downarrow&&\downarrow\\
 \mathsf{L}F_{a-1}&\longrightarrow&\mathsf{L}F_a&\longrightarrow&\mathsf{L}G_a&
       \xrightarrow{\mathsf{L}\partial_a}&\Sigma \mathsf{L}F_{a-1}
\end{array}
\]
The first row comes from the consecutive powers of $\widetilde{p}$.
The vertical maps are localization units. Apply reduction
modulo $\tau$ and take bigraded homotopy. By $(\mathcal{C}_p)$
and the unlocalized identification of Lemma~\ref{lem:koszulfull},
the two long exact sequences and the map between them are those
obtained by applying $\mathsf{P}$-cohomology to
\[
\begin{array}{ccccccccc}
0&\rightarrow&J_{a-1}&\longrightarrow&J_a&\longrightarrow&H_a&\rightarrow&0\\
 &&\downarrow&&\downarrow&&\downarrow\\
0&\rightarrow&J_{a-1}'&\longrightarrow&J_a'&\longrightarrow&H_a'&\rightarrow&0 .
\end{array}
\]
Primes here mean inversion of an invariant power $q_1^e$ with
$e$ a power of $p$ at least $a$. The inclusion preserves the
negative powers of $q_0$ and the quotient takes the coefficient
of $q_0^{-a}$ modulo $q_0$. Use the total differential
$d_{\mathrm{cobar}}+(-1)^i d_{\mathrm{coeff}}$ in cobar degree $i$.
For an inclusion $j:A'\rightarrow B'$ our cone on $B'\oplus A'[1]$
has differential $(b,a)\mapsto(db-ja,-da)$ and connecting map
given by projection onto $A'[1]$.
The coefficient objects in these two rows have zero differential.
Thus to compute $\partial_a$ after reduction, lift a cocycle
$z$ to $\widetilde{z}$ in the middle term and take the class of
$d_{\mathrm{cobar}}\widetilde{z}$ in the kernel. This is our cofibre
convention throughout. It raises $\mathsf{P}$-cohomological degree by
one and preserves coefficient degree. The shift by
$\Sigma^{-1}$ used in $U$ is common to
the whole lower row.

To identify the filtration itself, set
$J_\infty'=\operatorname*{colim}_a J_a'$. Suppressing the
coefficient shift, multiplication by $q_0^a$ on $J_\infty'$
is surjective with kernel $J_a'$. Indeed, on any finite
segment we can invert a common invariant power of $q_1$
and read off the kernel and preimages from the negative
powers of $q_0$. The long exact sequence gives
\[
 \operatorname{im}\big(H^*(\mathsf{P};J_a')\longrightarrow H^*(\mathsf{P};J_\infty')\big)
  =\ker\big((q_0^a)_*:H^*(\mathsf{P};J_\infty')\longrightarrow H^*(\mathsf{P};J_\infty')\big)
  =F^{-a}
\]
in the notation of \cite[Definition~3.5.2]{Andrews}.
Multiplication by $q_0^{a-1}$ identifies $J_a'/J_{a-1}'$
with $J_1'$ up to the indicated shift, giving precisely
the coefficient map above.

For a synthetic spectrum $Y$ write $d_2$ for the connecting map
for $\tau$ followed by reduction modulo $\tau$. On
$\pi_{**}\overline{Y}$ this operation has degree $[-1,2]$.
We use Andrews's notation $q_0\text{-FILT}$ and
$q_0\text{-FILT2}$ for the spectral sequences obtained by
filtering the $d_2$ complexes of the localized algebraic
Novikov and localized Adams spectral sequences, respectively,
by the Bockstein filtration \cite[Sections~6.3 and 8.6]{Andrews}.
We write $q_1^{-1}\text{-BSS}$ for the localized Bockstein
spectral sequence.

\begin{lemma}\label{lem:twogradings}
The operation $d_2$ preserves the filtration on
$\pi_{**}\overline{U}$ by the images of the stages
$\Sigma^{-1}\mathsf{L}F_a$. On the $a$th associated graded it is
induced, up to sign, by the localized Moore differential.
On each such associated graded the differential raises the
decreasing filtration by $\mathsf{P}$-cohomological degree by at
least one. Its component of degree one acts
on the layer $q_0^{-a}$ by the initial differential of
$q_0\text{-FILT}$, up to sign.
\end{lemma}
\begin{proof}
On $M$ it is the negative of the classical Adams $d_2$ by
\cite[Theorem~9.19(1c)]{BHSA} with Bockstein index one. Indeed,
$S/p$ is bounded below and $p$-complete with strongly convergent
mod-$p$ Adams spectral sequence, and the lift at index one is the
class itself. Write $\mu q_1$ for the reduction of
$\widetilde{v}_1$ on the Moore object, as computed below
in Lemma~\ref{lem:koszulfull} and its application, with
$\mu\in\mathbb{F}_p^\times$.
Use the cofinal stages $4j$ of the telescope with objects
$\Sigma^{[-4rj,-4j]}M$. Both cochain and internal shifts are
multiples of four. Thus they introduce no sign in the cobar
complex and preserve the change of convention described in
Lemma~\ref{lem:koszulfull}. After reduction, a class $x$ before
the shift at stage $4j$ maps to $(\mu q_1)^{-4j}x$.
Inverting $q_1^4$ inverts $q_1$. Thus we obtain the
localized mod-$p$ Adams spectral sequence of the Moore
spectrum at the level of $E_2$ and $d_2$, denoted by
$\mathrm{LASS}\text{-}1$ in \cite[Definitions~8.2.1 and 8.5.1]{Andrews}.
For exponent one the tower is the ordinary Moore tower.
Naturality of the Bockstein for $\widetilde{v}_1^4$ gives
the same sign as on $M$.

Let $U_a=\Sigma^{-1}\mathsf{L}F_a$ and
$D_a=\operatorname{cofib}(U_{a-1}\rightarrow U_a)$, so that
$D_a\simeq\Sigma^{[-1,1-a]}\mathsf{L}M$. We take shifts on the right and
compute $d_2$ by tensoring the map
$C\tau\rightarrow\Sigma^{[1,-2]}C\tau$ on the right with the given object.
Under these conventions no suspension factors are interchanged.
A class of degree $[k,s]$ on $\overline{\mathsf{L}M}$ occurs on
$\overline{D_a}$ in degree $[k-1,s+1-a]$. Its differential is the
corresponding shift of the localized Moore differential, in
degree $[k-2,s+3-a]$. The overall sign has no effect on
kernels or images.

The Bockstein is natural for the synthetic diagram before
reduction. The auxiliary self-maps used to compute \eqref{eq:algmoore}
exist in $C\tau$-modules, and no commutation of those maps with
the Bockstein is required.

To pass from the layers to $\pi_{**}\overline{U}$, set
\[
\begin{split}
 Z_a&=\operatorname{im}(\pi_{**}\overline{U_a}\rightarrow\pi_{**}\overline{D_a}),\\
 B_a&=\operatorname{im}\big(\ker(\pi_{**}\overline{U_a}\rightarrow
 \pi_{**}\overline{U})\rightarrow\pi_{**}\overline{D_a}\big).
\end{split}
\]
Let the $a$th filtration subgroup be the image of
$\pi_{**}\overline{U_a}$ in $\pi_{**}\overline{U}$. Exactness gives
$\operatorname{gr}_a\pi_{**}\overline{U}=Z_a/B_a$. Indeed the kernel
of projection to the layer is the image of the preceding stage,
and the classes lost in the colimit contribute exactly $B_a$.
Both $Z_a$ and $B_a$ are homogeneous in $\mathsf{P}$-cohomological degree by
$(\mathcal{C}_p)$. Naturality makes them invariant under $d_2$.
Thus on this subquotient $d_2$ is induced by the localized Moore
differential on the layer $q_0^{-a}$. The layer $(a-1,a]$
has normalization $\kappa^{1-a}$ relative to the first
Moore layer. This scalar cancels between source and target
of the differential and preserves the subspaces of cycles
and boundaries.

For the next identification the exact couple may be truncated
in each fixed bidegree. The bound at the start of the proof of
Proposition~\ref{prop:verifylocal} uses only the degrees of the
generators of the localized Moore term. It applies also in the
adjacent degrees and is independent of the present lemma.
Suppress the common shift $[-1,1]$ and write $v=-a$.
By the exact couple above the direct sum of the $Z_a/B_a$
is $E_\infty(q_1^{-1}\text{-BSS})$. Collecting summands
with $(\sigma,\lambda,v)=(i+t,u+t,-a)$ gives
$E_0(q_0\text{-FILT2})$. The layer differential just identified
is, up to sign, the formula of \cite[Section~8.6, p.~119]{Andrews}
\[
 q_0^v x\longmapsto q_0^v d_2^{\mathrm{LASS}\text{-}1}x .
\]
By the same comparison it raises $\mathsf{P}$-cohomological degree
by at least one, and its component of tridegree $(1,1,0)$ in
$(i,t,u)$ is the initial differential of $q_0\text{-FILT}$
up to sign. This is the component corresponding to the change
$[u-i,i+t]\mapsto[u-i-1,i+t+2]$ with $i$ increasing by one.
Only this leading component on the subquotients $Z_a/B_a$
will be needed. In particular the support estimate below
requires neither collapse for the second filtration nor
convergence of a localized Adams spectral sequence.
\end{proof}

\begin{proposition}\label{prop:verifylocal}
Condition $(\mathcal{C}_p)$ implies $(\mathcal{L}_p)$.
\end{proposition}
\begin{proof}
We need only a bound on the support of the homology of $d_2$.
Lemma~\ref{lem:twogradings} allows us to pass first to the
layers and then to the degree-one component on each layer.

Both filtrations used to bound the homology of $d_2$ are finite
in each bidegree. Before applying $d_2$ the localized Moore
term has generators $q_1^{\pm1},h_{i,0},b_{i,0}$
\cite[(4.7) and the discussion preceding Theorem~4.8]{MillerRel}.
We use the trigrading and normalization of
\cite[Corollary~5.1.5 and Notation~5.1.6]{Andrews}.
For $[k,s]$ the quantity
$s-k/r$ is zero on $q_1$, is $1-(d_i-1)/r$ on $h_{i,0}$ and
is $2-(pd_i-2)/r$ on $b_{i,0}$, where $d_i=2(p^i-1)$.
Only the exterior $h_{1,0}$ contributes positively. All the
other generators except $q_1^{\pm1}$ contribute strictly
negatively, with contributions tending to minus infinity as
$i$ increases. The negative exponent $v$ further decreases
this quantity. Thus a fixed bidegree bounds $-v$ and all the
exponents except that of $q_1$, which is then forced by the
stem. Apply the same bounds in the adjacent bidegrees of the
long exact sequence for the layer. For all sufficiently large
$a$ the relevant layer groups vanish, so the transition maps
are isomorphisms in the fixed bidegree. Thus the associated
graded may be computed on finite segments before passing to
the colimit.

First filter the $d_2$-complex by the images of the stages
$U_a$. On each associated graded complex use the decreasing
filtration by $\mathsf{P}$-cohomological degree. By
Lemma~\ref{lem:twogradings} the first possible differential
for this second filtration is the degree-one component. Its
homology is obtained by collecting the indicated tridegrees
of $E_1(q_0\text{-FILT})$ \cite[Section~8.6, p.~119]{Andrews}.
For instance, in a bidegree absent from that homology, the
leading term of a cycle on the layer is a boundary for the
degree-one component. Subtracting the differential of a lift
raises the filtration. Finiteness makes this process terminate.
The same argument for the filtration by $U_a$ then gives
vanishing on the original complex. Thus
\cite[Theorem~6.3.1]{Andrews} bounds the support of $H(d_2)$
by the following degrees before the common shift
\[
 q_0^v,\qquad
 q_0^v q_1^{k p^{j-1}},\qquad
 q_0^v q_1^{k p^j}\epsilon_j,\qquad
       \epsilon_j=q_1^{-(p^j-1)/(p-1)}h_{j,0}\quad (j\geq1).
\]
In every family $v<0$. In the middle family $j\geq1$,
$k\in\mathbb{Z}$, $p\nmid k$ and $v\geq-(p^j-1)/(p-1)$.
In the last family $j\geq1$, $k\in\mathbb{Z}$ and
$v\geq1-p^j$. The finite filtration spectral sequences can
only remove these possible degrees. As $\epsilon_j$ has stem
$-1$, the shift $[-1,1]$ concentrates the support in stems
congruent to $-1$ or $-2$ modulo $r$. In stem $rp-1$ the
middle family is the only possibility, and $kp^{j-1}=p$
forces $j=2$, $k=1$. The filtration is then $1+v+p\geq0$. The same bounds apply to
$\overline{\mathsf{L}\mathbf{S}}$ in the stems used below, since they and
their immediate neighbours are positive.

\smallskip
\noindent\emph{From support to torsion order.}
For any $Y$ suppose $x\in\pi_{[k,s]}Y$ has exact $\tau$-order
$c\geq2$. Then $\tau^{c-1}x\neq0$ is the connecting image of
some $z\in\pi_{[k+1,s-c-1]}\overline{Y}$.
The class $z$ is a $d_2$-cycle since its connecting image is
divisible by $\tau$, and cannot be a boundary since every
boundary has zero connecting image. For $Y=\mathsf{L}\mathbf{S}$ and
$k=rj$, $j\geq1$, this contradicts the support just proved in
stem $rj+1$. For $x$ the image of $b$, it would give a class
in stem $rp-1$ in filtration $1-c<0$, again impossible.
Every class in question has finite $\tau$-torsion order by
Subsection~\ref{subsec:mooretelescope}. Excluding order at least
two therefore proves
$\tau\pi_{[rj,s]}\mathsf{L}\mathbf{S}=0$ for $j\geq1$ and every $s$,
and that the image of $\tau b$ in $\mathsf{L}\mathbf{S}$ is zero.
These are parts~(2) and~(3).
\end{proof}

\subsection{A comparison of the filtered Moore objects}

We now establish $(\mathcal{C}_p)$. Miller's cobar comparison
\cite[p.~80, preceding (4.1)]{MillerLoc} computes the derived
primitives of a single comodule. We need an exact functor
that realizes this comparison on the whole diagram of Moore
objects, including its connecting maps.

\begin{lemma}\label{lem:koszulfull}
Let $\mathcal{D}$ be the derived $\infty$-category of differential
graded $Q$-modules in internally graded left $\mathsf{P}$-comodules.
There is a fully faithful exact functor to $\mathcal{D}$ from
the thick subcategory generated by the bigraded shifts of
$C\tau$ in $C\tau$-modules. It takes $C\tau$ to $Q$.
For a finite graded $A$-comodule $Z$ in this subcategory its
value is the following Koszul complex
\[
 K(Z)=Q\otimes Z,\qquad
 d(1\otimes z)=\sum_i q_i\otimes Q_i z .
\]
Here $Q_i$ is the Milnor primitive obtained by extracting the
coefficient of $\tau_i$ after projection onto the exterior
quotient of $A$. On derived primitives the functor induces
Miller's cobar comparison with the normalization of
\cite[Theorem~8.2.3]{Andrews}.
\end{lemma}

\begin{proof}
By \cite[Theorem~9.12(5) and Corollary~9.13]{BHSA} we may work
in stable $A$-comodules. This category is the Ind-completion
of the thick subcategory generated by dualizable comodules in
the derived category of graded $A$-comodules
\cite[proof of Theorem~3.7 and Remark~3.11]{Pstr}.
Here the dualizable comodules are finite, and the filtration by
internal degree has successive quotients that are sums of shifts
of $\mathbb{F}_p$. Thus we may work on the thick subcategory
generated by these shifts in the ordinary derived category.
All these thick subcategories are closed under retracts.
We make the construction on complexes so as to compare the
induced map with the natural cobar map in the ambient category.

Use separate Koszul signs in the cochain and internal
gradings. Equip $Z$ with the $\mathsf{P}$-coaction obtained by
projecting $A$ onto $\mathsf{P}$. The differential above is the
twisted tensor product differential of
\cite[p.~80]{MillerLoc} and \cite[Theorem~8.2.3]{Andrews}.
The twisting map sends $\tau_i$ to $q_i$ and kills exterior
monomials of all other lengths. In particular it uses the
$\mathsf{P}$-coaction on $Q$ specified above, determined by
$\Delta\tau_i=\tau_i\otimes1+
\sum_{j=0}^i\xi_{i-j}^{p^j}\otimes\tau_j$.
To see colinearity of the twisting term, write the projected
coaction as $\lambda_{\mathsf{P}}(z)=\sum z_{-1}\otimes z_0$.
Coassociativity gives, for each $j$,
\[
 \sum z_{-1}\otimes Q_jz_0
 =\sum_{i\geq j}(\xi_{i-j}^{p^j}\otimes1)\lambda_{\mathsf{P}}(Q_i z).
\]
To verify the formula, write the part of the $A$-coaction
of exterior length one as
$\sum_\alpha f_\alpha\tau_{i_\alpha}\otimes z_\alpha$ with
$f_\alpha\in \mathsf{P}$. In the coassociativity identity first extract
the coefficient of $\tau_i$ in the first factor and project
the second factor onto $\mathsf{P}$. The counit identity on $\mathsf{P}$ gives
\[
 \lambda_{\mathsf{P}}(Q_i z)=
      \sum_{\alpha:\,i_\alpha=i} f_\alpha\otimes z_\alpha .
\]
Projecting the first factor onto $\mathsf{P}$ and extracting $\tau_j$
in the second instead gives the displayed formula, by
$\Delta\tau_{i_\alpha}$. Exterior lengths other than one
contribute nothing to either projection. The formula says
precisely that the coefficients of $q_j$ agree in the two
coactions.

For a bounded below complex $Z^\bullet$ of graded comodules the
total differential is specified on generators by
\[
 d(1\otimes z)=1\otimes d_Z z+\sum_i q_i\otimes Q_i z
\]
and extended by the differential graded module rule. It squares
to zero since the $Q_i$ square to zero, anticommute, and commute
with $d_Z$. This construction preserves cones and is a functor
on complexes. In the cone identification, moving a cochain
suspension through a monomial of $q$-degree $a$ introduces
the sign $(-1)^a$. It preserves quasi-isomorphisms by the decreasing
filtration by $q$-degree, finite in each cochain degree for
a bounded below complex. Localizing complexes at quasi-isomorphisms
therefore gives an exact functor from the bounded below derived
$\infty$-category of graded $A$-comodules to $\mathcal{D}$.
We restrict this functor to the indicated thick subcategory.

We check full faithfulness before taking diagrams. For an
integer $j$ write $Z\langle j\rangle$ for the internal shift
with $(Z\langle j\rangle)_d=Z_{d-j}$. The map from the unit
induced by the functor is
\[
\begin{split}
 \operatorname{Ext}_A^i(\mathbb{F}_p,Z\langle j\rangle)
 &\longrightarrow
 \operatorname{Hom}_{\mathcal{D}}(Q,K(Z\langle j\rangle)[i])\\
 &\phantom{\longrightarrow}
 =H^i\operatorname{RHom}_{\mathsf{P}}(\mathbb{F}_p,K(Z\langle j\rangle)).
\end{split}
\]
The last equality is the derived free-module adjunction, since
the free and forgetful functors preserve quasi-isomorphisms.
Here $[i]$ shifts the cochain degree, and $\operatorname{Hom}$
denotes maps in the homotopy category. With shifts taken on
the right, associativity gives the natural identification
\[
 K(Z\otimes\mathbb{F}_p\langle j\rangle[i])
 \cong K(Z)\otimes\mathbb{F}_p\langle j\rangle[i],
\]
since each Milnor primitive acts trivially on the second factor.
We suppress the internal shift in what follows.
To compare the two maps from the unit it suffices to take
a graded comodule $Z$ bounded below in internal degree.
Miller's natural cobar comparison
\cite[p.~80, immediately before (4.1)]{MillerLoc}, in the
conventions of \cite[Theorem~8.2.3]{Andrews}, identifies the
Ext group with the cohomology of the derived primitives of $K(Z)$.
Here $A$ and $Q$ are Miller's
$A(0)$ and $Q(0)$. We verify that this is the isomorphism
induced by $K$, using the sign convention specified below.

Both maps commute with connecting homomorphisms. Indeed,
a short exact sequence of comodules gives two termwise exact
sequences of normalized cobar complexes, related by the natural
comparison map. With our cone convention, the differential of
a lift of a cocycle represents its boundary. Since the comparison
is a chain map, it carries this representative to the
differential of the corresponding lift in the second complex. We still use separate
cochain and internal signs. For $K$ the compatibility follows
from exactness and the cone identification above.

In degree zero both maps send a primitive $z$ to
$1\otimes z$. The source is effaceable in positive degrees,
since the cofree embedding $Z\hookrightarrow A\otimes Z$
preserves the internal lower bound. Uniqueness for cohomological
$\delta$-functors identifies the two maps in all nonnegative
degrees. Both sides vanish in negative degrees. This argument
takes place in the ambient derived category, so no finiteness
condition on the cofree objects is needed.

For shifts of the unit these isomorphisms compute every
homotopy group of the map of mapping spectra, since arbitrary
cochain shifts are allowed. For a fixed source the targets
for which this map is an equivalence form a thick subcategory,
by exactness and closure under retracts. Apply this first to
each shifted unit as source and then argue with the variables
reversed. This proves full faithfulness on the asserted
subcategory.

For $Z=H_*(S/p)=\Lambda(\tau_0)$ and
a monomial $h\in Q$ of $q$-degree $a$, our signs give
\[
 d(h\otimes 1)=0,\qquad d(h\otimes\tau_0)=(-1)^a hq_0\otimes 1 .
\]
Since $q_0$ is a non-zero-divisor in $Q$, projection onto the
bottom summand modulo $q_0$ is a quasi-isomorphism
$K(Z)\rightarrow Q/q_0$ sending the bottom
generator to $1$. This is the exponent-one comparison of
\cite[Lemma~8.2.4]{Andrews} used for the Moore differential.
Here and in the preceding comparison we relate the sign
conventions as follows. In cochain and internal degrees
$(s,w)$ and $(s',w')$, passage from separate signs to the
Koszul sign of the stem $w-s$ uses the tensor identification
\[
 Fx\otimes Fy\longmapsto (-1)^{ws'}F(x\otimes y),
\]
where $F$ denotes change of convention on homogeneous elements.
Indeed the ratio of the two symmetries is $(-1)^{ws'+w's}$,
and replacing $s'$ by $s'+1$ supplies the extra $(-1)^w$
in the tensor differential. Thus the product of coefficient
monomials of lengths $a,b$ acquires $(-1)^{ab}$. The change
of basis $h\mapsto(-1)^{\binom{a}{2}}h$ in length $a$ restores
ordinary multiplication and fixes each $q_i$. Since consecutive
scalars differ by $(-1)^a$, it also accounts for the sign in
the Koszul differential on $K(H_*(S/p))$ above.

In the $\mathsf{P}$-cobar complex put the cobar factors first. They have
even internal degrees. For $Q/q_0$ and its localization,
$u$ is divisible by $r$, so at fixed $[k,s]=[u-i,i+t]$
one has $i\equiv-k$ and $t\equiv k+s\pmod r$.
As $4\mid r$, the coefficient change of basis is one scalar
in this bidegree, also for negative $t$. It preserves each
summand in $\mathsf{P}$-cohomological degree and changes a differential
between fixed bidegrees by at most a common sign.
\end{proof}

\begin{proposition}\label{prop:oddcomparison}
For every odd prime, $(\mathcal{C}_p)$ holds. In particular
the localization assertions $(\mathcal{L}_p)$ follow from
Proposition~\ref{prop:verifylocal}.
\end{proposition}
\begin{proof}
Use Lemma~\ref{lem:koszulfull}. The class $\overline{\widetilde{p}}$
is $\kappa q_0$ for some $\kappa\in\mathbb{F}_p^\times$
since the ordinary Moore extension has nonzero Bockstein.
A bidegree $[k,s]$ corresponds to cochain degree $s$ and
internal degree $k+s$ on derived primitives. On $Q$ the
endomorphism in question is represented by multiplication
by $\kappa q_0$ after the corresponding source shift.
Indeed it represents the indicated
primitive in the free-module adjunction. Moving a shift of bidegree $[u,v]$ past a monomial of
$q$-degree $a$ gives sign $(-1)^{(v+u+v)a}=(-1)^{ua}$,
using the separate cochain and internal signs. For shifts
$[0,1]$ and $[r,1]$ and their multiples this sign is positive. Thus
$\overline{W_a}$ is carried to $Q/q_0^a$.

For each positive integer $m$ consider the initial segment
\[
 \mathbf{S}\longrightarrow\Sigma^{[0,-1]}\mathbf{S}
 \longrightarrow\cdots\longrightarrow\Sigma^{[0,-m]}\mathbf{S}
\]
with successive arrows induced by $\widetilde{p}$. Put
$T=\Sigma^{[0,-1]}\mathbf{S}$ and use the ordered right tensor
powers $T^{\otimes a}$ for the stages. For the arrow ending
at $a$ tensor the first arrow on the right with
$T^{\otimes(a-1)}$. Under reduction and the shift identifications
of Lemma~\ref{lem:koszulfull}, each arrow therefore sends the
shifted generator to $\kappa q_0$ times the next generator.
We use separate cochain and internal signs throughout this
diagram. The change of basis used to compare conventions on
the Moore layer is not applied anew to its arrows.
Scale the identification at stage $a$ by $\kappa^{1-a}$.
The first two scalars are $\kappa$
and $1$. Since $\kappa^{1-a}\kappa=\kappa^{1-(a-1)}$, every
arrow becomes multiplication by $q_0$ and the first Moore
quotient has its usual identification. Restriction from the nerve
of $\mathbb{Z}_{\geq0}$ to its spine induces a trivial Kan fibration
on diagram categories \cite[Remark~7.6.5.3, Tag~03HK]{LurieK}.
Choose the indicated equivalence at each vertex and a homotopy
on each consecutive square. These data extend to an equivalence
on the countable diagram, which we then restrict to finite segments. Taking
cofibres of all subintervals is a functorial construction on
this string. In the model by injections of complexes those
cofibres are the ordinary successive quotients, via the
natural quasi-isomorphism from a mapping cone to the cokernel.
In particular the cofibres from the initial term give the
filtration
\[
      q_0^{-a}Q/Q,\qquad 1\leq a\leq m,
\]
where this notation only records shifts and truncated negative
powers of $q_0$. It identifies all triangles of subquotients,
including their boundary maps. On the quotient for $(i,j]$
the induced scalar is $\kappa^{1-j}$, independently of $i$.
After undoing the shift on the first quotient, any two
comparisons preserving the bottom generator agree up to
homotopy. Their difference factors through the top cell,
so it comes from $\pi_{[1,0]}\overline{M}$. This group
vanishes since $i+t=0$ would force $i=t=0$ and $u=1$
in $H^*(\mathsf{P};Q/q_0)$. Thus the first comparison agrees with
the projection in Lemma~\ref{lem:koszulfull}.

On the first quotient, reduction of $\widetilde{v}_1$ modulo
$\tau$ represents, up to the suspension, the extension class of
\[
 0\longrightarrow H_*(S/p)\longrightarrow H_*V(1)
 \longrightarrow\Sigma^{r+1}H_*(S/p)\longrightarrow0 .
\]
This follows from the rotated cofibre sequence defining the lift.
Pullback along the bottom cell of the quotient gives a nonsplit
extension, as detected by the Milnor primitive $Q_1$
\cite[p.~294, preceding (4.7)]{MillerRel}. The corresponding
group of primitives in bidegree $[r,1]$ is one-dimensional,
generated by $q_1$. The cofibre of the bottom inclusion
$C\tau\rightarrow\overline{M}$ is $\Sigma^{[1,0]}C\tau$.
After suspension by $[r,1]$, the long exact sequence of maps
into $\overline{M}$ in $C\tau$-modules shows that the kernel of
restriction is the image of $\pi_{[r+1,1]}\overline{M}$. This
group vanishes by the degrees in $H^*(\mathsf{P};Q/q_0)$. Indeed,
$i+t=1$ forces $i=0$ or $1$, so $u=r+1+i$ is not divisible
by $r\geq4$. Since
multiplication by $q_1$ modulo $q_0$ is $\mathsf{P}$-colinear, the
bottom restriction identifies the whole map.
Write this map as multiplication by $\mu q_1$, with
$\mu\in\mathbb{F}_p^\times$ as in Lemma~\ref{lem:twogradings}.
The transition from stage $4j$ to stage $4j+4$ is therefore
multiplication by $\mu^4 q_1^4$.

Choose $e=p^d\geq m$ and let $\lambda_{\mathsf{P}}$ denote the
$\mathsf{P}$-coaction. The formula
\[
   \lambda_{\mathsf{P}}(q_1^e)=1\otimes q_1^e+\xi_1^e\otimes q_0^e
\]
shows that multiplication by $q_1^e$ is $\mathsf{P}$-colinear on every
term $q_0^{-a}Q/Q$ of this filtration for $a\leq m$.
Use its fourth power $q_1^{4e}$ to form the telescope. This
gives a strict map from a shift of the finite diagram
$J_1\subset\cdots\subset J_m$ to itself. The shift $[4re,4e]$
has cochain degree $4e$ and
internal degree $4(r+1)e$. It contributes no sign in any cobar
degree and preserves the change of basis above.
By Lemma~\ref{lem:koszulfull} the functor on the thick
subcategory is fully faithful and commutes with the required
shifts. For the finite ordered set $I=\{1,\ldots,m\}$, applying
$\operatorname{Fun}(I,-)$ preserves full faithfulness, since
spaces of natural transformations are limits of mapping spaces.
Thus the entire transformation lifts to the diagram of
$C\tau$-modules, with its coherences. In particular
its maps on all subquotients, obtained by functorial cofibres,
are the required multiplications. The construction needs no
lift of these self-maps before reduction modulo $\tau$.

Form the telescope in $C\tau$-modules and forget to synthetic
spectra. On each successive quotient, compare the telescope
of the $(4e)$th power of the Adams map with that of $q_1^{4e}$.
Multiplication by $\mu^{-4ej}$ at telescope stage $j$ gives
an equivalence from the former to the latter fixing stage zero.
The former is a cofinal subsystem of the Moore telescope,
so the localized quotient is a shift of $\overline{\mathsf{L}M}$
by Subsection~\ref{subsec:mooretelescope}. Exactness of
filtered colimits and induction on the stages show that each
telescope is $\mathsf{L}$-local and its structure map an $\mathsf{L}$-equivalence.
Since $\mathsf{L}$ is smashing and diagrams are localized objectwise,
the universal property identifies this filtered object under the
original diagram with the corresponding shifts of $\overline{\mathsf{L}W_a}$.

By compactness of the bigraded spheres we compute homotopy
at each finite stage by Lemma~\ref{lem:koszulfull}. In total
cohomological degree $s$ only finitely many pairs $i+t=s$
occur at that stage, since $i\geq0$ and the shifted coefficient
complex is bounded below. Under the free-module adjunction
multiplication by $q_1^{4e}$ acts on the coefficients in each
cobar degree $i$. Each cobar term commutes with filtered
colimits, which are exact over the field. Thus for fixed $s$
the answer is the direct sum over $i\geq0$ of the colimits
in coefficient degree $t=s-i$, with internal shifts understood.
This argument uses finite sums at each telescope stage and
does not require a product totalization of an unbounded complex.
We obtain \eqref{eq:algmoore} together with its filtration
and connecting maps. At $a=1$ the comparison is the specified
Moore comparison. To compare two choices of segment and
exponent, restrict to their common finite segment. For
$e'=he$, the strict $Q$-module map given by $q_1^{4e'}$
is the $h$th iterate of that given by $q_1^{4e}$. The cofinal
inclusion $j\mapsto hj$ fixes stage zero and commutes with
the maps of all subquotient triangles. Both telescopes are
localizations under this same stage-zero diagram, so their
comparison under it is unique up to contractible choice.
This proves compatibility as $m$ varies. Only the finite
diagrams and their transformations were lifted through
Lemma~\ref{lem:koszulfull}. The telescopes themselves were
formed in the category of $C\tau$-modules.
\end{proof}

\emph{AI Disclosure.}
OpenAI's Codex was used to help  revise the text and
mathematical arguments, check references, and develop and test
code for finite computations.

\end{document}